\documentclass[11pt,a4paper]{amsart}

\usepackage[utf8]{inputenc}
\usepackage[T1]{fontenc}
\usepackage{amsmath,amssymb,amsthm,mathtools}
\usepackage[hmargin=1in,vmargin=0.95in]{geometry}
\usepackage{mathrsfs}
\usepackage{xcolor}
\usepackage{enumitem}
\usepackage{longtable,booktabs}
\usepackage{tikz}
\usepackage{tikz-cd}
\usepackage[colorlinks=true,linkcolor=blue!50!black,citecolor=blue!50!black,urlcolor=blue!50!black]{hyperref}
\usepackage[capitalize]{cleveref}

\theoremstyle{plain}
\newtheorem{theorem}{Theorem}[section]
\newtheorem{proposition}[theorem]{Proposition}
\newtheorem{lemma}[theorem]{Lemma}
\newtheorem{corollary}[theorem]{Corollary}
\theoremstyle{definition}
\newtheorem{definition}[theorem]{Definition}
\newtheorem{example}[theorem]{Example}

\theoremstyle{remark}

\newtheorem{claim}{Claim}

\renewcommand{\P}{\mathbb{P}}
\newcommand{\C}{\mathbb{C}}
\newcommand{\R}{\mathbb{R}}
\newcommand{\Q}{\mathbb{Q}}
\newcommand{\Z}{\mathbb{Z}}
\newcommand{\N}{\mathbb{N}}

\newcommand{\cO}{\mathcal{O}}

\newcommand{\No}{\ensuremath{\mathrm{N}^{\underline{\mathrm{o}}}}}
\newcommand{\Spec}{\operatorname{Spec}}
\newcommand{\Proj}{\operatorname{Proj}}

\newcommand{\Supp}{\operatorname{Supp}}

\DeclareMathOperator{\ord}{ord}
\DeclareMathOperator{\mult}{mult}
\DeclareMathOperator{\orbmult}{omult}
\DeclareMathOperator{\vol}{vol}
\DeclareMathOperator{\Bs}{Bs}
\DeclareMathOperator{\Sing}{Sing}
\DeclareMathOperator{\dirv}{div}

\newcommand{\excl}{\mathcal{I}'}
\setlist[enumerate]{leftmargin=0pt,labelwidth=0pt,itemindent=0pt,labelsep=0.5em,align=left,itemsep=2pt,topsep=3pt}

\title{K-stability of Fano 3-fold weighted complete intersections of index 1}
\author{Yuki Morita}
\address{Graduate School of Mathematical Sciences, The University of Tokyo, 3-8-1 Komaba, Meguro-ku, Tokyo 153-8914, Japan}
\email{morita-yuuki775@g.ecc.u-tokyo.ac.jp}

\begin{document}

\begin{abstract}
We establish K-stability for all members of the $66$ remaining families of well-formed and quasi-smooth Fano $3$-fold weighted complete intersections of codimension two and index one. Combined with previously known results, this shows that every well-formed and quasi-smooth Fano $3$-fold weighted complete intersection of index one is K-stable, which gives an affirmative answer to Question~83 of Guerreiro--Okada \cite{GO25}.
\end{abstract}


\maketitle
\tableofcontents

\section{Introduction}\label{sec:intro}

Determining which Fano manifolds admit K\"ahler--Einstein metrics is an important problem in differential geometry. Classical obstructions to the existence of such metrics are provided by the Futaki invariant and Matsushima's theorem on the reductivity of the automorphism group. The notion of K-stability was introduced by Tian \cite{Tia97} and reformulated in algebro-geometric terms by Donaldson \cite{Don02} using test configurations. The Yau--Tian--Donaldson conjecture, proved by Chen--Donaldson--Sun \cite{CDS15} and Tian \cite{Tia15}, asserts that a Fano manifold admits a K\"ahler--Einstein metric if and only if it is K-polystable. K-stability extends to $\mathbb{Q}$-Fano varieties, that is, normal projective varieties $X$ with klt singularities and an ample $\mathbb{Q}$-Cartier anticanonical divisor $-K_X$. It also plays a central role in the moduli theory of Fano varieties (see \cite{Xu25}).

A classical criterion for K-stability is given in terms of Tian's alpha invariant
\[
\alpha(X):=\inf\{\operatorname{lct}(X;D)\mid 0\leq D\sim_{\mathbb{Q}}-K_X\}.
\]
An $n$-dimensional $\mathbb{Q}$-Fano variety $X$ is K-stable if $\alpha(X)>n/(n+1)$ (see \cite{Tia87,OS12}). A more precise criterion is provided by the delta invariant (or stability threshold), introduced by Fujita--Odaka \cite{FO18} and further studied by Blum--Jonsson \cite{BJ20}. It is defined by
\[
\delta(X):=\inf_E\frac{A_X(E)}{S_X(E)},\qquad
S_X(E):=\frac{1}{\operatorname{vol}(-K_X)}
\int_0^\infty\operatorname{vol}(-K_X-tE)\,dt,
\]
where the infimum is taken over all prime divisors $E$ over $X$ and $A_X(E)$ denotes the log discrepancy of $E$. By the valuative criterion of Fujita--Li \cite{Fuj19,Li17} and the equivalence of K-stability and uniform K-stability proved by Liu--Xu--Zhuang \cite{LXZ22}, a $\mathbb{Q}$-Fano variety $X$ is K-stable if and only if $\delta(X)>1$. 
For a point $p\in X$, we write $\delta_p(X)$ for the infimum taken over those $E$ whose center on $X$ contains $p$, so that $\delta(X)=\inf_{p\in X}\delta_p(X)$. Similarly, we write $\alpha_p(X)$ for the alpha invariant defined using log canonical thresholds at $p$. More generally, for an ample $\mathbb{Q}$-Cartier divisor $L$ on $X$, we define $\delta(L)$ and $\delta_p(L)$ by replacing $-K_X$ with $L$ in the above definitions.

The K-stability of smooth Fano hypersurfaces and complete intersections in projective space has been extensively studied. It is expected that every smooth Fano hypersurface $X_d\subset\mathbb{P}^{n+1}$ is K-polystable and is K-stable if $d\geq 3$, and that every smooth Fano complete intersection of $k\geq 2$ hypersurfaces of degree at least two is K-stable (see \cite[Conjectures~1.1 and~1.2]{CDG26}).
Recall that the Fano index of a $\mathbb{Q}$-Fano variety $X$ is the largest positive integer $\iota$ such that $-K_X\sim\iota H$ for some Weil divisor $H$ on $X$. For smooth Fano hypersurfaces of degree at least three, Fujita \cite{Fuj19} established K-stability in the index-one case (that is, $d=n+1$), and Abban--Zhuang established it in the index-two case \cite{AZ22} and for hypersurfaces of index $\iota\geq 3$ with $n\geq\iota^3$ \cite{AZ23}. For smooth Fano complete intersections, Zhuang \cite{Zhu20a} proved K-stability for the intersection of a quadric and a cubic in $\mathbb{P}^5$, as well as for complete intersections of index one, dimension $n$ and codimension $k$ with $n\geq 10k$. Abban--Zhuang \cite{AZ23} proved K-stability for the intersection of three quadrics in $\mathbb{P}^6$, and Hu \cite{Hu26} for the intersection of a quadric and a hypersurface of degree $n$ in $\mathbb{P}^{n+2}$. In addition, in any dimension and for any given multidegree, a general smooth Fano complete intersection in projective space is K-polystable, and it is K-stable unless it is isomorphic to a projective space or a smooth quadric hypersurface \cite{CDG26}.  For further results on the K-stability of weighted hypersurfaces and weighted complete intersections in arbitrary dimension, we refer to \cite{ST24,ST25,CFST26}.

In dimension two, the situation is well understood for smooth Fano surfaces: by Tian \cite{Tia90}, a smooth del Pezzo surface admits a K\"ahler--Einstein metric if and only if it is not the blow-up of $\mathbb{P}^2$ at one or two points. Moreover, a smooth del Pezzo surface is K-stable if and only if its automorphism group is finite, or equivalently, its degree is at most five (see also \cite{PW16}).

In dimension three, the K-stability of smooth Fano 3-folds is now well understood (see \cite{ACC+23}), and it is natural to ask which Fano 3-folds with terminal singularities are K-stable. Among terminal $\mathbb{Q}$-Fano 3-folds, weighted complete intersections, which generalize the complete intersections in projective space discussed above, are particularly amenable to explicit study. In Reid's graded ring approach, a terminal $\mathbb{Q}$-Fano 3-fold is studied via its anticanonical ring, and for weighted complete intersections of index one, this ring is a complete intersection. Such varieties play a prominent role in the classification of terminal $\mathbb{Q}$-Fano 3-folds in low codimension, and the families of well-formed and quasi-smooth Fano 3-fold weighted complete intersections of index one have been completely classified \cite{IF00,CCC11}. Their defining equations can be described explicitly, and their singularities and intersection numbers can be analyzed in terms of the weights and degrees, making them a natural test case for the study of K-stability. Furthermore, their birational geometry has been studied in detail \cite{CPR00,Oka14}.

In this paper, we investigate the K-stability of well-formed and quasi-smooth Fano 3-fold weighted complete intersections of index one. These varieties fall into 95 families of hypersurfaces, 85 families of codimension two, and one family of codimension three \cite{IF00,CCC11}. We first recall the known results in each codimension.

\textbf{Hypersurfaces (95 families)}. 
Cheltsov \cite{Che08,Che09} proved K-stability for a general member of each family by bounding the alpha invariant from below. Kim--Okada--Won \cite{KOW23} showed that every member $X$ satisfies $\alpha(X)\geq 1/2$, which, by the criterion of Stibitz--Zhuang \cite{SZ19}, implies K-stability for all birationally superrigid members. For a weighted hypersurface $X=X_d\subset\mathbb{P}(a_0, \ldots, a_4)$, Sano--Tasin \cite{ST25} established the lower bound $\delta(\mathcal{O}_X(1)) \geq 4a_r/d$ for any weight $a_r>1$ dividing $d$. As a consequence, all members of 82 of the 95 families are K-stable. The remaining cases were settled by Campo--Okada \cite{CO26}, so that every quasi-smooth Fano 3-fold weighted hypersurface of index one is K-stable. Their proof uses the method of Abban--Zhuang and a local version of the criterion of \cite{SZ19}, which reduces the problem to establishing $\delta_p(X)>1$ at the singular points that are maximal centers.

\textbf{Codimension 2 (85 families)}. 
The K-stability of smooth complete intersections $X_{2,3} \subset \mathbb{P}^5$ was established by Zhuang \cite{Zhu20a}. Among the remaining families, 18 (\No~8, 14, 20, 24, 31, 37, 45, 47, 51, 59, 60, 64, 71, 75, 76, 78, 84, 85) are birationally rigid. Kim--Okada--Won \cite{KOW18} showed that a general member of each of these families is K-stable. They also proved K-stability for a general member of each of the 11 birationally bi-rigid families \cite{KOW21}. Recently, Okada \cite{Oka26} removed the generality assumption for the 18 birationally rigid families. His proof combines a local version of the criterion of \cite{SZ19} with a case-by-case analysis, establishing $\alpha_p(X) \geq 1/2$ at points that are not maximal centers and $\delta_p(X)>1$ at maximal centers by the method of Abban--Zhuang. This confirms, for Fano 3-fold weighted complete intersections, the conjecture of \cite{KOW18} that birationally rigid Fano varieties are K-stable.

\textbf{Codimension 3 (one family)}. Abban--Zhuang \cite{AZ23} proved that every smooth complete intersection $X_{2,2,2} \subset \mathbb{P}^6$ is K-stable.

Let $\mathcal{I}$ be the set of the 66 families of codimension two other than family \No~1 ($X_{2,3}\subset\mathbb{P}^5$) and the 18 birationally rigid families listed above (see \cite{IF00,GO25} for the complete list of the 85 families). The main result of this paper is as follows.

\begin{theorem}\label{thm:main}
Every well-formed and quasi-smooth Fano 3-fold weighted complete intersection belonging to a family in $\mathcal{I}$ is K-stable.
\end{theorem}

Combining Theorem~\ref{thm:main} with the results recalled above, we obtain the following affirmative answer to Question 83 of Guerreiro--Okada \cite{GO25}. 

\begin{corollary}\label{cor:main}
Every well-formed and quasi-smooth Fano 3-fold weighted complete intersection of index one is K-stable.
\end{corollary}

Since the families in $\mathcal{I}$ are not birationally rigid, the approach based on birational rigidity and lower bounds for the alpha invariant does not apply. Instead, we prove Theorem~\ref{thm:main} by bounding the delta invariant from below using the method of Abban--Zhuang \cite{AZ22}, which reduces the estimation of the local delta invariant $\delta_p(X)$ at a point $p\in X$ to a lower-dimensional problem. We adapt the strategy of Campo--Fujita--Sano--Tasin \cite{CFST26} to weighted complete intersections of codimension two, using plt flags that are not necessarily admissible.

Let $S\subset X$ be a suitably chosen quasi-smooth prime divisor through $p$. By filtering the anticanonical linear series of $X$ according to the orders of vanishing along $S$ and taking the associated graded pieces, we obtain a multigraded linear series on $S$. The adjunction-type inequality in \cite[Theorem~3.2]{AZ22} bounds the local delta invariant $\delta_p(X)$ on $X$ at $p$ from below by the minimum of $A_X(S)/S_X(S)$ and the local delta invariant on $S$ at $p$ associated with the induced multigraded linear series. Applying such inequalities successively along a flag $p\in C\subset S\subset X$, we are led to estimates on $S$ and $C$. Since $-K_X\sim\mathcal{O}_X(1)$, it suffices to choose a surface $S\in|\mathcal{O}_X(a)|$ for a suitable positive integer $a$ and obtain certain estimates on $S$ (see Proposition~\ref{prop:inductive}). At a singular point $p$ of $X$, the required estimates on $S$ can be obtained by studying the barycenter of the Okounkov body associated with a flag on a weighted blow-up $\widetilde{S}\to S$ at $p$, consisting of the exceptional curve $E$ and a point on $E$. At a smooth point $p$ of $X$, the problem instead reduces to estimating a Seshadri constant on $S$ at $p$ \cite{AZ23}.

\section*{Acknowledgements}
The author would like to thank his supervisor Shunsuke Takagi for his
encouragement and for his valuable advice and suggestions. The author is also
grateful to Takuzo Okada, Kento Fujita, and Taro Sano for their helpful comments, and to Ryotaro Iwane
for useful conversations.
This research was supported by the Forefront Physics and Mathematics Program to Drive
Transformation (FoPM), a World-leading Innovative Graduate Study (WINGS) Program,
the University of Tokyo.

\section*{Use of AI}
The author used Claude Sonnet~5.5 (Anthropic) and Gemini~4 Neon (Google) to improve the English of this paper and to correct typographical errors. All mathematical content is due to the author, who takes full responsibility for the correctness of the paper.

\section{Preliminaries}\label{sec:prelim}

\subsection{Notation}

Throughout, we work over $\C$.

\begin{enumerate}[label=(\arabic*)]
\item A \emph{log pair} $(X,\Delta)$ consists of a normal variety $X$ and an
effective $\R$-divisor $\Delta$.

\item Let $X$ be a normal variety. A \emph{prime divisor $E$ on $X$} is a prime
divisor $E\subset X$. A \emph{prime divisor $E$ over $X$} is a
prime divisor $E\subset Y$ on a normal variety $Y$ for which there exists a
birational morphism $\pi\colon Y\to X$. We call $C_X(E):=\pi(E)$ the
\emph{center} of $E$ on $X$.

\item Let $(X,\Delta)$ be a log pair such that $K_X+\Delta$ is an
$\R$-Cartier $\R$-divisor, and let $E$ be a prime divisor over $X$, with $Y$ and
$\pi$ as in (2). We set
\[
A_{X,\Delta}(E):=\ord_E\bigl(K_Y-\pi^*(K_X+\Delta)\bigr)+1 .
\]
(We write $A_X(E)$ when $\Delta=0$.)

\item Let $X$ be a normal variety, $L$ a Weil divisor on $X$, and $|V|\subset|L|$
a linear subsystem. We set
\[
\Bs(|V|):=\bigcap_{D\in|V|}\Supp(D).
\]
For a closed point $p\in X$ and $V=\{s\in H^0(X,L)\mid s(p)=0\}$, we write
$\Bs(|\mathfrak{m}_pL|)$ for $\Bs(|V|)$.

\item Let $X$ be a normal variety, $L$ a $\Q$-Cartier divisor on $X$, and $E$ as
in (2). We set
\[
T(L;E):=\max\{u\in\R\mid \pi^*L-uE\ \text{is pseudoeffective}\},
\]
and, with $\mathcal{F}_E^{u}H^0(X,mL):=\{s\in H^0(X,mL)\mid \ord_E(s)\ge u\}$,
\begin{align*}
\eta(L;E):=\sup\bigl\{u\in\R \bigm| {}&\text{there exists } m\in\N \text{ such that}\\
&\operatorname{codim}_X\Bs(|\mathcal{F}_E^{mu}H^0(X,mL)|)\ge 2\bigr\}.
\end{align*}
Also, if $L$ is nef and $E$ is the exceptional divisor of the blow-up of $X$
at a smooth point $p$, we set
\[
\varepsilon_p(L):=\max\{u\in\R\mid \pi^*L-uE\ \text{is nef}\}.
\]

\item A projective variety $X$ is called a \emph{Fano variety} if $X$ has only $\Q$-factorial
terminal singularities and $-K_X$ is ample. More generally, a projective variety $X$ is called
a \emph{$\Q$-Fano variety} if $X$ has only klt singularities and $-K_X$ is ample.
\end{enumerate}

\subsection{Weighted complete intersections}\label{sec:wci}

\begin{definition}\label{def:wps}
Let $a_0,\dots,a_n\in\Z_{>0}$, and let $R:=\C[x_0,\dots,x_n]$ be the polynomial
ring, regarded as a graded ring with $\deg x_i=a_i$. We set
$\P(a_0,\dots,a_n):=\Proj R$ and call it a \emph{weighted projective space}. If
any $n$ of the integers $a_0,\dots,a_n$ are coprime, we say that
$\P(a_0,\dots,a_n)$ is \emph{well-formed}. We write
$p_i:=[0:\cdots:1:\cdots:0]$ for the point of $\P(a_0,\dots,a_n)$ whose
$i$-th coordinate is $1$ and whose other coordinates are all $0$.
\end{definition}

\begin{definition}\label{def:wci}
Let $R$ be as above, and let $f_1,\dots,f_c$ be homogeneous elements of $R$ forming
a regular sequence. Then the closed subscheme
$X=\Proj R/(f_1,\dots,f_c)\subset\P=\P(a_0,\dots,a_n)$ is called a
\emph{weighted complete intersection} (WCI) of codimension $c$, and
$f_1,\dots,f_c$ are called its \emph{defining equations}. We write
$X=X_{d_1,\dots,d_c}\subset\P(a_0,\dots,a_n)$ to indicate that $X$ is a WCI
defined by polynomials $f_i$ of degree $d_i$.

Set $C(X):=\Spec R/(f_1,\dots,f_c)$ and let $0$ be the origin of $C(X)$. Then
there is a natural morphism $\pi\colon C(X)\setminus\{0\}\to X$. For a closed
point $p\in X$, we say that $X$ is \emph{quasi-smooth} at $p$ if $C(X)$ is smooth
at every point of $\pi^{-1}(p)$. We write $\operatorname{NQS}(X)$ for the set of points of $X$ at which $X$ is not quasi-smooth.

If $\P(a_0,\dots,a_n)$ is well-formed and $\operatorname{codim}_X(X\cap\Sing\P)\ge 2$,
we say that $X$ is \emph{well-formed}.

We write $J_X$ for the Jacobian matrix
$\bigl(\partial f_i/\partial x_j\bigr)_{1\le i\le c,\,0\le j\le n}$, and define an ample
$\Q$-line bundle $\cO_X(1):=\cO_{\P}(1)|_X$.

If $X=X_{d_1,\dots,d_c}\subset\P(a_0,\dots,a_n)$ is a well-formed and
quasi-smooth WCI, then
$K_X=\cO_X\bigl(\sum_{i=1}^cd_i-\sum_{j=0}^na_j\bigr)$. If moreover $X$ is
$\Q$-Fano, we call $\sum_{j=0}^na_j-\sum_{i=1}^cd_i$ the \emph{index} of $X$.
\end{definition}

\begin{definition}\label{def:quasilinear}
An element $g\in R$ is called \emph{quasi-linear} if it is homogeneous and, for
some $i$, the coefficient of the monomial $x_i$ in $g$ is nonzero. For a WCI
$X\subset\P(a_0,\dots,a_n)$ and a quasi-linear element $g$, we call $(g=0)_X$ a
\emph{quasi-hyperplane} of $X$.
\end{definition}

\begin{lemma}\label{lem:ishii}
Let $X\subset\P(a_0,\dots,a_n)$ be a quasi-smooth WCI none of whose defining
equations is quasi-linear, and let $Y\subset X$ be a quasi-hyperplane of $X$.
Then $Y$ is quasi-smooth outside finitely many points.
\end{lemma}

\begin{proof}
In \cite{Ish82} this statement is proved for smooth complete intersections in
$\P^n$, and the same proof works in our setting.
\end{proof}

\begin{lemma}\label{lem:restriction}
Let $X=X_{d_1,d_2}\subset\P(a_0,a_1,a_2,a_3,a_4,a_5)$ be a well-formed and
quasi-smooth Fano $3$-fold WCI of index $1$, and let $S\subset X$ be a quasi-hyperplane.
Then $S$ is well-formed. In particular, $\cO_X(1)|_S\sim_{\Q}\cO_S(1)$.
\end{lemma}

\begin{proof}
Let $S=(g=0)_X$ with $g$ quasi-linear. After a change of variables we may assume that $g=x_i$ for some $i$, so that $S=(x_i=0)_X\subset\P':=(x_i=0)_{\P}\cong\P(a_j\mid j\ne i)$ and $S$ is a WCI of codimension $2$ in $\P'$. That $\P'$ is well-formed follows from the table of Section~\ref{sec:table}. Since $\Sing\P'\subset\Sing\P$, we have $S\cap\Sing\P'\subset X\cap\Sing\P$, which is finite because $X$ has only isolated singularities. Hence $\operatorname{codim}_S(S\cap\Sing\P')\ge2$ and $S$ is well-formed.
\end{proof}

\subsection{The method of Abban--Zhuang}

\begin{definition}\label{def:delta}
Let $X$ be an $n$-dimensional projective variety, $L$ a big $\Q$-line bundle on
$X$, and $\eta\in X$ a point (not necessarily closed) such that $X$ is klt at
$\eta$. Set $Z:=\overline{\{\eta\}}$. Let $E$ be a prime divisor over $X$, and
let $\pi\colon E\subset Y\to X$ be a birational morphism such that $Y$ is
normal and $E$ is $\Q$-Cartier. We set
\[
S(L;E):=\frac{1}{\vol_X(L)}\int_0^\infty\vol(\pi^*L-uE)\,du,
\]
and
\[
\delta_\eta(L)=\delta_Z(L):=\inf_E\frac{A_X(E)}{S(L;E)},
\]
where $E$ runs over the prime divisors over $X$ with $\eta\in C_X(E)$. We call
this the \emph{delta invariant at $\eta$}. Moreover, if $X$ has only klt
singularities, we set
\[
\delta(L):=\inf_E\frac{A_X(E)}{S(L;E)},
\]
where $E$ runs over the prime divisors over $X$. If $X$ is a $\Q$-Fano variety, we set
\[
\delta(X):=\delta(-K_X).
\]
\end{definition}

In this setting, the following proposition gives an inductive lower bound for the
delta invariant.

\begin{proposition}[{\cite[Lemma~4.1]{CFST26}}]\label{prop:inductive}
Let $X$ be an $n$-dimensional projective variety, $\eta\in X$ a point (not
necessarily closed), and $L$ a big $\Q$-line bundle on $X$. Let $a\in\Q_{>0}$
and let $Y\in|aL|$ be an irreducible and reduced divisor such that $\eta\in Y$,
$(X,Y)$ is plt at $\eta$, and $(K_X+Y)|_Y=K_Y$ around $\eta$. Then
\[
\delta_\eta(L)\ \ge\ \min\Bigl\{a(n+1),\ \frac{n+1}{n}\,\delta_\eta(L|_Y)\Bigr\}.
\]
\end{proposition}

We also recall an estimate on surfaces by means of plt flags.

\begin{definition}\label{def:okounkov}
Let $S$ be an irreducible normal surface and $L$ a big $\Q$-line bundle on $S$.
Suppose that there exist a projective normal surface $T$ with a birational
morphism $\pi\colon T\to S$ and a prime $\Q$-Cartier divisor $E\subset T$ such
that $-E$ is $\pi$-ample and $(T,E)$ is plt at every point of $E$. For a closed
point $q\in E$, we say that $q\lhd E\lhd S$ is a \emph{plt flag over $S$}.
We define the \emph{Okounkov body} of $L$ associated to $q\lhd E\lhd S$ as
follows. Set
\begin{align*}
\Gamma:=\Bigl\{\bigl(\ord_E(t),\ &\ord_q\bigl((\dirv(t)-\ord_E(t)E)|_E\bigr),\ m\bigr)\in\R^3\\
&\Bigm|\ m\in\Z_{\ge0},\ L^m\ \text{is Cartier},\ t\in H^0(\pi^*L^m)\setminus\{0\}\Bigr\},
\end{align*}
\[
\mathbf{O}:=\bigl(\text{closed convex cone generated by }\Gamma\bigr)\cap\bigl(\R^2\times\{1\}\bigr).
\]
Let $(b_1,b_2)$ be the barycenter of $\mathbf{O}$.

This definition agrees with that of \cite[Definition~4.9]{Fuj26}. Hence $\mathbf{O}$ is a
compact convex set with $\vol_{\R^2}(\mathbf{O})=\vol_S(L)/2$ and $b_1=S(L;E)$. We set
$S(L;E\triangleright q):=b_2$.
\end{definition}

\begin{lemma}\label{lem:zariski}
For $0\le u\le T(L;E)$, let $\pi^*L-uE=P(u)+N(u)$ be the Zariski decomposition,
with $P(u)$ the positive part and $N(u)$ the negative part. Then
\begin{align*}
\mathbf{O}=\bigl\{(x,y)\in\R^2\bigm| {}&0\le x\le T(L;E),\\
&\ord_q N(x)|_E\le y\le \ord_q N(x)|_E+\deg P(x)|_E\bigr\}.
\end{align*}
\end{lemma}

\begin{proof}
The proof of \cite[Theorem~6.4]{LMta09} applies verbatim.
\end{proof}

\begin{proposition}[{\cite[Theorem~12.3]{Fuj26}}]\label{prop:flag}
In the situation above, let $p\in S$ be a closed point with $p\in\pi(E)$, and
set $K_E+\Delta_E:=(K_T+E)|_E$. Then
\[
\delta_p(L)\ \ge\ \min\Bigl\{\frac{A_S(E)}{S(L;E)},\ \inf_{q\in E\cap\pi^{-1}(p)}
\frac{A_{E,\Delta_E}(q)}{S(L;E\triangleright q)}\Bigr\}.
\]
\end{proposition}

To bound $S(L;E)$ and $S(L;E\triangleright q)$ from above, we use the
following slightly more general version of \cite[Proposition~6.1]{CFST26}.

\begin{figure}[h]
\centering
\begin{tikzpicture}[>=stealth,scale=1]
\draw[->] (-0.4,0)--(6.6,0) node[right]{$x$};
\draw[->] (0,-0.4)--(0,3.9) node[above]{$y$};
\coordinate (A) at (0,1);
\coordinate (B) at (2,2.2);
\coordinate (C) at (4.6,3.0);
\coordinate (D) at (4.6,0.55);
\coordinate (E) at (2,0);
\draw (A)--(B)--(C);
\draw (C) .. controls (5.4,2.9) and (5.5,0.8) .. (D);
\draw (E)--(D);
\coordinate (P) at (5.9,3.4);
\draw[dotted,thick] (C)--(P)--(D);
\draw[dashed] (0,3.0)--(C);
\draw[dashed] (0,2.2)--(B);
\draw[dashed] (0,0.55)--(D);
\draw[dashed] (B)--(E);
\draw[dashed] (C)--(4.6,0);
\node[left] at (0,3.0) {$c_5$};
\node[left] at (0,2.2) {$c_2$};
\node[left] at (0,1.0) {$c_0$};
\node[left] at (0,0.55) {$c_4$};
\node[below] at (2,0) {$c_1$};
\node[below] at (4.6,0) {$c_3$};
\node at (3.2,1.4) {$\mathbf{O}$};
\end{tikzpicture}
\caption{The region $\mathbf{O}$ in Lemma~\ref{lem:convex}. As in \cite[Proposition~6.1]{CFST26}, the second bound (for $b_2$) is attained exactly when $\mathbf{O}$ is the union of the part over $0\le x\le c_3$ and the dotted triangle, whose apex has $x$-coordinate $c_3+\frac2B\bigl(V-\frac{(c_0+c_2)c_1}2-\frac{(c_2+B)(c_3-c_1)}2\bigr)$ and lies on the line through $(c_1,c_2)$ and $(c_3,c_5)$. In this case the first bound (for $b_1$) is also attained.}
\end{figure}
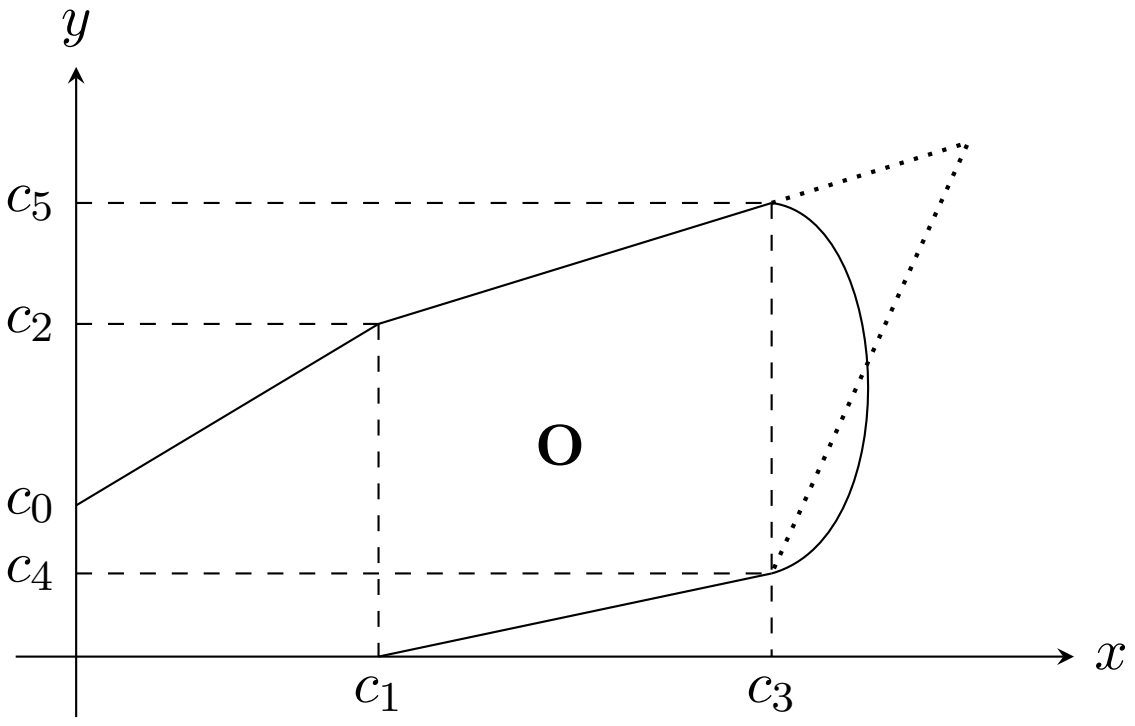

\begin{lemma}\label{lem:convex}
Let $c_0,c_1,c_2,c_3,c_4,c_5,V\in\R$ be real numbers such that $c_2,c_3,c_5,V$ are positive and
$c_0,c_1,c_4\ge0$, with
$c_2\ge c_0$, $c_5-c_4\ge c_2$ and $c_3>c_1$. (If $c_1=0$, the first set in the
following equality is read as empty.) Let $\mathbf{O}\subset\R^2$ be a compact
convex set with $\vol_{\R^2}(\mathbf{O})=V$ satisfying
\begin{align*}
\mathbf{O}\cap\{(x,y)\in\R^2\mid 0\le x\le c_3\}
={}&\Bigl\{(x,y)\in\R^2\Bigm| 0\le x\le c_1,\\
&\qquad0\le y\le \tfrac{c_2-c_0}{c_1}x+c_0\Bigr\}\\
&\cup\Bigl\{(x,y)\in\R^2\Bigm| c_1\le x\le c_3,\\
&\qquad\tfrac{c_4}{c_3-c_1}(x-c_1)\le y\le\\
&\qquad\qquad\tfrac{c_5-c_2}{c_3-c_1}(x-c_1)+c_2\Bigr\}.
\end{align*}
Set $A:=c_0c_1+c_2c_3$ and $B:=c_5-c_4$. Then the barycenter $(b_1,b_2)$ of
$\mathbf{O}$ satisfies
\[
b_1\le\frac{N_1}{6BV},\qquad b_2\le\frac{N_2}{6(c_3-c_1)BV},
\]
where
\begin{align*}
N_1&:=4V^2+2\{(2c_1+c_3)B-2A\}V+A^2-c_1B(c_0c_1+c_0c_3+c_2c_3),\\
N_2&:=4(c_5-c_2)V^2\\
&\quad+2\{2c_0c_1c_2+2c_1c_2c_4+c_1c_4^2+2c_2^2c_3-2c_2c_3c_4-c_3c_4^2\\
&\qquad\ -c_5(2c_0c_1+2c_1c_2+c_1c_4-c_3c_4)\}V+(c_4-c_2)A^2\\
&\quad+c_1B(c_0^2c_3+c_0c_1c_2+c_0c_1c_4+c_0c_2c_3\\
&\qquad-c_0c_3c_4+c_1c_2c_4+c_2^2c_3-c_2c_3c_4).
\end{align*}
\end{lemma}

\begin{proof}
If $c_1=0$, then $\mathbf{O}=\mathbf{O}''$ below and $V'=0$, so the argument below works with
$\mathbf{O}'=\emptyset$ (the terms involving $\mathbf{O}'$ vanish). Thus we may assume $c_1>0$.
Set $\mathbf{O}':=\{(x,y)\in\R^2\mid 0\le x\le c_1,\ 0\le y\le \frac{c_2-c_0}{c_1}x+c_0\}$
and $\mathbf{O}'':=\mathbf{O}\setminus\mathbf{O}'$. Let $V'$, $(b_1',b_2')$ and $V''$,
$(b_1'',b_2'')$ be the volumes and barycenters of $\mathbf{O}'$ and $\mathbf{O}''$,
respectively. Then $\mathbf{O}'$ and $\mathbf{O}''$ are compact convex sets, and
\begin{align*}
(b_1,b_2)&=\Bigl(\frac{V'b_1'+V''b_1''}{V'+V''},\ \frac{V'b_2'+V''b_2''}{V'+V''}\Bigr),\\
V'&=\frac{(c_0+c_2)c_1}{2},\qquad V''=V-\frac{(c_0+c_2)c_1}{2},
\end{align*}
and
\[
(b_1',b_2')=\Bigl(\frac{c_1(c_0+2c_2)}{3(c_0+c_2)},\ \frac{c_0^2+c_0c_2+c_2^2}{3(c_0+c_2)}\Bigr).
\]
Set $D:=c_3-c_1$. Furthermore, let $F\colon\R^2\to\R^2$,
$(x,y)\mapsto\bigl(x-c_1,\ y-\frac{c_4}{D}(x-c_1)\bigr)$. Then $F$ is a volume-preserving affine transformation with
\[
F(\mathbf{O}'')=\Bigl\{(x,y)\in\R^2\Bigm| 0\le x\le D,\ 0\le y\le \tfrac{c_5-c_2-c_4}{D}x+c_2\Bigr\},
\]
the barycenter of $F(\mathbf{O}'')$ is
\[
\Bigl(b_1''-c_1,\ b_2''-\frac{c_4}{D}(b_1''-c_1)\Bigr),
\]
and $\vol_{\R^2}(F(\mathbf{O}''))=V''$. Applying \cite[Proposition~6.1]{CFST26} to
$F(\mathbf{O}'')$ we obtain
\begin{align*}
b_1''-c_1&\le\frac{c_2^2D^2-4c_2DV''+2DBV''+4V''^2}{6BV''},\\
b_2''-\frac{c_4}{D}(b_1''-c_1)&\le\frac{-c_2^3D^2+4c_2^2DV''-4c_2V''^2+4BV''^2}{6DBV''}.
\end{align*}
Hence
\[
b_1=\frac{V'b_1'+V''b_1''}{V'+V''}\le\frac{N_1}{6BV},\qquad
b_2=\frac{V'b_2'+V''b_2''}{V'+V''}\le\frac{N_2}{6DBV}.
\]
\end{proof}

\begin{lemma}[{\cite[Lemma~3.2]{AZ23}}]\label{cor:AZ}
Let $S$ be a projective normal surface, $L$ an ample $\Q$-line bundle on $S$,
and $p\in S$ a smooth point. Then
\[
\delta_p(L)\ \ge\ \frac{3\,\varepsilon_p(L)}{(L^2)_S}.
\]
\end{lemma}

\begin{proof}
See \cite[Corollary~6.3]{CFST26} for a proof and a more general statement.
\end{proof}

\begin{lemma}\label{lem:seshadri}
Let $S$ be a normal projective surface, $L$ an ample $\Q$-Cartier divisor on $S$, and
$D_1,\dots,D_\ell$ effective $\Q$-Cartier $\Q$-divisors on $S$ with $D_i\sim_{\Q}a_iL$ for
some $a_i\in\Q_{>0}$. Put $a:=\max_ia_i$.
\begin{enumerate}[label=(\arabic*)]
\item Let $p\in S$ be a smooth point with $\mult_pD_i\ge1$ for all $i$, and let $C_1,\dots,C_m$
be all the irreducible and reduced curves through $p$ contained in $\bigcap_i\Supp D_i$. Then
\[
\varepsilon_p(L)\ \ge\ \min\Bigl\{\frac1a,\ \frac{(L\cdot C_j)_S}{\mult_pC_j}\ \Bigm|\ j=1,\dots,m\Bigr\}.
\]
In particular, if no irreducible and reduced curve through $p$ is contained in
$\bigcap_i\Supp D_i$, then $\varepsilon_p(L)\ge\frac1a$.
\item Let $\Gamma\subset S$ be an irreducible and reduced $\Q$-Cartier curve with $\Gamma\subset\Supp D_i$ for
all $i$, which is the only irreducible and reduced curve contained in $\bigcap_i\Supp D_i$. Put
$m_i:=\ord_\Gamma D_i>0$. Then $L-u\Gamma$ is nef for every $0\le u\le\min_i\frac{m_i}{a_i}$.
\end{enumerate}
\end{lemma}

\begin{proof}
(1) Let $C$ be an irreducible and reduced curve through $p$ other than $C_1,\dots,C_m$. Then
$C\not\subset\Supp D_i$ for some $i$, and
\[
(L\cdot C)_S=\frac{(D_i\cdot C)_S}{a_i}\ \ge\ \frac{\mult_pD_i\cdot\mult_pC}{a_i}\ \ge\ \frac{\mult_pC}{a}.
\]
Hence $\frac{(L\cdot C)_S}{\mult_pC}\ge\min\{\frac1a,\frac{(L\cdot C_j)_S}{\mult_pC_j}\}$ for every $C$, and the
claim follows since $\varepsilon_p(L)=\inf_C\frac{(L\cdot C)_S}{\mult_pC}$.

(2) Put $u_0:=\min_i\frac{m_i}{a_i}$ and fix $0\le u\le u_0$. Let $C\ne\Gamma$ be an irreducible and reduced curve.
Then $C\not\subset\Supp D_i$ for some $i$, so $D_i-m_i\Gamma$ is an effective divisor not containing $C$ and
$\bigl((a_iL-m_i\Gamma)\cdot C\bigr)_S=\bigl((D_i-m_i\Gamma)\cdot C\bigr)_S\ge0$. Since $(\Gamma\cdot C)_S\ge0$ and
$u\le\frac{m_i}{a_i}$, this gives $\bigl((L-u\Gamma)\cdot C\bigr)_S\ge\bigl((L-\tfrac{m_i}{a_i}\Gamma)\cdot C\bigr)_S\ge0$.
For $C=\Gamma$, the function $u\mapsto\bigl((L-u\Gamma)\cdot\Gamma\bigr)_S$ is linear, positive at $u=0$ as $L$ is ample,
and nonnegative at $u=u_0$: if $u_0=\frac{m_j}{a_j}$, then $\Gamma\not\subset\Supp(D_j-m_j\Gamma)$ by the definition of $m_j$, so
$\bigl((a_jL-m_j\Gamma)\cdot\Gamma\bigr)_S=\bigl((D_j-m_j\Gamma)\cdot\Gamma\bigr)_S\ge0$. Therefore it is nonnegative on $[0,u_0]$.
Thus $L-u\Gamma$ is nef.
\end{proof}

\begin{definition}[\cite{Oka14}]\label{def:distinguished}
Let $X=X_{d_1,d_2}\subset\P(a_0,\dots,a_5)$ be a well-formed and quasi-smooth Fano $3$-fold WCI of index $1$.
Suppose that, after a change of variables, the defining polynomials of $X$ can be
written as
\[
F_1=x_0x_5+G_1(x_0,\dots,x_4),\qquad F_2=x_1x_5+G_2(x_0,\dots,x_4).
\]
In this case we call $p_5$ a \emph{distinguished singular point} of $X$. We also
call each irreducible and reduced curve in $(x_0=x_1=0)_X$ a
\emph{flopping curve}.
\end{definition}

\begin{proposition}\label{prop:distinguished}
Let $X=X_{d_1,d_2}\subset\P(a_0,\dots,a_5)$ be a well-formed and quasi-smooth Fano $3$-fold WCI of index $1$, with $a_3\le a_4$ and
$a_3,a_4,a_5$ pairwise coprime. Let $p_5\in X$ be a distinguished singular point
with $\dim(x_0=x_1=x_2=0)_X=0$. Then
\[
\delta_{p_5}(\cO_X(1))\ \ge\ \min\Bigl\{4a_2,\ \frac{4a_1a_3}{d_2},\ \frac{4a_0a_3}{d_1}\Bigr\}.
\]
Assume further that $\frac{d_1}{a_0}\ge\frac{d_2}{a_1}$ and that $(x_0=x_2=0)_X$
is irreducible, and set
$n_q:=\frac1{a_0}\ord_q\bigl((G_1(0,0,0,x_3,x_4)=0)_{\P(a_3,a_4)}\bigr)$
for each $q\in\P(a_3,a_4)$. Then
\begin{align*}
\delta_{p_5}(\cO_X(1))\ \ge\ \min\Bigl\{&4a_2,\ \frac{4a_0a_1(a_3+a_4)}{a_1d_1+a_0d_2},\\
&\inf_{q\in\P(a_3,a_4)\setminus\{p_3,p_4\}}\frac{4a_1a_3a_4d_1}{d_1d_2+a_3a_4(a_1d_1-a_0d_2)n_q},\\
&\frac{4a_1a_3a_4d_1}{a_i\bigl(d_1d_2+a_3a_4(a_1d_1-a_0d_2)n_{p_i}\bigr)}\ (i=3,4)\Bigr\}\\
\ge\ \min\Bigl\{&4a_2,\ \frac{4a_0a_1(a_3+a_4)}{a_1d_1+a_0d_2},\ \frac{4a_0a_3a_4}{d_1},\\
&\frac{4a_1a_3a_4d_1}{a_i\bigl(d_1d_2+a_3a_4(a_1d_1-a_0d_2)n_{p_i}\bigr)}\ (i=3,4)\Bigr\}.
\end{align*}
\end{proposition}

\begin{proof}
By symmetry we may assume that $\frac{d_1}{a_0}\ge\frac{d_2}{a_1}$.
Set $S:=(x_2=0)_X$. Then $S$ is quasi-smooth at $p_5$, and normal by
Lemma~\ref{lem:ishii}. The surface $S$ has a
$\frac1{a_5}(a_3,a_4)$-singularity at $p_5$. Set $C_0:=(x_0=0)_S$ and $C_1:=(x_1=0)_S$. Let
$\pi\colon E\subset T\to p_5\in S$ be the weighted blow-up at $p_5$ with weights
$\frac1{a_5}(a_3,a_4)$, and write
\[
\pi_*^{-1}C_i\sim\pi^*(\cO_X(a_i)|_S)-t_iE,\qquad t_i\in\R_{\ge0},\ i=0,1 .
\]
Next, write
\begin{align*}
F_1&=x_0(x_5+h_1)+x_1h_1'+G_1',\qquad h_i,h_i'\in\C[x_0,x_1,x_2,x_3,x_4],\ i=1,2,\\
F_2&=x_1(x_5+h_2)+x_0h_2'+G_2',\qquad G_i'\in\C[x_2,x_3,x_4],\ i=1,2.
\end{align*}
Then on $X$ we have
\[
x_0\{(x_5+h_1)(x_5+h_2)-h_1'h_2'\}+(x_5+h_2)G_1'-h_1'G_2'=0 .
\]
Since $\ord_Eh_1'\ge\frac{d_1-a_1}{a_5}$ for degree reasons and
$\ord_EG_2'(0,x_3,x_4)\ge\frac{a_1}{a_5}$, we get
$\ord_E(h_1'G_2'=0)_S\ge\frac{d_1}{a_5}$, and hence $t_0\ge\frac{d_1}{a_5}$.
Similarly, $t_1\ge\frac{d_2}{a_5}$. In fact, equality holds in both inequalities.
Since $\dim(x_0=x_1=x_2=0)_X=0$, the curves $C_0$ and $C_1$ have no common component, and
hence neither do $\pi_*^{-1}C_0$ and $\pi_*^{-1}C_1$. Therefore
\[
0\le(\pi_*^{-1}C_0\cdot\pi_*^{-1}C_1)_T
=\frac{d_1d_2}{a_3a_4a_5}-t_0t_1\cdot\frac{a_5}{a_3a_4},
\]
that is, $t_0t_1\le\frac{d_1d_2}{a_5^2}$. Together with $t_0\ge\frac{d_1}{a_5}$ and $t_1\ge\frac{d_2}{a_5}$, this
forces $t_0=\frac{d_1}{a_5}$ and $t_1=\frac{d_2}{a_5}$.
By our assumption,
\[
\dim\Bigl\{\Supp\Bigl(\tfrac{a_1}{a_0}\pi_*^{-1}C_0+\tfrac{a_1}{a_5}\bigl(\tfrac{d_1}{a_0}-\tfrac{d_2}{a_1}\bigr)E\Bigr)\cap\Supp(\pi_*^{-1}C_1)\Bigr\}=0,
\]
so $\pi^*(\cO_X(a_1)|_S)-\frac{d_2}{a_5}E$ is nef. Hence
\begin{align*}
\varepsilon(\cO_X(1)|_S;E)&:=\max\{t\mid\pi^*(\cO_X(1)|_S)-tE\ \text{is nef}\}=\frac{d_2}{a_1a_5},\\
T(\cO_X(1)|_S;E)&=\frac{d_1}{a_0a_5}.
\end{align*}
By Proposition~\ref{prop:inductive} and \cite[Corollary~6.2]{CFST26},
\begin{align*}
\delta_{p_5}(\cO_X(1))&\ge\min\Bigl\{4a_2,\ \tfrac43\delta_{p_5}(\cO_X(1)|_S)\Bigr\}\\
&\ge\min\Bigl\{4a_2,\ \frac{4\varepsilon(\cO_X(1)|_S;E)}{(\cO_X(1)|_S)^2\,a_4}\Bigr\}
=\min\Bigl\{4a_2,\ \frac{4a_0a_3}{d_1}\Bigr\}.
\end{align*}

Now assume in addition that $C_0$ is irreducible. By the above argument,
$P:=\pi^*(\cO_X(1)|_S)-\frac{d_2}{a_1a_5}E$ is nef, and $N:=\frac1{a_0}\pi_*^{-1}C_0$ is
irreducible and negative definite. For $0\le u\le\frac{d_1}{a_0a_5}$ let
$\pi^*\cO_X(1)|_S-uE=P(u)+N(u)$ be the Zariski decomposition, with $P(u)$ the
positive part and $N(u)$ the negative part. Then
\[
P(u)=\begin{cases}
\pi^*(\cO_X(1)|_S)-uE & \text{if }0\le u\le\dfrac{d_2}{a_1a_5},\\[3mm]
\dfrac{a_1d_1-a_0a_1a_5u}{a_1d_1-a_0d_2}\,P & \text{if }\dfrac{d_2}{a_1a_5}\le u\le\dfrac{d_1}{a_0a_5},
\end{cases}
\]
\[
N(u)=\begin{cases}
0 & \text{if }0\le u\le\dfrac{d_2}{a_1a_5},\\[3mm]
\dfrac{a_0a_1a_5u-a_0d_2}{a_1d_1-a_0d_2}\,N & \text{if }\dfrac{d_2}{a_1a_5}\le u\le\dfrac{d_1}{a_0a_5}.
\end{cases}
\]
Let $q_3,q_4$ be the points of $E\cong\P(a_3,a_4)$ corresponding to
$[1:0]$ and $[0:1]$, respectively. By Propositions~\ref{prop:inductive} and~\ref{prop:flag},
\begin{align*}
\delta_{p_5}(\cO_X(1))&\ge\min\Bigl\{4a_2,\ \tfrac43\delta_{p_5}(\cO_X(1)|_S)\Bigr\}\\
&\ge\min\Bigl\{4a_2,\ \frac{4(a_3+a_4)}{3a_5\,S(\cO_X(1)|_S;E)},\\
&\qquad\inf_{q\in E\setminus\{q_3,q_4\}}\frac{4}{3S(\cO_X(1)|_S;E\triangleright q)},\\
&\qquad\frac{4}{3a_i\,S(\cO_X(1)|_S;E\triangleright q_i)}\ (i=3,4)\Bigr\}.
\end{align*}
By \cite[Corollary~9.1]{Fuj26},
\begin{align*}
S(\cO_X(1)|_S;E)&=\frac{2}{\vol_S(\cO_X(1)|_S)}\int_0^{\frac{d_1}{a_0a_5}}u\,(P(u)\cdot E)_T\,du\\
&=\frac{2a_0a_1a_3a_4a_5}{d_1d_2}\Bigl(\int_0^{\frac{d_2}{a_1a_5}}\frac{a_5}{a_3a_4}u^2\,du\\
&\qquad+\int_{\frac{d_2}{a_1a_5}}^{\frac{d_1}{a_0a_5}}u\cdot\frac{d_2}{a_1a_3a_4}\cdot\frac{a_1d_1-a_0a_1a_5u}{a_1d_1-a_0d_2}\,du\Bigr)\\
&=\frac{a_1d_1+a_0d_2}{3a_0a_1a_5},
\end{align*}
and
\begin{align*}
S(\cO_X(1)|_S;E\triangleright q)
&=\frac{2}{\vol_S(\cO_X(1)|_S)}\int_0^{\frac{d_1}{a_0a_5}}(P(u)\cdot E)_T\\
&\qquad\cdot\Bigl(\tfrac12(P(u)\cdot E)_T+\ord_q(N(u)|_E)\Bigr)du\\
&=\frac{2a_0a_1a_3a_4a_5}{d_1d_2}\Bigl(\int_0^{\frac{d_2}{a_1a_5}}\frac12\Bigl(\frac{a_5}{a_3a_4}u\Bigr)^2du\\
&\qquad+\int_{\frac{d_2}{a_1a_5}}^{\frac{d_1}{a_0a_5}}\frac{d_2}{a_1a_3a_4}\cdot\frac{a_1d_1-a_0a_1a_5u}{a_1d_1-a_0d_2}\\
&\qquad\qquad\cdot\Bigl\{\frac{d_2}{2a_1a_3a_4}\cdot\frac{a_1d_1-a_0a_1a_5u}{a_1d_1-a_0d_2}\\
&\qquad\qquad\qquad+\frac{a_0a_1a_5u-a_0d_2}{a_1d_1-a_0d_2}\,n_q\Bigr\}du\Bigr)\\
&=\frac{d_1d_2+a_3a_4(a_1d_1-a_0d_2)n_q}{3a_1a_3a_4d_1}.
\end{align*}
In addition, for each $q\in E$ we have
$\ord_q(N|_E)\le(N\cdot E)_T=\frac{d_1}{a_0a_3a_4}$, and the claim follows.
\end{proof}

In the table of Section~\ref{sec:table}, suppose that $(n_0,n_1,n_2,n_3,n_4,n_5)$ is
listed in the column $(a_0,\dots,a_5)/(a,n)$ for a singular point. Then this point is a
distinguished singular point, and the above proposition applies to it with
$(a_0,a_1,a_2,a_3,a_4,a_5)=(n_0,n_1,n_2,n_3,n_4,n_5)$. In particular, the delta
invariant at this point is at least $\frac43$.

\begin{example}\label{ex:no2}
Let $X=X_{3,3}\subset\P(1,1,1,1,1,2)$ be a member of \No~$2$. The point
$p=p_5$ is the $\frac12(1,-1,1)$ singularity of $X$. If $F_1,F_2$ are the
defining equations of $X$, then after a change of variables we may write
\[
F_1=x_0x_5+G_1(x_0,\dots,x_4),\qquad F_2=x_1x_5+G_2(x_0,\dots,x_4).
\]
By Lemma~\ref{lem:ishii} we have $\dim(x_0=x_1=0)_X=1$. Moreover,
since $(x_0=x_1=x_2=x_3=x_4=0)_X=\{p_5\}$, we may assume, after a change of
variables, that $\dim(x_0=x_1=x_2=0)_X=0$. Applying
Proposition~\ref{prop:distinguished} with $(a_0,a_1,a_2,a_3,a_4,a_5)=(1,1,1,1,1,2)$,
we obtain $\delta_{p_5}(\cO_X(1))\ge\frac43$.
\end{example}

\begin{definition}\label{def:orbmult}
Let $p\in X$ be a germ of a cyclic quotient singularity and $D$ an effective
$\Q$-divisor on $X$. Let $\mu\colon Y\to X$ be the index $1$ cover and $q$ the
preimage of $p$. We set $\orbmult_pD:=\mult_q\mu^*D$ and call it the
\emph{orbifold multiplicity} of $D$ at $p$.
\end{definition}

\begin{proposition}\label{prop:quotient}
Let $d_1,d_2,a_0,\dots,a_5,a,r,n\in\Z_{>0}$, and let
$X=X_{d_1,d_2}\subseteq\P(a_0,\dots,a_5)_{x_0,\dots,x_5}$ be a well-formed and
quasi-smooth WCI of codimension $2$, none of whose defining equations is
quasi-linear. Let $p\in X$ be a quotient singular point of index $r$, and let
$S\in|\mathfrak{m}_p\cO_X(a)|$ be a quasi-hyperplane that is quasi-smooth at $p$.
Assume that $S$ is well-formed.
Let $g_1,\dots,g_\ell\in\C[x_0,\dots,x_5]$ be quasi-homogeneous polynomials such
that $g_i(p)=0$ for all $1\le i\le\ell$ and $\max\{\deg g_i\mid 1\le i\le\ell\}\le n$,
and let $C_1,\dots,C_m$ be all the irreducible and reduced curves through $p$
contained in $(g_1=g_2=\cdots=g_\ell=0)_X$. Then
\[
\delta_p(\cO_X(1))\ \ge\ \min\Bigl\{4a,\ \frac{4\prod_{i=0}^5a_i}{d_1d_2\,a\,r\,n},\
\frac{4\prod_{i=0}^5a_i\,(\cO_X(1)\cdot C_j)_X}{d_1d_2\,a\cdot\orbmult_pC_j}\ \Bigm|\ j=1,\dots,m\Bigr\}.
\]
\end{proposition}

\begin{proof}
We only treat the case $p=[0:0:0:0:1:1]$, $r=\gcd(a_4,a_5)$ and $\gcd\bigl(a_4,\frac{a_5}{r}\bigr)=1$.
The other cases can be proved in the same way, by repeating the following construction of a
cyclic covering to construct the index $1$ cover locally. By Lemma~\ref{lem:ishii}, $S$ is normal; in particular, it is
prime and $\Q$-Cartier. We define a morphism
\begin{align*}
\pi_0\colon\P\bigl(a_0,a_1,a_2,a_3,a_4,\tfrac{a_5}{r}\bigr)_{y_0,\dots,y_5}&\to\P(a_0,\dots,a_5),\\
[y_0:\cdots:y_4:y_5]&\mapsto[y_0:\cdots:y_4:y_5^{\,r}],
\end{align*}
and set $T_0:=\pi_0^{-1}(S)_{\mathrm{red}}$%
. Let $T$ be the normalization of $T_0$, and let $\pi\colon T\to S$ be the morphism
induced by $\pi_0$. Since $\pi$ is the index $1$ cover at $p$,
$T$ is irreducible. Also, setting $\Delta:=\frac{r-1}{r}(x_5=0)_S$, we have
$K_T=\pi^*(K_S+\Delta)$. Since $p\notin\Supp\Delta$, the surface $T$ is klt at
the preimage $q$ of $p$. For an irreducible and reduced curve $C$ on $S$, write $\pi^{-1}(C)=\bigcup_{i=1}^kC_i$ with $C_i$
irreducible and reduced curves and $C_i\neq C_j$ for $i\ne j$. Since the $C_i$
are permuted by the natural action of $\mu_r$ on $T$,
\[
\frac{(\pi^*(\cO_X(1)|_S)\cdot C_i)_T}{\mult_q C_i}
=\frac{(\pi^*(\cO_X(1)|_S)\cdot\sum_{i=1}^kC_i)_T}{\mult_q\sum_{i=1}^kC_i}
=\frac{r\,(\cO_X(1)|_S\cdot C)_S}{\orbmult_pC}
\]
holds for every $1\le i\le k$. Hence
\[
\varepsilon_q\bigl(\pi^*(\cO_X(1)|_S)\bigr)=\inf_{p\in C}\frac{r\,(\cO_X(1)|_S\cdot C)_S}{\orbmult_pC},
\]
where $C$ runs over the irreducible and reduced curves on $S$ passing through $p$. Suppose that
$C$ is none of $C_1,\dots,C_m$. Then some $g_i$ does not vanish identically on $C$. Set $D_i:=(g_i=0)_X\sim_{\Q}\cO_X(\deg g_i)$; then
$C\not\subset\Supp(D_i)$. Since both $X$ and $S$ are smooth outside a closed subset of codimension at least $2$,
$D_i|_S$ is a Weil divisor, so $\orbmult_pD_i|_S\ge1$. Therefore
\begin{align*}
\frac{(\cO_X(1)|_S\cdot C)_S}{\orbmult_pC}&=\frac{(D_i|_S\cdot C)_S}{\deg(g_i)\,\orbmult_pC}\\
&\ge\frac{\orbmult_p(D_i|_S)\cdot\orbmult_pC}{r\deg(g_i)\,\orbmult_pC}
\ge\frac1{rn}.
\end{align*}
Thus, by \cite[Proposition~4.4]{ST25} and Corollary~\ref{cor:AZ} (noting that $p\notin\Delta$),
\begin{align*}
\delta_p(\cO_X(1)|_S)&\ge\delta_q\bigl(\pi^*\cO_X(1)|_S\bigr)
\ge\frac{3\,\varepsilon_q(\pi^*\cO_X(1)|_S)}{\bigl((\pi^*\cO_X(1)|_S)^2\bigr)_T}\\
&\ge\min\Bigl\{\frac{3\prod_{i=0}^5a_i}{d_1d_2\,a\,r\,n},\
\frac{3\prod_{i=0}^5a_i\,(\cO_X(1)\cdot C_j)_X}{d_1d_2\,a\cdot\orbmult_pC_j}\ \Bigm|\ j=1,\dots,m\Bigr\}.
\end{align*}
The claim now follows from Proposition~\ref{prop:inductive}.
\end{proof}

In the table of Section~\ref{sec:table}, suppose that $(b,m)$ is listed in the column
$(a_0,\dots,a_5)/(a,n)$ for a singular point. Then the above proposition
applies to this point with $(a,n)=(b,m)$.
Only the $\frac15$ singularity of \No~$27$ and the $\frac17$ singularities of
\No~$34$, $38$, $39$ and $46$ are distinguished singular points, and at these points the delta
invariant is at least $\frac43$.
Except for the $\frac12$ singularity of \No~$12$, the $\frac13$ singularity of
\No~$22$, the $\frac14$ singularity of \No~$33$ and the $\frac13$ singularity of
\No~$70$, the set of curves $C_1,\dots,C_m$ in the proposition can be taken to be
empty.

\begin{example}\label{ex:no70}
Let $X=X_{14,16}\subset\P(1,3,4,5,7,11)$ be a member of \No~$70$. The point
$p_1\in X$ is a $\frac13$ singularity. For general $\alpha\in\C$, the surface
$S:=(x_2+\alpha x_0x_1=0)\in|\mathfrak{m}_{p_1}\cO_X(4)|$ is quasi-smooth at $p_1$.
After a change of variables, we have $\dim(x_0=x_2=x_3=0)_X=0$ or $1$, and in the
latter case the only curve in $(x_0=x_2=x_3=0)_X$ is
$\Gamma:=(x_0=x_2=x_3=x_1x_5+x_4^2=0)_{\P}$. In the former case there is no such
curve, and the estimate below holds a fortiori. Here $x_3,x_4$ give
coordinates of the index $1$ cover of $S$ at $p_1$, and since
$\Gamma\subset(x_3=0)_X$, we have $\orbmult_{p_1}\Gamma=1$. Also,
$(\cO_X(1)\cdot\Gamma)_X=\frac{2}{33}$. Hence, applying
Proposition~\ref{prop:quotient} with $(a,n)=(4,5)$, we obtain
\[
\delta_{p_1}(\cO_X(1))\ge\min\Bigl\{16,\ \frac{11}{8},\ \frac54\Bigr\}=\frac54 .
\]
\end{example}

The following is a codimension $2$ analogue of a result of \cite{ST25}.

\begin{proposition}\label{prop:ST}
Let $X=X_{d_1,d_2}\subseteq\P(a_0,\dots,a_{n+2})$ be a well-formed and
quasi-smooth WCI of codimension $2$, with $n\ge3$, $1=a_0\le a_1\le\cdots\le a_n$,
$a_{n+1},a_{n+2}>1$ and $(x_0=\cdots=x_n=0)_X=\emptyset$. Assume that none of the
defining equations of $X$ is quasi-linear. Then
\[
\delta(\cO_X(1))\ \ge\ \frac{(n+1)\,a_{n+1}a_{n+2}}{d_1d_2}.
\]
Moreover, if $X$ is $\Q$-Fano of index $\ell_X$ and
$\frac{(n+1)a_{n+1}a_{n+2}}{d_1d_2}\ge\ell_X$, then $X$ is K-stable.
\end{proposition}

\begin{proof}
The proof follows \cite[Sections~3--5]{ST25}, and we spell out the points where the
codimension $2$ makes a difference. We write $\P:=\P(a_0,\dots,a_{n+2})$ and
$B_1:=\Bs|\cO_X(1)|$. For a point $p$, $\delta_p(L)$ is the local delta invariant.

\medskip\noindent\textbf{Step 1.}
In this step, $X=X_{d_1,d_2}\subset\P$ is a well-formed WCI with $n\ge3$,
\[
1=a_0=\cdots=a_{c-1}<a_c\le\cdots\le a_n\quad(c\ge1),\qquad a_{n+1},a_{n+2}>1,
\]
and $X\cap(x_0=\cdots=x_n=0)=\emptyset$. Assume that $p_0:=[1:0:\cdots:0]$ lies in $X$, and put
$V_n:=(x_1=\cdots=x_n=0)\cap X$. The set $V_n$ is finite: otherwise it would contain
a curve, which meets $(x_0=0)$ at a point of $X\cap(x_0=\cdots=x_n=0)=\emptyset$.

\begin{claim}\label{claim:hyp}
Let $M$ be a finite set with $M\cap(B_1\cup V_n)=\emptyset$ and
$\operatorname{NQS}(X)\subseteq B_1\cup M$. Put
\[
W_0:=\bigoplus_{k=1}^n\C\,x_0^{a_n-a_k}x_k\ \oplus\ \bigoplus_{j=1}^{c-1}\C\,x_j^{a_n}
\ \subseteq\ H^0(\mathfrak m_{p_0}\otimes\cO_X(a_n)).
\]
Then for a general $G\in W_0$, the hypersurface $H=(G=0)_X\in|\mathfrak m_{p_0}\otimes\cO_X(a_n)|$
satisfies $\operatorname{NQS}(H)\subseteq B_1$.
\end{claim}

\begin{proof}
Since $\Bs W_0\subseteq B_1\cup V_n$ and $M\cap(B_1\cup V_n)=\emptyset$, Bertini's
theorem shows that $H$ is quasi-smooth on $X\setminus(B_1\cup V_n)$.
Let $Q\in V_n\setminus B_1$. Since $V_n\cap M=\emptyset$, $X$ is quasi-smooth at $Q$,
so there are $i\ne j$ with
\[
\operatorname{rank}\begin{pmatrix}\partial_iF_1&\partial_jF_1\\\partial_iF_2&\partial_jF_2\end{pmatrix}(Q)=2.
\]
Since $n\ge3$, there is $k\in\{1,\dots,n\}\setminus\{i,j\}$. As $G$ is general, the monomial
$x_0^{a_n-a_k}x_k$ appears in $G$ with a general coefficient, so
\[
\operatorname{rank}\begin{pmatrix}
\partial_iF_1&\partial_jF_1&\partial_kF_1\\
\partial_iF_2&\partial_jF_2&\partial_kF_2\\
\partial_iG&\partial_jG&\partial_kG\end{pmatrix}(Q)=3,
\]
and $H$ is quasi-smooth at $Q$.
\end{proof}

Here the assumption $n\ge3$ is used to find $k$: in codimension $2$ one needs three
indices $i,j,k$ instead of two.

\begin{claim}\label{claim:flag}
Assume moreover $a_1=1$, and let $p\in X\setminus(x_0=0)_X$ and
$J:=\{3,\dots,n\}$. Let $M\subseteq(x_0=0)_X$ be a finite set with
$\operatorname{NQS}(X)\subseteq B_1\cup M$. Then $X$ is normal, and there are
$H_j\in|\mathfrak m_p\cO_X(a_j)|$ $(j\in J)$ such that
\begin{enumerate}[label=(\roman*)]
\item $\Gamma_i:=\bigcap_{j\in J,\,j\ne i}H_j$ is normal for $i\in J$;
\item $\operatorname{codim}_{\Gamma_i}(Z_{H_i}\cap\Gamma_i)\ge2$ and $p\notin Z_{H_i}$,
where $Z_{H_i}$ is the locus where $H_i$ is not Cartier. If $a_2=1$ we can take
$\operatorname{codim}_{\Gamma_i}(Z_{H_i}\cap\Gamma_i)\ge3$.
\end{enumerate}
\end{claim}

\begin{proof}
After a change of coordinates, $p=p_0$, and we may assume $M\cap B_1=\emptyset$. Put
$C:=(x_0=\cdots=x_n=0)\subset(x_0=x_1=0)\cong\P(a_2,\dots,a_{n+2})$. Then
$X\cap C=\emptyset$ and $B_1\subseteq(x_0=x_1=F_1=F_2=0)\subsetneq(x_0=x_1=0)$;
the inclusion is proper and drops the dimension by at least $2$, so
$\operatorname{codim}_X\operatorname{NQS}(X)\ge2$. Since $X$ is Cohen--Macaulay, $X$ is
normal.

Since $V_n\cap(x_0=0)_X=\emptyset$ and $M\cap V_n\subseteq X\cap C=\emptyset$,
Claim~\ref{claim:hyp} gives $H_n=(G_n=0)_X\in|\mathfrak m_p\cO_X(a_n)|$ with
$\operatorname{NQS}(H_n)\subseteq B_1$, and $G_n|_C\equiv0$ by the definition of $W_0$. Then $G_n=x_n+\cdots$, so $(x_0=x_1=G_n=0)\cong\P(a_2,\dots,a_{n-1},a_{n+1},a_{n+2})$, and
\[
H_n\cap\operatorname{Sing}\P\subseteq(x_0=x_1=F_1=F_2=G_n=0)\subsetneq(x_0=x_1=G_n=0).
\]
Since $C\subseteq(x_0=x_1=G_n=0)$ and $X\cap C=\emptyset$, the dimension drops by at least
$2$, so $\operatorname{codim}_{H_n}(H_n\cap\operatorname{Sing}\P)\ge2$. Regarding $(G_n=0)\cong
\P(a_0,\dots,a_{n-1},a_{n+1},a_{n+2})$ as the ambient space and $H_n$ as $X$, the same
argument gives $\operatorname{codim}_{H_n}\operatorname{NQS}(H_n)\ge2$, so $H_n$ is normal. As
$Z_{H_n}\cap\Gamma_n\subseteq\Gamma_n\cap\operatorname{Sing}\P$, we get~(ii) for $i=n$. By the choice of
$G_n$ we have $\Bs|\cO_{H_n}(1)|\subseteq B_1$ and
$\operatorname{Sing}(G_n=0)\subseteq\operatorname{Sing}\P$, so the same argument applies to the
other $\Gamma_i$ by induction. If $a_2=1$, the same estimates give codimension~$3$.
\end{proof}

\medskip\noindent\textbf{Step 2.}

\begin{claim}\label{claim:AZ}
Let $X$ be a normal $\Q$-Gorenstein projective variety of dimension $n\ge3$ and $L$ an ample
$\Q$-Cartier divisor such that $\cO_X(kL)$ is Cohen--Macaulay for all $k$. Let $p\in X$ be a smooth
point and $H_j\in|\mathfrak m_p\cO_X(m_jL)|$ $(j=1,\dots,n-2)$ with $\Gamma_j:=H_1\cap\cdots\cap H_j$ normal
for all $j$, $p\notin Z_{H_j}$, $\operatorname{codim}_{\Gamma_{j-1}}(Z_{H_j}\cap\Gamma_{j-1})\ge3$, and put
$S:=\Gamma_{n-2}$, which is smooth at $p$. Assume that $L|_S$ is a Weil divisor on $S$, and let
$\mathcal{L}$ be the linear system of effective Weil divisors $D\sim L|_S$ on $S$ passing through $p$.
If $p$ is an isolated point of $\Bs|\mathcal{L}|$,
then
\[
\delta_p(L)\ \ge\ \min\Bigl\{n+1,\ \frac{n+1}{m_1\cdots m_{n-2}\,(L^n)_X}\Bigr\},
\]
and if equality holds, $\delta_p(L)<n+1$ and $(L|_S^2)_S>1$, then every valuation computing
$\delta_p(L)$ is $\ord_E$ for a prime divisor $E$ on $X$.
\end{claim}

\begin{proof}
By Proposition~\ref{prop:inductive}, repeated use of the Abban--Zhuang inequality gives
$\delta_p(m_1L)\ge\min\{n+1,\frac{n+1}n\delta_p(m_1L|_{H_1})\}$, and hence
$\delta_p(L)\ge\min\{n+1,\frac{n+1}3\delta_p(L|_S)\}$. By Corollary~\ref{cor:AZ},
$\delta_p(L|_S)\ge\frac{3\varepsilon_p(L|_S)}{(L|_S^2)_S}$ and $(L|_S^2)_S=m_1\cdots m_{n-2}(L^n)_X$,
so it suffices to show $\varepsilon_p(L|_S)\ge1$. For an irreducible and reduced curve $C\ni p$ on $S$,
by assumption there is $D\in\mathcal{L}$ with $C\not\subseteq D$, so $\mult_pD\ge1$ since $S$ is smooth at $p$, and hence
$\frac{(L|_S\cdot C)_S}{\mult_pC}\ge\frac{\mult_pD\cdot\mult_pC}{\mult_pC}\ge1$.

Suppose now that equality holds, $\delta_p(L)<n+1$ and $(L|_S^2)_S>1$. Then $\varepsilon_p(L|_S)=1$ and
$\delta_p(L|_S)=\frac{3\varepsilon_p(L|_S)}{(L|_S^2)_S}$. Since $\sqrt{(L|_S^2)_S}>1=\varepsilon_p(L|_S)$, the equality case $\varepsilon_p(L|_S)=\sqrt{(L|_S^2)_S}$ of \cite[Lemma~3.2]{AZ23} is excluded. Thus the other case holds: there is a unique irreducible curve $C\ni p$ on $S$ with
$L|_S\equiv T\,C$, and $\ord_C$ is the only valuation computing $\delta_p(L|_S)$. Going back through the inequalities above by Proposition~\ref{prop:inductive}, we see that every valuation computing $\delta_p(L)$ is $\ord_E$ for a prime divisor $E$ on $X$.
\end{proof}

\medskip\noindent\textbf{Step 3.}
Let $p\in X$. We show $\delta_p(\cO_X(1))\ge\frac{(n+1)a_{n+1}a_{n+2}}{d_1d_2}=:\gamma$.

\emph{Case $a_n=1$.} Then $a_0=\cdots=a_n=1$, so after a change of coordinates $p=p_0$. Claim~\ref{claim:flag} and
Claim~\ref{claim:AZ} (with $m_j=1$ and $(\cO_X(1)^n)=\frac{d_1d_2}{a_{n+1}a_{n+2}}$) give
\[
\delta_p(\cO_X(1))\ge\frac{n+1}{(\cO_X(1)^n)}=\gamma .
\]

\emph{Case $a_n>1$.} If $p\in B_1$, then, since $X\cap(x_0=\cdots=x_n=0)=\emptyset$, the $k$-th coordinate of $p$ is nonzero for some
$k\le n$ with $a_k>1$; if $p\notin B_1$, we may arrange this by a change of coordinates $x_k\mapsto x_k+\lambda x_0^{a_k}$.
Write $1=a_0=\cdots=a_{c_1-1}<a_{c_1}\le\cdots\le a_n$ and let $\delta_k$ be the linear system in
$|\cO_X(a_k)|$ spanned by $x_0^{a_k},\dots,x_{c_1-1}^{a_k},x_k$. Then $\Bs(\delta_k)\subseteq B_1\cap(x_k=0)=:L_k$,
so for a general $G_k\in\C[x_0,\dots,x_{c_1-1}]$ of degree $a_k$ the hypersurface
$H_k:=(x_k+G_k=0)_X$ is quasi-smooth outside $L_k$, and $\operatorname{NQS}(H_k)$ is finite by Lemma~\ref{lem:ishii}.
Let
\[
\begin{gathered}
\pi\colon\P':=\P(a_0,\dots,a_{k-1},1,a_{k+1},\dots,a_{n+2})_{w_0,\dots,w_{n+2}}\longrightarrow\P,\\
[w_0:\cdots:w_{n+2}]\mapsto[w_0:\cdots:w_{k-1}:w_k^{a_k}-G_k(w_0,\dots,w_{c_1-1}):w_{k+1}:\cdots:w_{n+2}],
\end{gathered}
\]
and $W:=\pi^{-1}(X)$. Then $\pi|_W\colon W\to X$ is a finite cyclic cover branched along $H_k$, and
$K_W=\pi^*\bigl(K_X+\frac{a_k-1}{a_k}H_k\bigr)$. We have
$W\cap(w_0=\cdots=w_n=0)=\emptyset$ because its image lies in $X\cap(x_0=\cdots=x_n=0)=\emptyset$, and $W$ is well-formed
because $\pi(W\cap\operatorname{Sing}\P')\subseteq X\cap\operatorname{Sing}\P$. Moreover
$\pi^{-1}(L_k)=\Bs|\cO_W(1)|$ and $\operatorname{NQS}(W)\subseteq\pi^{-1}(\operatorname{NQS}(H_k))$, which is finite; in particular $\operatorname{NQS}(W)\subseteq\Bs|\cO_W(1)|$, and $W$ is normal by the argument of
Claim~\ref{claim:flag}. Take $q\in\pi^{-1}(p)$. Since $G_k$ is general and $p\notin H_k$, we have $q_k\ne0$, so
$q\notin\Bs|\cO_W(1)|$, and $W$ is klt at $q$. As $p\notin H_k$, \cite[Proposition~4.4]{ST25} applied to the cover $\pi|_W\colon W\to X$ (which satisfies
$K_W=\pi^*(K_X+\frac{a_k-1}{a_k}H_k)$) gives
\[
\delta_q(\cO_W(1))\le\delta_p(\cO_X(1)),
\]
and, if equality holds and every valuation computing $\delta_q(\cO_W(1))$ is a prime divisor on $W$, then some prime divisor on $X$ computes
$\delta_p(\cO_X(1))$.
\begin{enumerate}[label=(\roman*)]
\item Suppose $a_1=1$. Then $w_0,w_1,w_k$ are three coordinates of $\P'$ of weight $1$ (recall $a_0=a_1=1$ and $k\ge2$), and we apply Claim~\ref{claim:flag} and
Claim~\ref{claim:AZ} to $W$, with $w_0,w_1,w_k$ in the role of the three coordinates of weight $1$. The surface $S=\Gamma$ is contained in
$\P(1,1,1,a_{n+1},a_{n+2})_{w_0,w_1,w_k,w_{n+1},w_{n+2}}$, is normal and quasi-smooth at $q$, and we may assume
$q=[1:0:0:0:0]$. Since $S\cap(w_0=w_1=w_k=0)=\emptyset$, the set $S\cap(w_1=w_k=0)$ is finite, so
the hypotheses of Claim~\ref{claim:AZ} are satisfied and
\[
\delta_q(\cO_W(1))\ge\frac{n+1}{\prod_{i\ne k,n+1,n+2}a_i\,(\cO_W(1)^n)}=\gamma ,
\]
because $(\cO_W(1)^n)=\frac{a_kd_1d_2}{\prod_ia_i}$.
\item Suppose $a_1>1$. If $k=1$, we interchange the roles of the indices $1$ and $2$ below; this is possible since $a_2\ge a_1>1$. Replacing $w_1$ by $w_1+\lambda w_k^{a_1}$ for general $\lambda$, we may assume
$\operatorname{NQS}(W)\subseteq\Bs|\cO_W(1)|$, $q\notin\Bs|\cO_W(1)|$ and $q_1\ne0$. In the same way as above, for a general
$G_1'\in\C[w_0,w_k]$ of degree $a_1$, the hypersurface $H_1':=(w_1+G_1'=0)$ is quasi-smooth outside
$L_1':=\Bs|\cO_W(1)|\cap(w_1=0)$; let $\pi'\colon\P''\to\P'$ be the corresponding cyclic cover with
$\P'':=\P(1,1,a_2,\dots,a_{k-1},1,a_{k+1},\dots,a_{n+2})_{y_0,\dots,y_{n+2}}$ and $Y:=\pi'^{-1}(W)$. Then
$K_Y=\pi'^*(K_W+\frac{a_1-1}{a_1}H_1')$, $Y$ is klt at a point $r\in\pi'^{-1}(q)$, $Y\cap(y_0=\cdots=y_n=0)=\emptyset$, and
$\operatorname{NQS}(Y)\subseteq\Bs|\cO_Y(1)|\cup\pi'^{-1}(\operatorname{NQS}(W))$, where the second set is finite. The rest of the argument is as in
(i), applied to $Y$ with three coordinates $y_0,y_1,y_k$ of weight $1$, and gives $\delta_r(\cO_Y(1))\ge\gamma$; hence
$\delta_p(\cO_X(1))\ge\delta_q(\cO_W(1))\ge\delta_r(\cO_Y(1))\ge\gamma$.
\end{enumerate}
Therefore $\delta(\cO_X(1))\ge\gamma$.

\medskip\noindent\textbf{Step 4.}
Assume that $n\ge3$, $\ell_X>0$ and $\gamma\ge\ell_X$. Since $-K_X=\cO_X(\ell_X)$, Step~3 gives
$\delta(-K_X)=\frac1{\ell_X}\delta(\cO_X(1))\ge\frac\gamma{\ell_X}\ge1$, so $X$ is K-semistable.
Suppose that $X$ is not K-stable. Then there is a prime divisor $E$ over $X$ with
$A_X(E)=S(-K_X;E)$. Let $p\in C_X(E)$ be a closed point. Then $\delta_p(-K_X)\le1$, hence
$\delta_p(-K_X)=1$ by Step~3, so that $\gamma=\ell_X$, $\delta_p(\cO_X(1))=\gamma$, $\ord_E$ computes
$\delta_p(\cO_X(1))$, and every inequality in Step~3 for this $p$ is an equality. Note that
$d_1d_2>a_{n+1}a_{n+2}$ since $F_1,F_2$ are not quasi-linear, hence $\gamma<n+1$, and that the surface $S$ in Step~3 satisfies
$(\cO_S(1)^2)=\frac{d_1d_2}{a_{n+1}a_{n+2}}>1$. Therefore, by the equality statement of Claim~\ref{claim:AZ}, in the case $a_n=1$
$\ord_E$ is the order of vanishing along a prime divisor on $X$. If $a_n>1$, then
$\delta_q(\cO_W(1))=\delta_p(\cO_X(1))$ (and $\delta_r(\cO_Y(1))=\delta_q(\cO_W(1))$ in the case (ii)), and Claim~\ref{claim:AZ}
shows that every valuation computing $\delta_q(\cO_W(1))$ (respectively $\delta_r(\cO_Y(1))$) is a prime divisor; applying \cite[Proposition~4.4]{ST25}
once or twice, we again see that a prime divisor $E'$ on $X$ computes $\delta_p(\cO_X(1))$. In either case there is a prime divisor $E'$ on $X$ with
\[
A_X(E')-S(-K_X;E')=0 .
\]
Since $n\ge3$, $\operatorname{Cl}(X)=\Z[\cO_X(1)]$, so $E'\sim k\,\cO_X(1)$ for some $k\in\Z_{>0}$. Then
$A_X(E')=1$ and $S(-K_X;E')=\frac{\ell_X}{(n+1)k}\le\frac{\gamma}{n+1}<1$, a contradiction. Therefore $X$ is K-stable.
\end{proof}

In particular, by this proposition, every member of the families
\No~5, 7, 13, 17, 19, 23, 29, 30, 41, 42, 49, 50, 55, 69, 74, 77, 82 is
K-stable, so in what follows we consider the remaining families.

\section{Proof of K-stability}\label{sec:proof}

Let $\mathcal{I}'$ be the set of the families in $\mathcal{I}$ other than the seventeen
families treated in Proposition~\ref{prop:ST} and the ten families \No~4, 6, 9, 11, 15, 18,
21, 22, 28, 36. The latter ten families are treated in Section~\ref{sec:remaining}, where we
also estimate the delta invariants at the singular points of members of some families in $\mathcal{I}'$. In this section
we show that every member of each family in $\mathcal{I}'$ is K-stable. In the proof we freely use the fact that the delta invariant at every singular point is greater than $1$, and that the delta
invariant at a distinguished singular point is at least $\frac43$
(Propositions~\ref{prop:distinguished} and~\ref{prop:quotient}).

\begin{lemma}[{\cite[Lemma~4.11]{AZ22}}]\label{lem:AZ22}
Let $X$ be a $\Q$-Fano variety of dimension $n$ and $p\in X$ a smooth point. Assume that
\begin{enumerate}[label=(\arabic*)]
\item $A_X(E)-S_X(E)>0$ for the exceptional divisor $E$ of the blow-up at $p$, and
\item $\delta_Z(X)\ge\frac{n+1}n$ for every subvariety $Z$ with $p\in Z$ and $\dim Z>0$.
\end{enumerate}
Then $\delta_p(X)>1$.
\end{lemma}

\begin{proof}
This is a local version of \cite[Lemma~4.11]{AZ22}. The proof there uses only that $p$ is a smooth point of the projective variety $X$ (see \cite[Lemma~4.12]{AZ22}), so the same proof applies.
\end{proof}

\begin{lemma}\label{lem:AX-SX}
Let $d_1,d_2,a_0,\dots,a_5\in\Z_{\ge1}$ with $d_1\le d_2$ and
$1=a_0\le a_1\le\cdots\le a_5$. Let $X=X_{d_1,d_2}\subset\P(a_0,\dots,a_5)$ be a
well-formed and quasi-smooth Fano $3$-fold of index $1$ belonging to a family other than \No~$6$ and $11$,
let $p\in X$ be a smooth point, and let $E$ be the exceptional divisor of the blow-up of $X$ at $p$. Then
$A_X(E)-S(-K_X;E)>0$.
\end{lemma}

\begin{proof}
After a change of variables we may assume that $(x_0=x_1=x_2=x_3=0)_X\subseteq\{p_4,p_5\}$.
Then the points in $(x_0=x_1=x_2=x_3=0)_X$ are distinguished singular points. Let
$\varphi\colon X\dashrightarrow\P(1,a_1,a_2,a_3)$,
$[x_0:\cdots:x_5]\mapsto[x_0:\cdots:x_3]$, and let $C_1,\dots,C_l$ be all the
irreducible and reduced curves contracted by $\varphi$. Then each $C_i$ passes
through $p_4$ or $p_5$. In the argument below, we prove the following estimate in the same way as
in \cite[Lemma~4.13]{AZ22}:
\begin{align*}
S(\cO_X(1);E)\le\max\Bigl\{&\frac{d_1d_2}{4a_2a_4}+\frac1{2a_1},\ \frac34\sqrt{\frac{d_1d_2}{a_1a_2a_4}},\\
&\frac{d_1d_2a_1}{4a_4a_5}+\frac1{2a_1a_2},\ \frac34\sqrt{\frac{d_1d_2}{a_2a_4a_5}}\Bigr\}.
\end{align*}
Let $\eta:=\eta(\cO_X(1);E)$, $T:=T(\cO_X(1);E)$, $\varepsilon:=\varepsilon_p(\cO_X(1))$
be the movable threshold, the pseudoeffective threshold and the Seshadri
constant, respectively. Suppose that there exist $\varepsilon_0,\eta_0>0$ with
$\varepsilon\ge\varepsilon_0$ and $\eta\ge\eta_0$. Since
$(\pi_p^*\cO_X(1)-\varepsilon E)\cdot(\pi_p^*\cO_X(1)-\eta E)\cdot(\pi_p^*\cO_X(1)-TE)\ge0$,
we have $\eta^2\le\eta T\le\frac1\varepsilon(\cO_X(1)^3)$. By
\cite[Lemma~4.2]{Zhu20a},
\begin{align}
S(\cO_X(1);E)&\le\frac14T+\frac12\eta\le\frac{1}{4\varepsilon\eta}(\cO_X(1)^3)+\frac12\eta\notag\\
&\le\max\Bigl\{\frac{1}{4\varepsilon_0\eta_0}(\cO_X(1)^3)+\frac12\eta_0,\ \frac34\sqrt{\frac1{\varepsilon_0}(\cO_X(1)^3)}\Bigr\}.\tag{$*$}\label{eq:star2}
\end{align}
Here the last inequality holds because $\eta\mapsto\frac{1}{4\varepsilon\eta}(\cO_X(1)^3)+\frac12\eta$ is convex, hence on the interval $\eta_0\le\eta\le\sqrt{\frac1{\varepsilon}(\cO_X(1)^3)}$ it is bounded by the larger of its values at the two endpoints. These values are $\frac1{4\varepsilon\eta_0}(\cO_X(1)^3)+\frac12\eta_0$ and $\frac34\sqrt{\frac1\varepsilon(\cO_X(1)^3)}$, and both are decreasing in $\varepsilon$, so we may replace $\varepsilon$ by $\varepsilon_0$.

\begin{enumerate}[label=(\roman*)]
\item Suppose $p\in(x_0\ne0)_X$. Since $\dim\Bs(|\mathfrak{m}_p\cO_X(a_2)|)=1$, we have $\eta\ge\frac1{a_2}$.
Since there is no curve through $p$ in $\Bs(|\mathfrak{m}_p\cO_X(a_5)|)$, we have
$\varepsilon\ge\frac1{a_5}$. Hence by \eqref{eq:star2}
\[
S(\cO_X(1);E)\le\max\Bigl\{\frac{d_1d_2}{4a_1a_3a_4}+\frac1{2a_2},\ \frac34\sqrt{\frac{d_1d_2}{a_1a_2a_3a_4}}\Bigr\}.
\]

\item Suppose $p\in(x_0=x_1=0)$ and write $p=[0:0:b_2:b_3:b_4:b_5]$. Clearly
$\eta\ge\frac1{a_1}$. Since $p\in X$ is a smooth point, $p\notin(x_0=x_1=x_2=x_3=0)_X$,
and hence
\begin{align*}
\bigl(x_0=x_1={}&b_2^{a_3}x_3^{a_2}-b_3^{a_2}x_2^{a_3}=b_2^{a_4}x_4^{a_2}-b_4^{a_2}x_2^{a_4}\\
={}&b_2^{a_5}x_5^{a_2}-b_5^{a_2}x_2^{a_5}=b_3^{a_4}x_4^{a_3}-b_4^{a_3}x_3^{a_4}\\
={}&b_3^{a_5}x_5^{a_3}-b_5^{a_3}x_3^{a_5}=0\bigr)_X=\{p\}
\end{align*}
so $\varepsilon\ge\frac1{a_3a_5}$. Thus by \eqref{eq:star2}
\[
S(\cO_X(1);E)\le\max\Bigl\{\frac{d_1d_2}{4a_2a_4}+\frac1{2a_1},\ \frac34\sqrt{\frac{d_1d_2}{a_1a_2a_4}}\Bigr\}.
\]

\item Suppose $p\in(x_0=0,\,x_1\ne0)_X\setminus\bigcup_{i=1}^lC_i$ and write
$p=[0:b_1:b_2:b_3:b_4:b_5]$. Since
$\Bs(|\mathfrak{m}_p\cO_X(a_1a_2)|)\subseteq(x_0=b_2^{a_1}x_1^{a_2}-b_1^{a_2}x_2^{a_1}=0)$,
we have $\eta\ge\frac1{a_1a_2}$. Also
$\dim(x_0=b_2^{a_1}x_1^{a_2}-b_1^{a_2}x_2^{a_1}=b_3^{a_1}x_1^{a_3}-b_1^{a_3}x_3^{a_1}=0)_X=0$,
so $\varepsilon\ge\frac1{a_1a_3}$. Thus by \eqref{eq:star2}
\[
S(\cO_X(1);E)\le\max\Bigl\{\frac{d_1d_2a_1}{4a_4a_5}+\frac1{2a_1a_2},\ \frac34\sqrt{\frac{d_1d_2}{a_2a_4a_5}}\Bigr\}.
\]

\item Suppose $p\in(x_0=0,\,x_1\ne0)\cap\bigl(\bigcup_{i=1}^lC_i\bigr)$ and write
$p=[0:b_1:b_2:b_3:b_4:b_5]$. If $a_1=1$, then $p$ is reduced to case~(i) by a change of variables, so we may assume $a_1>1$. Write
$F_1=yx_5+G_1(x_0,\dots,x_4)$, $F_2=zx_5+G_2(x_0,\dots,x_4)$ with
$y,z\in\{x_1,\dots,x_4\}$. By exchanging $F_1$ and $F_2$ if necessary, we may
assume $G_1(p_4)\ne0$ when $p_4\notin X$. When $p_4\in X$, we may assume that
$z=x_4$ and that there is $w\in\{x_1,x_2,x_3\}$ such that the coefficient of
$wx_4$ in $G_1$ is nonzero. Let $\varphi_5\colon X\dashrightarrow\P(a_0,a_1,a_2,a_3,a_4)$
be the projection from $p_5$, and let
$Z:=\overline{\varphi(X\setminus\{p_5\})}=(zG_1-yG_2=0)_{\P(1,a_1,\dots,a_4)}$. Then
$\varphi_5$ contracts finitely many curves in
$(y=z=G_1=G_2=0)_{\P(a_0,\dots,a_5)}$. Let
$\varphi_4\colon Z\dashrightarrow\P(a_0,a_1,a_2,a_3)$ be the projection from $p_4$.
\begin{enumerate}[label=(\alph*)]
\item Suppose $p_4\notin X$. If $z=x_4$, then $(zG_1-yG_2)(p_4)\ne0$, so $\varphi_4$
is a finite morphism. If $z\ne x_4$, there is a quasi-homogeneous polynomial
$H(x_0,\dots,x_3)$ with $H\ne-z$ and $\deg H=\deg z$ such that the term of
highest degree in $x_4$ of $zG_1-yG_2$ can be written as $(z+H)x_4^2$. Therefore the
curves contracted by $\varphi_4$ are contained in $(z+H)_Z=0$.
\item Suppose $p_4\in X$. Then there is a quasi-homogeneous polynomial
$H'(x_0,\dots,x_3)$ with $H'\ne-w$ and $\deg H'=\deg w$ such that the term of
highest degree in $x_4$ of $zG_1-yG_2$ can be written as $(w+H')x_4^2$. Hence the
curves contracted by $\varphi_4$ are contained in $(w+H')_Z=0$.
\end{enumerate}
By the above argument, there is a quasi-hyperplane of degree at most $a_3$,
other than $(x_0=0)_X$, that contains $p$. Thus $\eta\ge\frac1{a_3}$. Since
\begin{align*}
\bigl(x_0={}&b_1^{a_2}x_2^{a_1}-b_2^{a_1}x_1^{a_2}=b_1^{a_3}x_3^{a_1}-b_3^{a_1}x_1^{a_3}\\
={}&b_1^{a_4}x_4^{a_1}-b_4^{a_1}x_1^{a_4}=b_1^{a_5}x_5^{a_1}-b_5^{a_1}x_1^{a_5}=0\bigr)=\{p\},
\end{align*}
we have $\varepsilon\ge\frac1{a_1a_5}$. Thus by \eqref{eq:star2}
\[
S(\cO_X(1);E)\le\max\Bigl\{\frac{d_1d_2}{4a_2a_4}+\frac1{2a_3},\ \frac34\sqrt{\frac{d_1d_2}{a_2a_3a_4}}\Bigr\}.
\]
\end{enumerate}
Comparing the four estimates (i)--(iv), we see by a direct computation that the maximum of the right-hand side
above, which bounds $S(\cO_X(1);E)$ in every case, is smaller than $3=A_X(E)$ except for \No~$9$, $80$ and $81$, where
estimate (ii) (for \No~$9$) and estimate (iii) (for \No~$80$ and $81$) are not sufficient.
For these three families we improve the lower bounds for $\varepsilon$ or $\eta$ as follows.

\medskip\noindent\textbf{\No~$9$, case (ii).}
Since $a_0=a_1=a_2=1$, we may replace $x_0,x_1,x_2$ by any basis of $H^0(\cO_X(1))$, so by case~(i)
we may assume $p\in(x_0=x_1=x_2=0)_X$, i.e.\ $b_2=0$; then $b_3\ne0$. Then
$\Bs(|\mathfrak m_p\cO_X(4)|)\subseteq(x_0=x_1=x_2=b_5x_3^2-b_3^2x_5=0)_X$ is a finite set by the quasi-smoothness of $X$ at $p_4$.
Hence $\varepsilon\ge\frac14$, and with $\eta\ge1$, \eqref{eq:star2} gives $S(\cO_X(1);E)\le\frac74<3$.

\medskip\noindent\textbf{\No~$80$ and $81$, case (iii).}
Let $k:=4$ for \No~$80$ and $k:=5$ for \No~$81$, so that $a_k=a_1+a_2$. Take a nonzero $s\in\C x_k+\C x_1x_2\subseteq H^0(\cO_X(a_k))$ with $s(p)=0$.
Then $s$ does not vanish identically on the normal surface $(x_0=0)_X$, so $\Bs(|\mathfrak m_p\cO_X(a_k)|)\subseteq(x_0=s=0)_X$ has dimension at most $1$ and $\eta\ge\frac1{a_k}$.
Together with $\varepsilon\ge\frac1{a_1a_3}$, \eqref{eq:star2} gives $S(\cO_X(1);E)\le\frac{337}{234}<3$ for \No~$80$ and $\le\frac{113}{66}<3$ for \No~$81$.
This proves the claim.
\end{proof}

\begin{proposition}\label{prop:K-stable}
Let $X=X_{d_1,d_2}\subset\P(1,a_1,a_2,a_3,a_4,a_5)$ be a well-formed and
quasi-smooth Fano $3$-fold WCI belonging to a family in
$\excl$. Then $X$ is K-stable.
\end{proposition}

\begin{proof}
For every family in $\excl$ other than \No~$2$, one checks directly from the table that
$\min\bigl\{\frac{4a_4a_5}{d_1d_2},\ \frac{3a_2a_4a_5}{d_1d_2}\bigr\}\ge1$.
We use the same notation and setting as in the proof of Lemma~\ref{lem:AX-SX}, and put
$K:=\bigcup_{i=1}^lC_i$.

\medskip\noindent\textbf{Step 1.}
Let $V:=\C x_0^{a_1}+\C x_1\subseteq H^0(\cO_X(a_1))$ and $L:=(x_0=x_1=0)_X$. By
Lemma~\ref{lem:ishii} and Bertini's theorem there is a finite set $F\subseteq X$
such that each member of $|V|$ other than $(x_0^{a_1}=0)_X$ is quasi-smooth at
each point of $X\setminus(L\cup F)$. Therefore, for $p\in(x_0\ne0)_X\setminus(K\cup F)$,
there exists $S\in|\mathfrak{m}_p\cO_X(a_1)|$ that is quasi-smooth at $p$. By
Lemma~\ref{lem:ishii} $S$ is normal, and by Lemma~\ref{lem:restriction}
$\cO_X(1)|_S\sim_\Q\cO_S(1)$. By Proposition~\ref{prop:inductive} and
Corollary~\ref{cor:AZ},
\[
\delta_p(\cO_X(1))\ge\min\Bigl\{4,\ \tfrac43\delta_p(\cO_S(1))\Bigr\}
\ge\min\Bigl\{4,\ \frac{4\varepsilon_p(\cO_S(1))}{(\cO_S(1)^2)}\Bigr\}.
\]
Since $p\notin F$, there is no irreducible and reduced curve through $p$ in $\Bs(|\mathfrak{m}_p\cO_S(a_3)|)$, so
$\varepsilon_p(\cO_S(1))\ge\frac1{a_3}$ by Lemma~\ref{lem:seshadri}. Therefore
$\delta_p(\cO_X(1))\ge\min\bigl\{4,\frac{4a_2a_4a_5}{d_1d_2}\bigr\}\ge\frac43$.

\medskip\noindent\textbf{Step 2.}
Let $X=X_{3,3}\subset\P(1,1,1,1,1,2)$ be a member of \No~$2$. The defining
polynomials of $X$ can, after a change of variables, be written as
\[
F_1=x_0x_5+G_1,\qquad F_2=x_1x_5+G_2,
\]
where $G_1,G_2\in\C[x_0,x_1,x_2,x_3,x_4]$ are quasi-homogeneous polynomials of degree $3$.
We show $\delta_p(\cO_X(1))\ge\frac43$ for $p\notin(x_0=x_1=0)_X$. After a change
of variables, $p=p_0$, $F_1=x_0x_5+H_1$, $F_2=x_0^2x_1+x_0H_2+H_3$ with
$H_1,H_2\in\C[x_1,\dots,x_4]$, $H_3\in\C[x_1,\dots,x_5]$. We may moreover assume
$\dim(x_1=x_2=x_5=0)_X=0$. Let $S:=(x_2=0)_X$, $C_1:=(x_5=0)_S$,
$C_2:=(x_1=0)_S$, let $\pi\colon T\to S$ be the blow-up at $p$, and let $E$ be the
exceptional divisor of $\pi$. Write
\[
\pi_*^{-1}C_1=\pi^*(\cO_S(2))-t_1E,\qquad\pi_*^{-1}C_2=\pi^*(\cO_S(1))-t_2E,\qquad t_1\ge3,\ t_2\ge2 .
\]
Since $\dim(\pi_*^{-1}C_1\cap\pi_*^{-1}C_2)=0$, we get $\varepsilon_p(\cO_S(1))\ge\frac32$.
Hence by Proposition~\ref{prop:inductive} and Corollary~\ref{cor:AZ},
\[
\delta_p(\cO_X(1))\ge\min\Bigl\{4,\ \tfrac43\delta_p(\cO_S(1))\Bigr\}\ge\frac43 .
\]

\medskip\noindent\textbf{Step 3.}
By Step 1, $\delta_p(\cO_X(1))\ge\frac43$ for every
$p\in(x_0\ne0)_X\setminus(F\cup K)$. If $a_1=1$, we may exchange the roles of $x_0$
and $x_1$, so that the same holds for every $p\in(x_1\ne0)_X\setminus(F\cup K)$;
hence $\delta_p(\cO_X(1))\ge\frac43$ for every $p\in X\setminus(L\cup F\cup K)$.
Let $S:=(x_0=0)_X$. As in Step 1, there is a finite set $F'$ outside which $S$ is
quasi-smooth.
\begin{enumerate}[label=(\roman*)]
\item Suppose $a_1=1$ and let $p\in L\cap X_{\mathrm{sm}}\setminus(K\cup F')$.
First assume that $\frac{3a_4a_5}{d_1d_2}\ge1$. Write $p=[0:0:b_2:b_3:b_4:b_5]$. Since $p\notin K$,
there is no curve through $p$ in $(x_0=x_1=b_3^{a_2}x_2^{a_3}-b_2^{a_3}x_3^{a_2}=0)_X$, so by the same
argument as in Step~1 we obtain $\varepsilon_p(\cO_S(1))\ge\frac1{a_2a_3}$ and
\begin{align*}
\delta_p(\cO_X(1))&\ge\min\Bigl\{4,\ \frac{4\varepsilon_p(\cO_S(1))}{(\cO_S(1)^2)}\Bigr\}\\
&\ge\min\Bigl\{4,\ \frac{4a_4a_5}{d_1d_2}\Bigr\}\ge\frac43 .
\end{align*}
Next consider the families with $a_1=1$ that are not treated by Proposition~\ref{prop:ST}.
Among them, the inequality $\frac{3a_4a_5}{d_1d_2}<1$ holds exactly for
\No~$2,6,10,16,18,26,48$. Here \No~$2$ is treated in Step~2, and for \No~$6,10,16,18,26,48$ we show in
Section~\ref{sec:remaining} that $\delta_p(\cO_X(1))>1$ for every $p\in L\cap X_{\mathrm{sm}}$.

\item Suppose $a_1>1$ and let $p\in S\cap X_{\mathrm{sm}}\setminus(K\cup F')$, with
$p=[0:b_1:b_2:b_3:b_4:b_5]$. Since $p\notin K$, there is no curve through $p$ in
\begin{align*}
\bigl(x_0={}&b_2^{a_1}x_1^{a_2}-b_1^{a_2}x_2^{a_1}=b_3^{a_1}x_1^{a_3}-b_1^{a_3}x_3^{a_1}\\
={}&b_3^{a_2}x_2^{a_3}-b_2^{a_3}x_3^{a_2}=0\bigr)_X,
\end{align*}
so, as in (i), $\varepsilon_p(\cO_S(1))\ge\frac1{a_2a_3}$ and
\begin{align*}
\delta_p(\cO_X(1))&\ge\min\Bigl\{4,\ \frac{4\varepsilon_p(\cO_S(1))}{(\cO_S(1)^2)}\Bigr\}\\
&\ge\min\Bigl\{4,\ \frac{4a_1a_4a_5}{d_1d_2}\Bigr\}\ge\min\{4,a_1\}\ge\frac43 .
\end{align*}
\end{enumerate}

\medskip\noindent\textbf{Step 4.}
By the propositions above and the arguments of Section~\ref{sec:remaining}, if
$p\in X$ is a singular point, then $\delta_p(\cO_X(1))>1$, and if $p\in X$ is a
distinguished singular point, then $\delta_p(\cO_X(1))\ge\frac43$. In particular,
since each $C_i$ contains a distinguished singular point, we have
$\delta_{C_i}(\cO_X(1))\ge\frac43$. Let $p\in X$ be a smooth point. If $p\in L$ and $X$ belongs to \No~$6,10,16,18,26,48$, then
$\delta_p(X)=\delta_p(\cO_X(1))>1$ was shown directly in Section~\ref{sec:remaining}, so Lemma~\ref{lem:AZ22} is not needed at $p$.
Otherwise, by Lemma~\ref{lem:AX-SX} condition~(1) of Lemma~\ref{lem:AZ22} holds at $p$, and by Steps~1--3 and the estimates above,
$\delta_Z(\cO_X(1))\ge\frac43$, that is, $\delta_Z(X)\ge\frac43$, for every subvariety $Z\subset X$ with $p\in Z$ and $\dim Z>0$
so that condition~(2) holds.
Combining Lemma~\ref{lem:AZ22} and Lemma~\ref{lem:AX-SX}, we obtain $\delta_p(X)>1$ at every smooth
point $p\in X$. Together with the estimates at the singular points, we have $\delta_p(X)>1$ for every closed point $p\in X$. By \cite{LXZ22}, $\delta(X)$ is computed by a divisorial valuation, so $\delta(X)=\min_{p\in X}\delta_p(X)>1$, and hence $X$ is K-stable.
\end{proof}

\section{Remaining cases}\label{sec:remaining}

In this section we treat the families not covered by Proposition~\ref{prop:K-stable},
namely \No~4, 6, 9, 11, 15, 18, 21, 22, 28 and 36, and we also give the estimates
of the delta invariants at the singular points that were used in
Section~\ref{sec:proof}. For each family we estimate $\delta_p(\cO_X(1))$ at the
singular points $p$ and, where necessary, at the smooth points lying on special
curves.

\subsection{Family \No~4}

Let $X=X_{4,4}\subset\P(1,1,1,1,2,3)$ be a member of \No~$4$. The defining
polynomials of $X$ can, after a change of variables, be written as
\[
F_1=x_0x_5+G_1,\qquad F_2=x_1x_5+G_2,
\]
where $G_1,G_2\in\C[x_0,x_1,x_2,x_3,x_4]$ are quasi-homogeneous polynomials of degree $4$.
Here $(x_0=x_1=0)_X$ is the union of flopping curves.

\subsubsection{Singular point of type $\frac13(1,-1,1)$}

We have $(x_0=x_1=x_2=x_3=0)_X=\{p_5\}$
and $\dim(x_0=x_1=0)_X=1$, so after a change of variables we may assume
$\dim(x_0=x_1=x_2=0)_X=0$. Applying Proposition~\ref{prop:distinguished} with
$(a_0,a_1,a_2,a_3,a_4,a_5)=(1,1,1,1,2,3)$, we obtain $\delta_{p_5}(\cO_X(1))\ge1$.
Suppose that $\delta_{p_5}(\cO_X(1))=1$. By the proof of
Proposition~\ref{prop:distinguished}, setting $S:=(x_2=0)_X$ we have
$\delta_{p_5}(\cO_X(1))=\frac43\delta_{p_5}(\cO_S(1))$. By
\cite[Theorem~3.2]{AZ22}, if $v$ is a minimizer of $\delta_{p_5}(\cO_X(1))$ then
$\dim C_X(v)=1$. On the other hand, by the argument for smooth points below, we have
$\delta_p(\cO_X(1))>1$ for each $p\in X_{\mathrm{sm}}$, so that
$1=\delta_{C_X(v)}(\cO_X(1))>1$, a contradiction. Hence
$\delta_{p_5}(\cO_X(1))>1$.

\subsubsection{Smooth point}

Let $p\in X$ be a smooth point. First consider the case $p\notin(x_0=x_1=0)_X$.
After a change of variables we may assume $p=p_0$. Take $S\in|\mathfrak{m}_p\cO_X(1)|$
quasi-smooth at $p_0$.
\begin{enumerate}[label=(\roman*)]
\item If $\dim\Bs(|\mathfrak{m}_p\cO_S(1)|)=0$, then by Lemma~\ref{lem:seshadri}
we have $\varepsilon_p(\cO_S(1))\ge1$, so by Proposition~\ref{prop:inductive} and
Corollary~\ref{cor:AZ}
\[
\delta_p(\cO_X(1))\ge\min\Bigl\{4,\ \frac{4\varepsilon_p(\cO_S(1))}{(\cO_S(1)^2)}\Bigr\}=\frac32 .
\]

\item If $\dim\Bs(|\mathfrak{m}_p\cO_S(1)|)=1$, then after a change of variables, and after
replacing $F_1,F_2$ by suitable linear combinations of them, we may assume that
\[
F_1|_{(x_1=x_2=x_3=0)}=x_0x_5+x_4^2,\qquad F_2|_{(x_1=x_2=x_3=0)}=0 .
\]
Then $\Gamma:=(x_1=x_2=x_3=0)_X\cong(x_0x_5+x_4^2=0)\subset\P(1,2,3)_{x_0,x_4,x_5}$ is an
irreducible and reduced curve, and along $\Gamma$ we may assume
\[
J_X=\begin{pmatrix} x_5 & H_1 & H_2 & H_3 & 2x_4 & x_0\\ 0 & H_4 & H_5 & H_6 & 0 & 0\end{pmatrix},
\]
where each $H_i\in\C[x_0,x_4,x_5]$ is a quasi-homogeneous polynomial of degree~$3$. We may
further assume that the monomial $x_5$ appears in $H_4$ with a nonzero coefficient.
Then $\dim(H_4=0)_\Gamma=0$, so for general $\alpha,\beta\in\C$ the surface
$S:=(\alpha x_2+\beta x_3=0)_X$ is quasi-smooth at every point of $\Gamma$. Since
$K_S\sim_{\Q}0$, we obtain
\[
(\Gamma^2)_S=(K_S+\Gamma\cdot\Gamma)_S=-2+\frac23=-\frac43 .
\]
In addition, $\cO_S(1)-\Gamma$ is nef by the definition of~$\Gamma$.
Let $\mathbf{O}\subset\R^2$ be the Okounkov body of $\cO_S(1)$ associated to $\Gamma\triangleright p$. Then
\[
\mathbf{O}=\Bigl\{(x,y)\in\R^2\ \Big|\ 0\le x\le1,\ 0\le y\le\frac23+\frac43x\Bigr\},
\]
so that $\vol_{\R^2}(\mathbf{O})=\frac43$. Since $\mathbf{O}$ is a trapezoid, a direct computation of its barycenter gives
\[
S(\cO_S(1);\Gamma)=\frac7{12},\qquad S(\cO_S(1);\Gamma\triangleright p)=\frac{13}{18}.
\]
By Proposition~\ref{prop:inductive} and Proposition~\ref{prop:flag},
\begin{align*}
\delta_p(\cO_S(1))&\ge\min\Bigl\{\frac1{S(\cO_S(1);\Gamma)},\ \frac1{S(\cO_S(1);\Gamma\triangleright p)}\Bigr\}=\min\Bigl\{\frac{12}{7},\frac{18}{13}\Bigr\}=\frac{18}{13},\\
\delta_p(\cO_X(1))&\ge\min\Bigl\{4,\ \frac43\,\delta_p(\cO_S(1))\Bigr\}\ge\frac{24}{13}.
\end{align*}
\end{enumerate}

Next consider the case $p\in(x_0=x_1=0)_X$. After a change of variables we may assume that
the flopping curve $\Gamma$ through $p$ is of the form
\[
\Gamma=\{[0:0:\alpha:0:0:\beta]\mid[\alpha:\beta]\in\P(1,3)\}.
\]
Then along $\Gamma$ the Jacobian matrix is
\[
J_X=\begin{pmatrix}
\beta+\alpha^3\partial_0G_1(p_2) & \alpha^3\partial_1G_1(p_2) & 0 & \alpha^3\partial_3G_1(p_2) & \alpha^2\partial_4G_1(p_2) & 0\\[2pt]
\alpha^3\partial_0G_2(p_2) & \beta+\alpha^3\partial_1G_2(p_2) & 0 & \alpha^3\partial_3G_2(p_2) & \alpha^2\partial_4G_2(p_2) & 0
\end{pmatrix}.
\]
Here $p_2=[0:0:1:0:0:0]$.
\begin{enumerate}[label=(\roman*)]
\item Suppose $\begin{vmatrix}\partial_3G_1(p_2)&\partial_4G_1(p_2)\\ \partial_3G_2(p_2)&\partial_4G_2(p_2)\end{vmatrix}\neq0$.
Then the surfaces $(-\partial_3G_2(p_2)\,x_0+\partial_3G_1(p_2)\,x_1=0)_X$ and
$(-\partial_4G_2(p_2)\,x_0+\partial_4G_1(p_2)\,x_1=0)_X$ are quasi-smooth around $\Gamma\setminus\{p_5\}$.
Since the determinant is nonzero, we may take
$S:=(-\partial_iG_2(p_2)\,x_0+\partial_iG_1(p_2)\,x_1=0)_X$ with $i\in\{3,4\}$ chosen so that the coefficient of $x_4^2$ in
$-\partial_iG_2(p_2)\,G_1+\partial_iG_1(p_2)\,G_2$ is nonzero.

Let $\pi_0\colon Y\to X$ be the weighted blow-up with weights $\frac13(1,1,2)$ and let $E$ be its
exceptional divisor. Put $T:=\pi_0{}^{-1}_*S$, $\Gamma':=\pi_0{}^{-1}_*\Gamma$, $F:=E|_T$ and
$\pi:=\pi_0|_T\colon T\to S$. Identifying $E$ with $\P(1,1,2)_{z_2,z_3,z_4}$ we have
\[
T|_E=\bigl((-\partial_iG_2(p_2))\,G_1(0,0,z_2,z_3,z_4)+\partial_iG_1(p_2)\,G_2(0,0,z_2,z_3,z_4)=0\bigr)\subset\P(1,1,2).
\]
The curve $\Gamma'$ meets $E\cong\P(1,1,2)$ at $[1:0:0]$, and $T|_E$ is smooth at $[1:0:0]$ by
assumption, so $T$ is smooth at every point of $\Gamma'$. By the choice of $S$ we also have
$\dim(z_2=0)_{T|_E}=0$, hence $F$ is irreducible and reduced. One easily computes
\[
K_Y=\pi_0^*K_X+\frac13E,\qquad \pi_0^*S=T+\frac43E,
\]
\[
K_T=(K_Y+T)|_T=\bigl(\pi_0^*(K_X+S)-E\bigr)|_T\sim_{\Q}-F,\qquad
(K_T\cdot\Gamma')_T=-(E\cdot\Gamma')_Y=-1,
\]
and therefore
\begin{align*}
(\Gamma'^2)_T&=(K_T+\Gamma'\cdot\Gamma')_T-(K_T\cdot\Gamma')_T=-2+1=-1,\\
(F^2)_T&=(E^2\cdot T)_Y=(E^2\cdot\pi_0^*S)_Y-\frac43(E^3)_Y=0-\frac43\cdot\frac92=-6 .
\end{align*}
Since $(\Gamma'\cdot F)_T=1$ and $(F^2)_T=-6$, we have $\pi^*\Gamma=\Gamma'+\frac16F$. Moreover, $(x_0=x_1=x_3=x_4=0)_X=\Gamma$ as sets, because $G_1,G_2$ have no term $x_2^4$. Applying Lemma~\ref{lem:seshadri}(2) to $(x_0=0)_S$, $(x_1=0)_S$ and $(x_4=0)_S\sim\cO_S(2)$, we see that $\cO_S(1)-u\Gamma$ is nef for $0\le u\le\frac12$. Thus, for $0\le u\le\frac12$,
\[
P(u):=\pi^*\cO_S(1)-u\Gamma'-\frac u6F=\pi^*\bigl(\cO_S(1)-u\Gamma\bigr)
\]
is nef, and $(P(u)\cdot F)_T=0$. Thus the Zariski decomposition of $\pi^*\cO_S(1)-u\Gamma'$ is $P(u)+N(u)$ with
\[
P(u)=\pi^*\cO_S(1)-u\Gamma'-\frac u6F,\qquad N(u)=\frac u6F\qquad(0\le u\le\tfrac12).
\]
Since $P(u)|_{\Gamma'}\sim_{\R}\cO_{\P^1}\bigl(\frac13+\frac56u\bigr)$, the Okounkov body $\mathbf{O}$ of
$\cO_S(1)$ associated to $p\lhd\Gamma'$ satisfies
\[
\mathbf{O}\cap\{(x,y)\in\R^2\mid x\le\tfrac12\}
=\Bigl\{(x,y)\in\R^2\ \Big|\ 0\le x\le\frac12,\ 0\le y\le\frac13+\frac56x\Bigr\},
\]
and $\vol_{\R^2}(\mathbf{O})=\frac43$. Hence Lemma~\ref{lem:convex} gives
\[
S(\cO_S(1);\Gamma)\le\frac{29}{24},\qquad S(\cO_S(1);\Gamma\triangleright p)\le\frac{13}{12},
\]
and by Proposition~\ref{prop:inductive} and Proposition~\ref{prop:flag},
\begin{align*}
\delta_p(\cO_S(1))&\ge\min\Bigl\{\frac1{S(\cO_S(1);\Gamma)},\ \frac1{S(\cO_S(1);\Gamma\triangleright p)}\Bigr\}\ge\min\Bigl\{\frac{24}{29},\frac{12}{13}\Bigr\}=\frac{24}{29},\\
\delta_p(\cO_X(1))&\ge\min\Bigl\{4,\ \frac43\,\delta_p(\cO_S(1))\Bigr\}\ge\frac{32}{29}.
\end{align*}

\item Suppose $\begin{vmatrix}\partial_3G_1&\partial_4G_1\\ \partial_3G_2&\partial_4G_2\end{vmatrix}=0$
and $\partial_4G_1\ne0$ or $\partial_4G_2\neq0$. Then $S:=(x_3=0)_X$ is quasi-smooth around
$\Gamma$. By \cite[Lemma~2.18(2)]{CO26} we have
\[
K_S\sim_{\Q}0,\qquad(\Gamma^2)_S=(K_S+\Gamma\cdot\Gamma)_S=-2+\frac23=-\frac43 .
\]
Since $(x_0=x_1=x_3=x_4=0)_X=\Gamma$ as sets (because $G_1,G_2$ have no term $x_2^4$), Lemma~\ref{lem:seshadri}(2) applied to $(x_0=0)_S$, $(x_1=0)_S$ and $(x_4=0)_S\sim\cO_S(2)$ shows that $\cO_S(1)-u\Gamma$ is nef for $0\le u\le\frac12$.
For $0\le u\le\frac12$ we have $(\cO_S(1)-u\Gamma)|_\Gamma\sim_{\R}\frac13+\frac43u$, so the Okounkov body
$\mathbf{O}$ of $\cO_S(1)$ associated to $p\lhd\Gamma$ satisfies
\[
\mathbf{O}\cap\{(x,y)\in\R^2\mid x\le\tfrac12\}
=\Bigl\{(x,y)\in\R^2\ \Big|\ 0\le x\le\frac12,\ 0\le y\le\frac13+\frac43x\Bigr\},
\]
and $\vol_{\R^2}(\mathbf{O})=\frac43$. Therefore Lemma~\ref{lem:convex} gives
\[
S(\cO_S(1);\Gamma)\le\frac{91}{96},\qquad S(\cO_S(1);\Gamma\triangleright p)\le\frac{181}{144},
\]
and by Proposition~\ref{prop:inductive} and Proposition~\ref{prop:flag},
\begin{align*}
\delta_p(\cO_S(1))&\ge\min\Bigl\{\frac1{S(\cO_S(1);\Gamma)},\ \frac1{S(\cO_S(1);\Gamma\triangleright p)}\Bigr\}\ge\min\Bigl\{\frac{96}{91},\frac{144}{181}\Bigr\}=\frac{144}{181},\\
\delta_p(\cO_X(1))&\ge\min\Bigl\{4,\ \frac43\,\delta_p(\cO_S(1))\Bigr\}\ge\frac{192}{181}.
\end{align*}

\item Suppose $\begin{vmatrix}\partial_3G_1&\partial_4G_1\\ \partial_3G_2&\partial_4G_2\end{vmatrix}=0$
and $\partial_4G_1=\partial_4G_2=0$. Let $S:=(x_3+\gamma x_0+\delta x_1=0)_X$ with
$\gamma,\delta\in\C$ general. Replacing $F_1,F_2$ by suitable linear combinations and changing
variables, we may assume $\partial_3G_1(p_2)=1$ and $\partial_3G_2(p_2)=0$. Since $X$ is
quasi-smooth, $\partial_0G_2(p_2)\ne0$, and we may further assume $\partial_0G_2(p_2)=1$.
Let $\beta_1,\beta_2$ be the two distinct roots of
\[
\begin{vmatrix}
\beta+\partial_0G_1(p_2)-\gamma & \partial_1G_1(p_2)-\delta\\
\partial_0G_2(p_2) & \beta+\partial_1G_2(p_2)
\end{vmatrix}=0
\]
and put $q_i:=[0:0:1:0:0:\beta_i]$ for $i=1,2$. Then $p\ne q_1,q_2$.

Work near $\Gamma\setminus\{p_5\}$ in the chart $x_2=1$. Write
$a_1:=\partial_0G_1(p_2)$, $b_1:=\partial_1G_1(p_2)$, $b_2:=\partial_1G_2(p_2)$, and let $g_i$ be the coefficient of $x_4^2$ in $G_i$. By the normalizations above (and since $G_1,G_2$ have no term $x_2^4$ and $\partial_4G_i(p_2)=0$), $X$ is defined in $\C^5_{x_0,x_1,x_3,x_4,x_5}$ by
\[
F_1=x_0x_5+a_1x_0+b_1x_1+x_3+Q_1=0,\qquad F_2=x_1x_5+x_0+b_2x_1+Q_2=0,
\]
with $Q_1,Q_2\in(x_0,x_1,x_3,x_4)^2$, and $\Gamma=(x_0=x_1=x_3=x_4=0)$.
Along $\Gamma$ we have $\partial(F_1,F_2)/\partial(x_0,x_3)=-1\ne0$, so by the implicit function theorem the functions $x_1,x_4,x_5$ are local coordinates on $X$, and $x_0,x_3$ are power series in them. In these coordinates $\Gamma$ is the curve $(x_1=x_4=0)$, since $\Gamma\subset X$ is the locus where $x_0=x_1=x_3=x_4=0$. The functions $x_0,x_3$ vanish on $\Gamma$, so they lie in the ideal $(x_1,x_4)$. Since $Q_1,Q_2\in(x_0,x_1,x_3,x_4)^2$, it follows that $Q_1,Q_2\in(x_1,x_4)^2$ as functions of $(x_1,x_4,x_5)$. In these coordinates
\begin{equation}\label{eq:x0x3}
x_0=-(x_5+b_2)\,x_1-Q_2,\qquad x_3=-(x_5+a_1)\,x_0-b_1x_1-Q_1 .
\end{equation}
Substituting \eqref{eq:x0x3} into the equation of $S$ gives
\begin{align*}
x_3+\gamma x_0+\delta x_1&=-(x_5+a_1-\gamma)\,x_0-(b_1-\delta)\,x_1-Q_1\\
&=\bigl\{(x_5+a_1-\gamma)(x_5+b_2)-(b_1-\delta)\bigr\}x_1+(x_5+a_1-\gamma)\,Q_2-Q_1 .
\end{align*}
By the definition of $\beta_1,\beta_2$ the bracket equals $(x_5-\beta_1)(x_5-\beta_2)$. Thus, near $\Gamma\setminus\{p_5\}$, $S$ is defined in $X$ by
\begin{equation}\label{eq:S}
(x_5-\beta_1)(x_5-\beta_2)\,x_1+(x_5+a_1-\gamma)\,Q_2-Q_1=0,\qquad Q_1,Q_2\in(x_1,x_4)^2 .
\end{equation}
In particular the differential of \eqref{eq:S} at a point of $\Gamma$ is $(x_5-\beta_1)(x_5-\beta_2)\,dx_1$, so $S$ is smooth at every point of $\Gamma\setminus\{p_5,q_1,q_2\}$.

Put $w:=x_5-\beta_1$ and $\mathfrak m:=(x_1,x_4,w)$. Since $\beta_1+\beta_2=-(a_1+b_2-\gamma)$, equation \eqref{eq:S} at $q_1$ reads
\[
(\beta_1-\beta_2)\,wx_1+w^2x_1+(\beta_1+a_1-\gamma+w)\,Q_2-Q_1=0 ,
\]
so $S$ is singular at $q_1$. Modulo $\mathfrak m^3$, $Q_i\equiv g_i\,x_4^2+(\text{terms in }x_1^2,\ x_1x_4)$ (because $x_0,x_3\in(x_1)+\mathfrak m^2$ by \eqref{eq:x0x3}). Hence the quadratic part of \eqref{eq:S} at $q_1$ is
\[
(\beta_1-\beta_2)\,wx_1+\bigl\{(\beta_1+a_1-\gamma)\,g_2-g_1\bigr\}x_4^2+(\text{terms in }x_1^2,\ x_1x_4).
\]
At least one of $g_1,g_2$ is nonzero, since otherwise $p_4\in X$ and $X$ would not be quasi-smooth at $p_4$. As $\delta$ varies, $\beta_1+a_1-\gamma$ takes general values, so for general $\gamma,\delta$ the coefficients of $wx_1$ and $x_4^2$ are both nonzero. Therefore this quadratic form has rank~$3$, and $S$ has an $A_1$ singularity at~$q_1$. Similarly, $S$ has an $A_1$ singularity at~$q_2$.

The singular points of $S$ on $\Gamma$ are $q_1$, $q_2$ and $p_5$, where $S$ has $A_1$ singularities at $q_1,q_2$ and a $\frac13(1,2)$ singularity at $p_5$. Since $K_S\sim_{\Q}0$ and $(\cO_S(1)\cdot\Gamma)_S=\frac13$,
\[
(\Gamma^2)_S=(K_S+\Gamma\cdot\Gamma)_S=-2+\frac12+\frac12+\frac23=-\frac13 .
\]
Moreover $(\cO_S(1)^2)_S=(\cO_X(1)^3)_X=\frac83$.

We claim that $x_0$ and $x_1$ vanish to order at least $2$ along $\Gamma$ on $S$. It suffices to work at a general point $y\in\Gamma$, so that $(x_5-\beta_1)(x_5-\beta_2)\ne0$ at $y$. By \eqref{eq:S}, $S$ is smooth at $y$ with local coordinates $x_4,x_5$, and $\Gamma=(x_4=0)_S$. Dividing \eqref{eq:S} by the unit $(x_5-\beta_1)(x_5-\beta_2)$ we get $x_1\in(x_1,x_4)^2=(x_1^2,x_1x_4,x_4^2)\subset x_1\mathfrak m_y+(x_4^2)$ in $\mathcal O_{S,y}$, where $\mathfrak m_y$ is the maximal ideal. By Nakayama's lemma, $x_1\in(x_4^2)$. Then \eqref{eq:x0x3} gives $x_0=-(x_5+b_2)x_1-Q_2\in(x_4^2)$, since $Q_2\in(x_1,x_4)^2\subset(x_4^2)$. As $x_4$ is a local equation of $\Gamma$ on $S$, this proves the claim.

By the Claim, $\ord_\Gamma(x_0=0)_S\ge2$ and $\ord_\Gamma(x_1=0)_S\ge2$. Moreover $(x_0=x_1=0)_S=(x_0=x_1=x_3=0)_X$ is set-theoretically $\Gamma$. Hence Lemma~\ref{lem:seshadri}(2) shows that $\cO_S(1)-u\Gamma$ is nef for $0\le u\le2$. For $0\le u\le2$ we have $((\cO_S(1)-u\Gamma)\cdot\Gamma)_S=\frac13+\frac13u$ and
\[
\vol(\cO_S(1)-u\Gamma)=(\cO_S(1)-u\Gamma)^2=\frac83-\frac23u-\frac13u^2 ,
\]
which vanishes at $u=2$. Thus $\cO_S(1)-2\Gamma$ is nef but not big, and the pseudoeffective threshold of $\Gamma$ is exactly $2$.

Since $S$ is smooth at $p$ and $p\notin\{q_1,q_2\}$ for general $\gamma,\delta$, the Okounkov body $\mathbf{O}$ of $\cO_S(1)$ associated to $p\lhd\Gamma$ is
\[
\mathbf{O}=\Bigl\{(x,y)\in\R^2\ \Big|\ 0\le x\le2,\ 0\le y\le\frac13+\frac13x\Bigr\},
\]
and $\vol_{\R^2}(\mathbf{O})=\frac43$. Since $\mathbf{O}$ is a trapezoid, a direct computation of its barycenter gives
\[
S(\cO_S(1);\Gamma)=\frac76,\qquad S(\cO_S(1);\Gamma\triangleright p)=\frac{13}{36},
\]
and by Proposition~\ref{prop:inductive} and Proposition~\ref{prop:flag},
\begin{align*}
\delta_p(\cO_S(1))&\ge\min\Bigl\{\frac1{S(\cO_S(1);\Gamma)},\ \frac1{S(\cO_S(1);\Gamma\triangleright p)}\Bigr\}=\min\Bigl\{\frac67,\frac{36}{13}\Bigr\}=\frac67,\\
\delta_p(\cO_X(1))&\ge\min\Bigl\{4,\ \frac43\,\delta_p(\cO_S(1))\Bigr\}\ge\frac87.
\end{align*}
\end{enumerate}

\subsection{Family \No~6}

Let $X=X_{4,5}\subset\P(1,1,1,2,2,3)$ be a member of \No~6. After a change of variables, the
defining polynomials of $X$ can be written as
\begin{align*}
F_1&=x_0x_5+G_1,\\
F_2&=x_3x_5+G_2,
\end{align*}
where $G_1,G_2\in\C[x_0,x_1,x_2,x_3,x_4]$ are quasi-homogeneous polynomials of degree~$4$ and~$5$, respectively.
The curve $(x_0=x_3=0)_X$ is a union of flopping curves.

\subsubsection{Singular point of type $\frac13(1,-1,1)$}

Since $(x_0=x_1=x_2=x_3=0)_X=\{p_5\}$ and $\dim(x_0=x_1=0)_X=1$, after a change of variables we
may assume $\dim(x_0=x_1=x_2=0)_X=0$.
Applying Proposition~\ref{prop:distinguished} with $(a_0,a_1,a_2,a_3,a_4,a_5)=(1,2,2,1,1,3)$
gives $\delta_{p_5}(\cO_X(1))\ge1$; assume $\delta_{p_5}(\cO_X(1))=1$. By the proof of that
proposition, for $S:=(x_2=0)_X$ we have
$\delta_{p_5}(\cO_X(1))=\frac43\delta_{p_5}(\cO_S(1))$. By \cite[Theorem~3.2]{AZ22}, if $v$ is a
minimizer of $\delta_{p_5}(\cO_X(1))$ then $\dim C_X(v)=1$. On the other hand, by the argument
for smooth points below, $\delta_p(\cO_X(1))>1$ for every $p\in X_{\mathrm{sm}}$, so that
$1=\delta_{C_X(v)}(\cO_X(1))>1$, a contradiction. Therefore $\delta_{p_5}(\cO_X(1))>1$.

\subsubsection{Singular point of type $\frac12(1,-1,1)$}

Let $p\in X$ be a singular point of type $\frac12(1,-1,1)$. If $p$ is a distinguished singular
point, then applying Proposition~\ref{prop:distinguished} with
$(a_0,a_1,a_2,a_3,a_4,a_5)=(2,3,1,1,1,2)$ gives $\delta_p(\cO_X(1))\ge2$.
Otherwise, after a change of variables we may assume $p=p_4$ and
\[
F_1|_{(x_0=x_1=x_2=0)}=x_3x_4,\qquad F_2|_{(x_0=x_1=x_2=0)}=x_3x_5,
\]
and then $\Gamma:=(x_0=x_1=x_2=x_3=0)_{\P}$ is contained in $X$. Along $\Gamma$ we have
\[
J_X=\begin{pmatrix}
x_5 & 0 & 0 & x_4 & 0 & 0\\
\alpha x_4^2 & \beta x_4^2 & \gamma x_4^2 & x_5 & 0 & 0
\end{pmatrix},\qquad\alpha,\beta,\gamma\in\C .
\]
Hence for a general $S\in|\cO_X(1)|$ the surface $S$ is quasi-smooth at every point of $\Gamma$.
By \cite[Lemma~2.18(2)]{CO26} we have
\[
K_S\sim_{\Q}0,\qquad(\Gamma^2)_S=(K_S+\Gamma\cdot\Gamma)_S=-2+\frac12+\frac23=-\frac56 .
\]
Since $\Gamma$ is the only curve in $(x_0=x_1=x_2=0)_X$, the divisor $\cO_S(1)-\Gamma$ is nef by Lemma~\ref{lem:seshadri}(2).
For $0\le u\le1$ we have $(\cO_S(1)-u\Gamma)|_\Gamma\sim_{\R}\frac16+\frac56u$, so the Okounkov
body $\mathbf{O}$ of $\cO_S(1)$ associated to $p\lhd\Gamma$ satisfies
\[
\mathbf{O}\cap\{(x,y)\in\R^2\mid x\le1\}
=\Bigl\{(x,y)\in\R^2\ \Big|\ 0\le x\le1,\ 0\le y\le\frac16+\frac56x\Bigr\},
\]
and $\vol_{\R^2}(\mathbf{O})=\frac56$. Thus by Lemma~\ref{lem:convex}
\[
S(\cO_S(1);\Gamma)\le\frac{47}{60},\qquad S(\cO_S(1);\Gamma\triangleright p)\le\frac{173}{360},
\]
and by Proposition~\ref{prop:inductive} and Proposition~\ref{prop:flag} (note that the
coefficient of $p$ in the different on $\Gamma$ is $\frac12$),
\begin{align*}
\delta_p(\cO_S(1))&\ge\min\Bigl\{\frac1{S(\cO_S(1);\Gamma)},\ \frac1{2S(\cO_S(1);\Gamma\triangleright p)}\Bigr\}=\frac{180}{173},\\
\delta_p(\cO_X(1))&\ge\min\Bigl\{4,\ \frac43\,\delta_p(\cO_S(1))\Bigr\}\ge\frac{240}{173}.
\end{align*}
Similarly, in this case we have $S(\cO_S(1);\Gamma\triangleright q)\le\frac{173}{360}$ for every
$q\in\Gamma\cap X_{\mathrm{sm}}$. Since $q$ is a smooth point of $S$, the different has no contribution at $q$, so
\[
\delta_q(\cO_S(1))\ge\min\Bigl\{\frac{60}{47},\ \frac{360}{173}\Bigr\}=\frac{60}{47},\qquad
\delta_q(\cO_X(1))\ge\min\Bigl\{4,\ \frac43\cdot\frac{60}{47}\Bigr\}=\frac{80}{47}.
\]

\subsubsection{Smooth point}

Let $p\in X$ be a smooth point. First consider the case $p\notin(x_0=x_3=0)_X$. After a change
of variables we may assume $p=p_0$. Take a general $S\in|\mathfrak{m}_p\cO_X(2)|$.
Then $S$ is quasi-smooth at $p$ and $\dim(x_1=x_2=0)_S=0$, so by Lemma~\ref{lem:seshadri} we have
$\varepsilon_p(\cO_S(1))\ge1$, and by Proposition~\ref{prop:inductive} and
Corollary~\ref{cor:AZ}
\[
\delta_p(\cO_X(1))\ge\min\Bigl\{8,\ \frac43\,\delta_p(\cO_S(1))\Bigr\}
\ge\min\Bigl\{8,\ \frac{4\varepsilon_p(\cO_S(1))}{(\cO_S(1)^2)}\Bigr\}\ge\frac65 .
\]
Next consider the case $p\in(x_0=x_3=0)_X$. By the argument above we may assume $p=p_1$ after a
change of variables. Then the flopping curve $\Gamma$ through $p$ is
\[
\Gamma=\{[0:\alpha:0:0:0:\beta]\in\P\mid[\alpha:\beta]\in\P(1,3)\},
\]
and along $\Gamma$ the Jacobian matrix of $X$ is
\[
J_X=\begin{pmatrix}
\beta+\alpha^3\partial_0G_1(p_1) & 0 & \alpha^3\partial_2G_1(p_1) & \alpha^2\partial_3G_1(p_1) & \alpha^2\partial_4G_1(p_1) & 0\\[2pt]
\alpha^4\partial_0G_2(p_1) & 0 & \alpha^4\partial_2G_2(p_1) & \beta+\alpha^3\partial_3G_2(p_1) & \alpha^3\partial_4G_2(p_1) & 0
\end{pmatrix}.
\]
Let $S:=(\gamma x_0x_1+\delta x_2x_1+\epsilon x_3+x_4=0)_X$ with $\gamma,\delta,\epsilon\in\C$
general. Then
{\small\setlength{\arraycolsep}{3pt}
\[
J_S=\begin{pmatrix}
\beta+\alpha^3\partial_0G_1(p_1) & 0 & \alpha^3\partial_2G_1(p_1) & \alpha^2\partial_3G_1(p_1) & \alpha^2\partial_4G_1(p_1) & 0\\[2pt]
\alpha^4\partial_0G_2(p_1) & 0 & \alpha^4\partial_2G_2(p_1) & \beta+\alpha^3\partial_3G_2(p_1) & \alpha^3\partial_4G_2(p_1) & 0\\[2pt]
\alpha\gamma & 0 & \alpha\delta & \epsilon & 1 & 0
\end{pmatrix},
\]}
and there exist two points $q_1,q_2\in\Gamma$ such that on $\Gamma\setminus\{q_1,q_2\}$
\[
\begin{vmatrix}
\beta+\alpha^3\partial_0G_1(p_1) & \alpha^2\partial_3G_1(p_1) & \alpha^2\partial_4G_1(p_1)\\
\alpha^4\partial_0G_2(p_1) & \beta+\alpha^3\partial_3G_2(p_1) & \alpha^3\partial_4G_2(p_1)\\
\alpha\gamma & \epsilon & 1
\end{vmatrix}\neq0 .
\]
At $q_1$ and $q_2$ we have $\operatorname{rank}J_S=3$ since $S$ is general. Hence $S$ is
quasi-smooth at every point of $\Gamma$. By \cite[Lemma~2.18(2)]{CO26} we have
\[
K_S\sim_{\Q}\cO_S(1),\qquad(\Gamma^2)_S=(K_S+\Gamma\cdot\Gamma)_S-(\cO_S(1)\cdot\Gamma)_S=-2+\frac23-\frac13=-\frac53 .
\]
Also, since $\epsilon$ is general, $\Gamma$ is the only curve in $(x_0=x_2=0)_S$,
so $\cO_S(1)-\Gamma$ is nef by Lemma~\ref{lem:seshadri}(2). For $0\le u\le1$ we have
$(\cO_S(1)-u\Gamma)|_\Gamma\sim_{\R}\frac13+\frac53u$, so the Okounkov body $\mathbf{O}$ of
$\cO_S(1)$ associated to $p\lhd\Gamma$ satisfies
\[
\mathbf{O}\cap\{(x,y)\in\R^2\mid x\le1\}
=\Bigl\{(x,y)\in\R^2\ \Big|\ 0\le x\le1,\ 0\le y\le\frac13+\frac53x\Bigr\}
\]
and $\vol_{\R^2}(\mathbf{O})=\frac53$. Therefore Lemma~\ref{lem:convex} gives
\[
S(\cO_S(1);\Gamma)\le\frac{47}{60},\qquad S(\cO_S(1);\Gamma\triangleright p)\le\frac{173}{180},
\]
and by Proposition~\ref{prop:inductive} and Proposition~\ref{prop:flag},
\begin{align*}
\delta_p(\cO_S(1))&\ge\min\Bigl\{\frac1{S(\cO_S(1);\Gamma)},\ \frac1{S(\cO_S(1);\Gamma\triangleright p)}\Bigr\}=\frac{180}{173},\\
\delta_p(\cO_X(1))&\ge\min\Bigl\{4,\ \frac43\,\delta_p(\cO_S(1))\Bigr\}\ge\frac{240}{173}.
\end{align*}

\subsection{Family \No~9}

Let $X=X_{5,6}\subset\P(1,1,1,2,3,4)$ be a member of \No~9. After a change of variables, the
defining polynomials of $X$ can be written as
\begin{align*}
F_1&=x_0x_5+G_1,\\
F_2&=x_3x_5+G_2,
\end{align*}
where $G_1,G_2\in\C[x_0,x_1,x_2,x_3,x_4]$.

\subsubsection{Singular point of type $\frac14(1,-1,1)$}

\begin{enumerate}[label=(\roman*)]
\item Suppose $\dim(x_0=x_1=x_2=0)_X=1$, and put $\Gamma:=(x_0=x_1=x_2=0)_X$.
Since $(x_0=0)_X$ is quasi-smooth away from finitely many points, Bertini's theorem allows us,
after a change of variables, to write
\[
(x_0=x_1=0)_X=m\Gamma+\Delta,
\]
where $\Delta$ is irreducible and reduced and $m\in\Z_{>0}$. If $F_1|_{(x_0=x_1=0)}=x_2^{5-2a}x_3^{a}$ with $a\in\{0,1,2\}$, then one easily checks that
$\Delta$ is empty, reducible or non-reduced; this is a contradiction.
Hence if $\dim(x_0=x_1=x_2=0)_X=1$, then $G_1(0,x_1,x_2,0,x_4)$ has no factor of multiplicity
at least~$3$.

After a change of variables we may assume $\dim(x_0=x_3=x_4=0)_X=0$, that $(x_0=x_3=0)_X$ is an
irreducible curve, and that $G_1(0,x_1,x_2,0,0)$ has no factor of multiplicity at least~$3$.
Applying Proposition~\ref{prop:distinguished} with $(a_0,a_1,a_2,a_3,a_4,a_5)=(1,2,3,1,1,4)$, we obtain
\begin{align*}
\delta_{p_5}(\cO_X(1))&\ge\min\Bigl\{4a_2,\ \frac{4a_0a_1(a_3+a_4)}{a_1d_1+a_0d_2},\
\inf_{Q\in\P(a_3,a_4)}\frac{4a_1a_3a_4d_1}{d_1d_2+a_3a_4(a_1d_1-a_0d_2)n_Q}\Bigr\}\\
&\ge\min\Bigl\{12,\ 1,\ \inf_{Q\in\P(a_3,a_4)}\frac{40}{30+4n_Q}\Bigr\}\\
&\ge1 .
\end{align*}
Here we used $n_Q\le2$ for every $Q\in\P^1$, which holds by assumption.

Assume that $\delta_{p_5}(\cO_X(1))=1$. By the proof of that proposition, for $S:=(x_3=0)_X$ we have
$\delta_{p_5}(\cO_X(1))=\frac43\delta_{p_5}(\cO_S(1))$. By \cite[Theorem~3.2]{AZ22}, if $v$ is a
minimizer of $\delta_{p_5}(\cO_X(1))$, then $\dim C_X(v)=1$. On the other hand, by the argument
in the subsection on smooth points below, $\delta_\Gamma(\cO_X(1))>1$ for every curve $\Gamma$ on $X$, so that
$1=\delta_{C_X(v)}(\cO_X(1))>1$, a contradiction. Thus $\delta_{p_5}(\cO_X(1))>1$.

\item Suppose $\dim(x_0=x_1=x_2=0)_X=0$. By Bertini's theorem we may assume that
$(x_0=x_1=0)_X$ is irreducible and $\dim(x_0=x_1=x_3=0)_X=0$. Put $S:=(x_1=0)_X$.
Let $\pi\colon T\to S$ be the morphism obtained by successively blowing up the
$\frac14(1,3)$ singular point, the $\frac13(1,2)$ singular point and the $\frac12(1,1)$ singular
point, with weights $\frac14(1,3)$, $\frac13(1,2)$ and $\frac12(1,1)$ respectively, and let
$E_1,E_2,E_3$ be the corresponding exceptional divisors. Then
\begin{gather*}
K_T=\pi^*K_S,\qquad(E_1^2)_T=(E_2^2)_T=(E_3^2)_T=-2,\\
(E_1\cdot E_2)_T=(E_2\cdot E_3)_T=1,\qquad(E_1\cdot E_3)_T=0,
\end{gather*}
and $E_2$, $E_3$ correspond to the exceptional divisors of the weighted blow-ups at $p_5$ with
weights $\frac12(1,1)$ and $\frac14(3,1)$, respectively.
One easily checks that for $C:=\pi^{-1}_*((x_0=0)_S)$ we have
\[
C\sim\pi^*\cO_S(1)-\frac54E_1-\frac32E_2-\frac34E_3
\]
and $(C\cdot E_1)_T=(C\cdot E_2)_T=1$, $(C\cdot E_3)_T=0$. For $0\le s\le\frac34$, $0\le t\le\frac56$
and $0\le u\le\frac34$, let
\begin{align*}
\pi^*\cO_S(1)-sE_1&=P_1(s)+N_1(s),\\
\pi^*\cO_S(1)-tE_2&=P_2(t)+N_2(t),\\
\pi^*\cO_S(1)-uE_3&=P_3(u)+N_3(u)
\end{align*}
be the Zariski decompositions, where $P_i$ and $N_i$ are the positive and negative parts. Then
\begin{align*}
P_1(s)&=\pi^*\cO_S(1)-sE_1-\frac{2s}3E_2-\frac s3E_3, & N_1(s)&=\frac{2s}3E_2+\frac s3E_3,\\
P_2(t)&=\pi^*\cO_S(1)-\frac t2E_1-tE_2-\frac t2E_3, & N_2(t)&=\frac t2E_1+\frac t2E_3,\\
P_3(u)&=\pi^*\cO_S(1)-\frac u3E_1-\frac{2u}3E_2-uE_3, & N_3(u)&=\frac u3E_1+\frac{2u}3E_2 .
\end{align*}
Indeed, each $P_i(\cdot)$ is $\R$-linearly equivalent to a linear combination, with nonnegative
real coefficients, of $\pi^*\cO_S(1)$, $C$, $E_1$, $E_2$, $E_3$, and
$(P_i(\cdot)\cdot C)_T$, $(P_i(\cdot)\cdot E_1)_T$, $(P_i(\cdot)\cdot E_2)_T$,
$(P_i(\cdot)\cdot E_3)_T\ge0$, so it is a nef divisor.

Define $r_1,r_2\in T$ by $\{r_1\}=E_1\cap E_2$ and $\{r_2\}=E_2\cap E_3$, and choose
$q_1\in E_1\setminus\{r_1\}$, $q_2\in E_2\setminus\{r_1,r_2\}$ and $q_3\in E_3\setminus\{r_2\}$
arbitrarily. For $i=1,2,3$ let $\mathbf{O}_i$ be the Okounkov body of $\pi^*\cO_S(1)$ associated to
$q_i\lhd E_i$, and for $j=1,2$ let $\mathbf{O}'_j$ be the Okounkov body of $\pi^*\cO_S(1)$ associated to
$r_j\lhd E_j$. Then
\begin{align*}
\mathbf{O}_1\cap\{x\le\tfrac34\}&=\bigl\{(x,y)\in\R^2\bigm|0\le x\le\tfrac34,\ 0\le y\le\tfrac43x\bigr\},\\
\mathbf{O}_2\cap\{x\le\tfrac56\}&=\bigl\{(x,y)\in\R^2\bigm|0\le x\le\tfrac56,\ 0\le y\le x\bigr\},\\
\mathbf{O}_3\cap\{x\le\tfrac34\}&=\bigl\{(x,y)\in\R^2\bigm|0\le x\le\tfrac34,\ 0\le y\le\tfrac43x\bigr\},\\
\mathbf{O}'_1\cap\{x\le\tfrac34\}&=\bigl\{(x,y)\in\R^2\bigm|0\le x\le\tfrac34,\ \tfrac{2x}3\le y\le2x\bigr\},\\
\mathbf{O}'_2\cap\{x\le\tfrac56\}&=\bigl\{(x,y)\in\R^2\bigm|0\le x\le\tfrac56,\ \tfrac x2\le y\le\tfrac{3x}2\bigr\}.
\end{align*}
Since $\vol_{\R^2}(\mathbf{O}_i)=\vol_{\R^2}(\mathbf{O}'_j)=\frac58$ for $i=1,2,3$ and $j=1,2$,
Lemma~\ref{lem:convex} gives
\begin{align*}
S(\pi^*\cO_S(1);E_1)&\le\frac23, & S(\pi^*\cO_S(1);E_1\triangleright q_1)&\le\frac59,\\
S(\pi^*\cO_S(1);E_2)&\le\frac79, & S(\pi^*\cO_S(1);E_2\triangleright q_2)&\le\frac12,\\
S(\pi^*\cO_S(1);E_3)&\le\frac23, & S(\pi^*\cO_S(1);E_3\triangleright q_3)&\le\frac59,\\
S(\pi^*\cO_S(1);E_1)&\le\frac23, & S(\pi^*\cO_S(1);E_1\triangleright r_1)&\le1,\\
S(\pi^*\cO_S(1);E_2)&\le\frac79, & S(\pi^*\cO_S(1);E_2\triangleright r_2)&\le\frac89.
\end{align*}
Therefore, by Proposition~\ref{prop:inductive} and Proposition~\ref{prop:flag},
\begin{align*}
\delta_{p_5}(\cO_S(1))&=\inf_{q\in E_1\cup E_2\cup E_3}\delta_q(\pi^*\cO_S(1))\\
&\ge\min\Bigl\{\frac1{S(\pi^*\cO_S(1);E_i)},\ \frac1{S(\pi^*\cO_S(1);E_i\triangleright q_i)},\\
&\hspace{4em}\frac1{S(\pi^*\cO_S(1);E_j\triangleright r_j)}\ \Bigm|\ i=1,2,3,\ j=1,2\Bigr\}\\
&\ge1,\\
\delta_{p_5}(\cO_X(1))&\ge\min\Bigl\{4,\ \frac43\,\delta_{p_5}(\cO_S(1))\Bigr\}\\
&\ge\frac43.
\end{align*}
\end{enumerate}

\subsubsection{Singular point of type $\frac12(1,-1,1)$}

Let $p\in X$ be a singular point of type $\frac12(1,-1,1)$. If $p$ is a distinguished singular
point, then applying Proposition~\ref{prop:distinguished} with
$(a_0,a_1,a_2,a_3,a_4,a_5)=(3,4,1,1,1,2)$ gives $\delta_p(\cO_X(1))\ge\frac{12}{5}$.
Otherwise, after a change of variables we may assume $p=p_3$ and
\[
F_1|_{(x_0=x_1=x_2=0)}=0,\qquad F_2|_{(x_0=x_1=x_2=0)}=x_3x_5+x_4^2,
\]
and then $\Gamma:=(x_0=x_1=x_2=x_3x_5+x_4^2=0)_{\P}$ is contained in $X$. Along $\Gamma$ we have
\[
J_X=\begin{pmatrix}
x_5+\alpha x_3^2 & \beta x_3^2 & \gamma x_3^2 & 0 & 0 & 0\\
\delta x_3x_4 & \epsilon x_3x_4 & \zeta x_3x_4 & x_5 & 2x_4 & x_3
\end{pmatrix},\qquad\alpha,\beta,\gamma,\delta,\epsilon,\zeta\in\C .
\]
Hence for a general $S\in|\cO_X(1)|$ the surface $S$ is quasi-smooth at every point of $\Gamma$.
By \cite[Lemma~2.18(2)]{CO26} we have
\[
K_S\sim_{\Q}0,\qquad(\Gamma^2)_S=(K_S+\Gamma\cdot\Gamma)_S=-2+\frac12+\frac34=-\frac34 .
\]
Since $\Gamma$ is the only curve in $(x_0=x_1=x_2=0)_X$, the divisor $\cO_S(1)-\Gamma$ is nef by Lemma~\ref{lem:seshadri}(2).
For $0\le u\le1$ we have $(\cO_S(1)-u\Gamma)|_\Gamma\sim_{\R}\frac14+\frac34u$, so the Okounkov
body $\mathbf{O}$ of $\cO_S(1)$ associated to $p\lhd\Gamma$ is
\[
\mathbf{O}=\Bigl\{(x,y)\in\R^2\ \Big|\ 0\le x\le1,\ 0\le y\le\frac14+\frac34x\Bigr\},
\]
and $\vol_{\R^2}(\mathbf{O})=\frac58$. Since $\mathbf{O}$ is a trapezoid, a direct computation of its barycenter gives
\[
S(\cO_S(1);\Gamma)=\frac35,\qquad S(\cO_S(1);\Gamma\triangleright p)=\frac7{20},
\]
and by Proposition~\ref{prop:inductive} and Proposition~\ref{prop:flag} (the coefficient of $p$ in the
different on $\Gamma$ is $\frac12$),
\begin{align*}
\delta_p(\cO_S(1))&\ge\min\Bigl\{\frac1{S(\cO_S(1);\Gamma)},\ \frac1{2S(\cO_S(1);\Gamma\triangleright p)}\Bigr\}=\min\Bigl\{\frac53,\frac{10}7\Bigr\}=\frac{10}7,\\
\delta_p(\cO_X(1))&\ge\min\Bigl\{4,\ \frac43\,\delta_p(\cO_S(1))\Bigr\}\ge\frac{40}{21}.
\end{align*}
Similarly, in this case we have $S(\cO_S(1);\Gamma\triangleright q)\le\frac7{20}$ for every
$q\in\Gamma\cap X_{\mathrm{sm}}$, and hence
$\delta_q(\cO_X(1))\ge\min\bigl\{4,\ \frac43\min\{\frac53,\frac{20}7\}\bigr\}=\frac{20}9$
(by Proposition~\ref{prop:inductive} and Proposition~\ref{prop:flag}).

\subsubsection{Smooth point}

Let $p\in X$ be a smooth point. First consider the case $p\notin(x_0=x_3=0)_X$. As before we may
assume $p=p_0$ after a change of variables. Take a general $S\in|\mathfrak{m}_p\cO_X(2)|$. Then
$S$ is quasi-smooth at $p$ and $\dim(x_1=x_2=0)_S=0$, so by Lemma~\ref{lem:seshadri} we have
$\varepsilon_p(\cO_S(1))\ge1$, and by Proposition~\ref{prop:inductive} and
Corollary~\ref{cor:AZ}
\[
\delta_p(\cO_X(1))\ge\min\Bigl\{8,\ \frac43\,\delta_p(\cO_S(1))\Bigr\}
\ge\min\Bigl\{8,\ \frac{4\varepsilon_p(\cO_S(1))}{(\cO_S(1)^2)}\Bigr\}\ge\frac85 .
\]
Next consider the case $p\in(x_0=x_3=0)_X$. By the argument above we may assume $p=p_1$ after a
change of variables. Then the flopping curve $\Gamma$ through $p$ is
\[
\Gamma=\{[0:\alpha:0:0:0:\beta]\in\P\mid[\alpha:\beta]\in\P(1,4)\}.
\]
First assume that $\Gamma$ does not pass through the $\frac12$ singular point. As for \No~6, let
$S:=(\gamma x_0x_1^2+\delta x_2x_1^2+\epsilon x_1x_3+x_4=0)_X$ with $\gamma,\delta,\epsilon\in\C$ general.
Then $S$ is quasi-smooth at every point of $\Gamma$, and by \cite[Lemma~2.18(2)]{CO26} we have
\[
K_S\sim_{\Q}\cO_S(2),\qquad(\Gamma^2)_S=(K_S+\Gamma\cdot\Gamma)_S-(K_S\cdot\Gamma)_S=-2+\frac34-\frac12=-\frac74 .
\]
Since by assumption $\Gamma$ is the only curve in $(x_0=x_2=0)_S$, the divisor $\cO_S(1)-\Gamma$
is nef by Lemma~\ref{lem:seshadri}(2). For $0\le u\le1$ we have $(\cO_S(1)-u\Gamma)|_\Gamma\sim_{\R}\frac14+\frac74u$, so the Okounkov
body $\mathbf{O}$ of $\cO_S(1)$ associated to $p\lhd\Gamma$ satisfies
\[
\mathbf{O}\cap\{(x,y)\in\R^2\mid x\le1\}
=\Bigl\{(x,y)\in\R^2\ \Big|\ 0\le x\le1,\ 0\le y\le\frac14+\frac74x\Bigr\}
\]
and $\vol_{\R^2}(\mathbf{O})=\frac{15}8$. Therefore Lemma~\ref{lem:convex} gives
\[
S(\cO_S(1);\Gamma)\le\frac{79}{90},\qquad S(\cO_S(1);\Gamma\triangleright p)\le\frac{401}{360},
\]
and by Proposition~\ref{prop:inductive} and Proposition~\ref{prop:flag},
\begin{align*}
\delta_p(\cO_S(1))&\ge\min\Bigl\{\frac1{S(\cO_S(1);\Gamma)},\ \frac1{S(\cO_S(1);\Gamma\triangleright p)}\Bigr\}=\frac{360}{401},\\
\delta_p(\cO_X(1))&\ge\min\Bigl\{12,\ \frac43\,\delta_p(\cO_S(1))\Bigr\}\ge\frac{480}{401}.
\end{align*}

It remains to treat the case where $\Gamma$ contains the $\frac12$ singular point $q$; we use
Lemma~\ref{lem:AZ22}. First, $\delta_\Gamma(\cO_X(1))\ge\delta_q(\cO_X(1))>\frac43$.
Moreover, condition~(1) of that lemma is satisfied by Lemma~\ref{lem:AX-SX}, so that
$\delta_p(\cO_X(1))>1$.

\subsection{Family \No~10}

Let $X=X_{5,6}\subset\P(1,1,2,2,3,3)$ be a member of \No~10, and let $F_1,F_2$ be the defining
polynomials of $X$.

\subsubsection{Singular point of type $\frac12(1,-1,1)$}

Let $p\in X$ be a singular point of type $\frac12(1,-1,1)$. After a change of variables we may
assume $p=p_2$.
\begin{enumerate}[label=(\roman*)]
\item If $\dim(x_0=x_1=x_3=0)_X=0$, then Proposition~\ref{prop:quotient} with $(a,n)=(1,2)$ gives
$\delta_p(\cO_X(1))\ge\frac65$.
\item Suppose $\dim(x_0=x_1=x_3=0)_X=1$. After a change of variables, $\Gamma:=(x_0=x_1=x_3=x_5=0)_{\P}\subset X$ and
\begin{align*}
F_1|_{(x_0=x_1=0)}&=x_3x_4+(\alpha x_2+\beta x_3)x_5,\\
F_2|_{(x_0=x_1=0)}&=x_4x_5+x_2x_3(x_2+x_3),\qquad\alpha,\beta\in\C .
\end{align*}
Along $\Gamma$ we then have
\[
J_X=\begin{pmatrix}\gamma x_2^2&\delta x_2^2&0&x_4&0&\alpha x_2\\ \epsilon x_2x_4&\zeta x_2x_4&0&x_2^2&0&x_4\end{pmatrix},\qquad\gamma,\delta,\epsilon,\zeta\in\C .
\]
Hence, if we choose $S\in|\cO_X(1)|$ so that it is quasi-smooth along $(x_4^2-\alpha x_2^3=0)_\Gamma$,
then $S$ is quasi-smooth at every point of $\Gamma$. By \cite[Lemma~2.18(2)]{CO26} we have
\[
K_S\sim_{\Q}0,\qquad(\Gamma^2)_S=(K_S+\Gamma\cdot\Gamma)_S=-2+\frac12+\frac23=-\frac56 .
\]
By the definition of $\Gamma$, the divisor $\cO_S(1)-\frac13\Gamma$ is nef. For $0\le u\le1$ we have
$(\cO_S(1)-u\Gamma)|_\Gamma\sim_{\R}\frac16+\frac56u$, so the Okounkov body $\mathbf{O}$ of $\cO_S(1)$
associated to $p\lhd\Gamma$ satisfies
\[
\mathbf{O}\cap\bigl\{(x,y)\in\R^2\bigm|x\le\tfrac13\bigr\}
=\Bigl\{(x,y)\in\R^2\ \Big|\ 0\le x\le\frac13,\ 0\le y\le\frac16+\frac56x\Bigr\}
\]
and $\vol_{\R^2}(\mathbf{O})=\frac5{12}$. Thus Lemma~\ref{lem:convex} gives
\[
S(\cO_S(1);\Gamma)\le\frac{59}{90},\qquad S(\cO_S(1);\Gamma\triangleright p)\le\frac{101}{180},
\]
and by Proposition~\ref{prop:inductive} and Proposition~\ref{prop:flag},
\begin{align*}
\delta_p(\cO_S(1))&\ge\min\Bigl\{\frac1{S(\cO_S(1);\Gamma)},\ \frac1{2S(\cO_S(1);\Gamma\triangleright p)}\Bigr\}=\frac{90}{101},\\
\delta_p(\cO_X(1))&\ge\min\Bigl\{4,\ \frac43\,\delta_p(\cO_S(1))\Bigr\}\ge\frac{120}{101}.
\end{align*}
Next let $p\in\Gamma$ be a smooth point of $X$. Take the same $S$ and the flag $p\lhd\Gamma\subset S$. Then $(S,\Gamma)$ is plt at $p$ and
the different has coefficient $0$ at $p$, so $r=1$ in Proposition~\ref{prop:flag}. The bounds $S(\cO_S(1);\Gamma)\le\frac{59}{90}$ and
$S(\cO_S(1);\Gamma\triangleright p)\le\frac{101}{180}$ from Lemma~\ref{lem:convex} do not depend on $p$. Hence
\begin{align*}
\delta_p(\cO_S(1))&\ge\min\Bigl\{\frac{90}{59},\ \frac{180}{101}\Bigr\}=\frac{90}{59},\\
\delta_p(\cO_X(1))&\ge\min\Bigl\{4,\ \frac43\,\delta_p(\cO_S(1))\Bigr\}\ge\frac{120}{59}.
\end{align*}
\end{enumerate}

\subsubsection{Smooth point}

Let $p\in(x_0=x_1=0)_X$ be a smooth point of $X$. After a change of variables, we may assume that $S:=(x_0=0)_X$ is quasi-smooth at $p$. If $p$ lies on a curve $\Gamma$ as in
case~(ii) of the previous subsubsection, then $\delta_p(\cO_X(1))\ge\frac{120}{59}$ was shown there.
So we assume that $p$ is not of this form. After a change of variables we may assume $p=[0:0:1:0:1:0]$. Then
$\ell:=(x_0=x_1=x_3=x_5=0)_{\P}\not\subseteq X$, so there is no curve through $p$ in $(x_0=x_1=x_3=x_5=0)_X$.
Proposition~\ref{prop:quotient} applied to $S\in|\mathfrak{m}_p\cO_X(1)|$ with $(a,n)=(1,3)$, $r=1$ and $(g_1,\dots,g_4)=(x_0,x_1,x_3,x_5)$ gives
\[
\delta_p(\cO_X(1))\ge\min\Bigl\{4,\ \frac{4\cdot36}{30\cdot1\cdot1\cdot3}\Bigr\}=\frac85 .
\]

\subsection{Family \No~11}

Let $X=X_{6,6}\subset\P(1,1,1,2,3,5)$ be a member of \No~11. Let $F_1,F_2$ be the defining
polynomials of $X$. After a change of variables they can be written as
\begin{align*}
F_1&=x_0x_5+G_1,\\
F_2&=x_1x_5+G_2,
\end{align*}
where $G_1,G_2\in\C[x_0,x_1,x_2,x_3,x_4]$ are quasi-homogeneous polynomials. The curve
$(x_0=x_1=0)_X$ is a union of flopping curves.

\subsubsection{Singular point of type $\frac15(1,-1,2)$}

If $\dim(x_0=x_1=x_2=0)_X=0$, then Proposition~\ref{prop:distinguished} with
$(a_0,a_1,a_2,a_3,a_4,a_5)=(1,1,1,2,3,5)$ gives $\delta_{p_5}(\cO_X(1))\ge\frac43$.

Suppose $\dim(x_0=x_1=x_2=0)_X=1$. After a change of variables we may assume
\[
F_1|_{(x_0=x_1=x_2=0)}=x_3^3+x_4^2,\qquad F_2|_{(x_0=x_1=x_2=0)}=0,
\]
and we put $\Gamma:=(x_0=x_1=x_2=x_3^3+x_4^2=0)_{\P}$. Along $\Gamma$ we have
\[
J_X=\begin{pmatrix}
x_5+\alpha x_3x_4&\beta x_3x_4&\gamma x_3x_4&3x_3^2&2x_4&0\\
\delta x_3x_4&x_5+\epsilon x_3x_4&\zeta x_3x_4&0&0&0
\end{pmatrix},\qquad\alpha,\beta,\gamma,\delta,\epsilon,\zeta\in\C .
\]
Hence for general $\eta\in\C$ the surface $S:=(\eta x_0+x_2=0)_X$ is quasi-smooth at every point
of $\Gamma$. Let $\pi\colon T\to S$ be the weighted blow-up of $S$ at $p_5$ with
$\mathrm{wt}(x_3,x_4)=\frac15(2,3)$, and let $E$ be its exceptional divisor. Put
$\Gamma':=\pi^{-1}_*\Gamma$ and define $q\in\Gamma'$ by $\{q\}=\operatorname{Supp}(\Gamma'\cap E)$. Since
$\Gamma'|_E=(z_3^3+z_4^2=0)\subseteq\P(2,3)_{z_3,z_4}$, the curve $\Gamma'$ is smooth at $q$, so
$\Gamma'\cong\P^1$. One easily computes
\[
K_S\sim_{\Q}\cO_S,\qquad K_T=\pi^*K_S\sim_{\Q}\cO_T,\qquad(E^2)_T=-\frac56,
\]
\[
(\Gamma'^2)_T=(K_T+\Gamma'\cdot\Gamma')_T=-2,\qquad(E\cdot\Gamma')_T=1 .
\]
For $0\le u\le\frac65$, let $\pi^*\cO_S(1)-uE=P(u)+N(u)$ be the Zariski decomposition. One easily
checks that
\[
P(u)=\begin{cases}
\pi^*\cO_S(1)-uE & (0\le u\le\frac15),\\[2pt]
\pi^*\cO_S(1)-uE-\bigl(\frac12u-\frac1{10}\bigr)\Gamma' & (\frac15\le u\le\frac65),
\end{cases}
\]
\[
N(u)=\begin{cases}
0 & (0\le u\le\frac15),\\[2pt]
\bigl(\frac12u-\frac1{10}\bigr)\Gamma' & (\frac15\le u\le\frac65).
\end{cases}
\]
Hence
\[
P(u)|_E\sim_{\R}\begin{cases}
\cO_{\P^1}\bigl(\frac56u\bigr) & (0\le u\le\frac15),\\[2pt]
\cO_{\P^1}\bigl(\frac13u+\frac1{10}\bigr) & (\frac15\le u\le\frac65),
\end{cases}
\qquad
N(u)|_E=\begin{cases}
0 & (0\le u\le\frac15),\\[2pt]
\bigl(\frac12u-\frac1{10}\bigr)q & (\frac15\le u\le\frac65).
\end{cases}
\]
Let $\mathbf{O}$ be the Okounkov body of $\cO_S(1)$ associated to $q\lhd E$. Then
\begin{align*}
\mathbf{O}\cap\bigl\{(x,y)\in\R^2\bigm|x\le\tfrac65\bigr\}
={}&\bigl\{(x,y)\in\R^2\bigm|0\le x\le\tfrac15,\ 0\le y\le\tfrac56x\bigr\}\\
&\cup\bigl\{(x,y)\in\R^2\bigm|\tfrac15\le x\le\tfrac65,\ \tfrac12x-\tfrac1{10}\le y\le\tfrac56x\bigr\}.
\end{align*}
Since $\vol_{\R^2}(\mathbf{O})=\frac35$, Lemma~\ref{lem:convex} gives
\[
S(\cO_S(1);E)\le\frac{97}{90},\qquad S(\cO_S(1);E\triangleright q)\le\frac{157}{216}.
\]
Now let $q'\in E\setminus\{q\}$ be arbitrary and let $r_{q'}$ be the index of the quotient
singularity at~$q'$. Let $\mathbf{O}'$ be the Okounkov body of $\cO_S(1)$ associated to $q'\lhd E$. Then
\begin{align*}
\mathbf{O}'\cap\bigl\{(x,y)\in\R^2\bigm|x\le\tfrac65\bigr\}
={}&\bigl\{(x,y)\in\R^2\bigm|0\le x\le\tfrac15,\ 0\le y\le\tfrac56x\bigr\}\\
&\cup\bigl\{(x,y)\in\R^2\bigm|\tfrac15\le x\le\tfrac65,\ 0\le y\le\tfrac13x+\tfrac1{10}\bigr\}.
\end{align*}
Since $\vol_{\R^2}(\mathbf{O}')=\frac35$, Lemma~\ref{lem:convex} gives
\[
S(\cO_S(1);E)\le\frac{97}{90},\qquad S(\cO_S(1);E\triangleright q')\le\frac{31}{108}.
\]
Therefore by Proposition~\ref{prop:inductive} and Proposition~\ref{prop:flag},
\begin{align*}
\delta_{p_5}(\cO_S(1))&\ge\min\Bigl\{\frac1{S(\cO_S(1);E)},\ \frac1{S(\cO_S(1);E\triangleright q)},\
\inf_{q'\in E\setminus\{q\}}\frac1{r_{q'}S(\cO_S(1);E\triangleright q')}\Bigr\}\ge\frac{90}{97},\\
\delta_{p_5}(\cO_X(1))&\ge\min\Bigl\{4,\ \frac43\,\delta_{p_5}(\cO_S(1))\Bigr\}\ge\frac{120}{97}.
\end{align*}

\subsubsection{Smooth point}

Let $p\in X$ be a smooth point. First consider the case $p\notin(x_0=x_1=0)_X$. After a change of
variables we may assume $p=p_0$. For a general $S\in|\mathfrak{m}_p\cO_X(1)|$, the surface $S$ is
quasi-smooth at $p$. By assumption $\dim(x_1=x_2=x_3=x_4=0)_X=0$, so by Lemma~\ref{lem:seshadri} we have
$\varepsilon_p(\cO_S(1))\ge\frac13$, and by Proposition~\ref{prop:inductive} and
Corollary~\ref{cor:AZ}
\[
\delta_p(\cO_X(1))\ge\min\Bigl\{4,\ \frac43\,\delta_p(\cO_S(1))\Bigr\}
\ge\min\Bigl\{4,\ \frac{4\varepsilon_p(\cO_S(1))}{(\cO_S(1)^2)}\Bigr\}\ge\frac{10}9 .
\]
Next consider the case $p\in(x_0=x_1=x_2=0)_X$. Then, in the notation of the case $\dim(x_0=x_1=x_2=0)_X=1$ above,
we have $p\in\Gamma$.
For $0\le u\le1$, let $\pi^*\cO_S(1)-u\Gamma'=P(u)+N(u)$ be the Zariski decomposition, with $P(u)$ and
$N(u)$ the positive and negative parts. Then
\[
P(u)=\pi^*\cO_S(1)-u\Gamma'-\frac65uE,\qquad N(u)=\frac65uE,
\]
and $P(u)|_{\Gamma'}\sim_{\R}\cO_{\P^1}\bigl(\frac15+\frac45u\bigr)$. Hence the Okounkov body $\mathbf{O}$ of
$\pi^*\cO_S(1)$ associated to $p\lhd\Gamma'$ is
\[
\mathbf{O}=\Bigl\{(x,y)\in\R^2\ \Big|\ 0\le x\le1,\ 0\le y\le\frac15+\frac45x\Bigr\}
\]
and $\vol_{\R^2}(\mathbf{O})=\frac35$. Since $\mathbf{O}$ is a trapezoid, a direct computation of its barycenter gives
\[
S(\cO_S(1);\Gamma)=\frac{11}{18},\qquad S(\cO_S(1);\Gamma\triangleright p)=\frac{31}{90},
\]
and by Proposition~\ref{prop:inductive} and Proposition~\ref{prop:flag},
\begin{align*}
\delta_p(\cO_S(1))&\ge\min\Bigl\{\frac1{S(\cO_S(1);\Gamma)},\ \frac1{S(\cO_S(1);\Gamma\triangleright p)}\Bigr\}=\min\Bigl\{\frac{18}{11},\frac{90}{31}\Bigr\}=\frac{18}{11},\\
\delta_p(\cO_X(1))&\ge\min\Bigl\{4,\ \frac43\,\delta_p(\cO_S(1))\Bigr\}\ge\frac{24}{11}.
\end{align*}
Finally consider the case $p\in(x_0=x_1=0,\ x_2\ne0)_X$. After a change of variables we may assume
$p=p_2$, and the flopping curve $\Gamma$ through $p$ is $(x_0=x_1=x_3=x_4=0)_{\P}$. As for \No~6, let
$S:=(\gamma x_0x_2^2+\delta x_1x_2^2+\epsilon x_3x_2+x_4=0)_X$ with $\gamma,\delta,\epsilon\in\C$
general. Then $S$ is quasi-smooth at every point of $\Gamma$, and by \cite[Lemma~2.18(2)]{CO26} we have
\[
K_S\sim_{\Q}\cO_S(2),\qquad(\Gamma^2)_S=(K_S+\Gamma\cdot\Gamma)_S-(K_S\cdot\Gamma)_S=-2+\frac45-\frac25=-\frac85 .
\]
Since by assumption $\Gamma$ is the only curve in $(x_0=x_1=0)_S$, the divisor $\cO_S(1)-\Gamma$ is
nef by Lemma~\ref{lem:seshadri}(2). For $0\le u\le1$ we have $(\cO_S(1)-u\Gamma)|_\Gamma\sim_{\R}\frac15+\frac85u$, so the Okounkov
body $\mathbf{O}$ of $\cO_S(1)$ associated to $p\lhd\Gamma$ satisfies
\[
\mathbf{O}\cap\{(x,y)\in\R^2\mid x\le1\}
=\Bigl\{(x,y)\in\R^2\ \Big|\ 0\le x\le1,\ 0\le y\le\frac15+\frac85x\Bigr\}
\]
and $\vol_{\R^2}(\mathbf{O})=\frac95$. Thus Lemma~\ref{lem:convex} gives
\[
S(\cO_S(1);\Gamma)\le\frac{451}{486},\qquad S(\cO_S(1);\Gamma\triangleright p)\le\frac{2627}{2430},
\]
and by Proposition~\ref{prop:inductive} and Proposition~\ref{prop:flag},
\begin{align*}
\delta_p(\cO_S(1))&\ge\min\Bigl\{\frac1{S(\cO_S(1);\Gamma)},\ \frac1{S(\cO_S(1);\Gamma\triangleright p)}\Bigr\}\ge\frac{2430}{2627},\\
\delta_p(\cO_X(1))&\ge\min\Bigl\{4,\ \frac43\,\delta_p(\cO_S(1))\Bigr\}\ge\frac{3240}{2627}.
\end{align*}

\subsection{Family \No~15}

Let $X=X_{6,7}\subset\P(1,1,2,2,3,5)$ be a member of \No~15, and let $F_1,F_2$ be the defining
polynomials of $X$. After a change of variables they can be written as
\begin{align*}
F_1&=x_0x_5+G_1,\\
F_2&=x_2x_5+G_2,
\end{align*}
where $G_1,G_2\in\C[x_0,x_1,x_2,x_3,x_4]$ are quasi-homogeneous polynomials. The curve
$(x_0=x_2=0)_X$ is a union of flopping curves.

\subsubsection{Singular point of type $\frac15(1,-1,2)$}

Since $\dim(x_0=x_1=x_3=0)_X=0$, Bertini's theorem allows us to assume, after a change of
variables, that $\dim(x_0=x_2=x_3=0)_X=0$ and that $(x_0=x_3=0)_X$ is irreducible. Applying
Proposition~\ref{prop:distinguished} with $(a_0,a_1,a_2,a_3,a_4,a_5)=(1,2,2,1,3,5)$, we obtain
\begin{align*}
\delta_{p_5}(\cO_X(1))&\ge\min\Bigl\{4a_2,\ \frac{4a_0a_1(a_3+a_4)}{a_1d_1+a_0d_2},\ \frac{4a_0a_3a_4}{d_1},\
\frac{4a_1a_3a_4d_1}{a_4(d_1d_2+a_3a_4(a_1d_1-a_0d_2)n_{p_4})}\Bigr\}\\
&=\min\Bigl\{8,\ \frac{32}{19},\ 2,\ \frac87\Bigr\}=\frac87 .
\end{align*}
Here we used $n_{p_4}=0$, which holds since $X$ is quasi-smooth.

\subsubsection{Singular point of type $\frac12(1,-1,1)$}

Let $p\in X$ be a singular point of type $\frac12(1,-1,1)$. If $\dim\Bs(|\mathfrak{m}_p\cO_X(2)|)=0$,
then Proposition~\ref{prop:quotient} with $(a,n)=(1,2)$ gives $\delta_p(\cO_X(1))\ge\frac{10}7$.

Suppose $\dim\Bs(|\mathfrak{m}_p\cO_X(2)|)=1$. After a change of variables we may assume $p=p_3$ and
that $\Gamma:=(x_0=x_1=x_2=x_4=0)_{\P}\subset X$. Along $\Gamma$ we may assume
\[
J_X=\begin{pmatrix}x_5&0&x_3^2&0&0&0\\ \alpha x_3^3&\beta x_3^3&x_5&0&\gamma x_3^2&0\end{pmatrix},\qquad\alpha,\beta,\gamma\in\C .
\]
Let $S:=(\delta x_0x_3+\epsilon x_1x_3+\zeta x_4=0)_X$, where $(\delta,\epsilon,\zeta)=(\alpha,\beta+1,\gamma)$
if $\gamma\ne0$ and $(\delta,\epsilon,\zeta)=(0,0,1)$ if $\gamma=0$. Then $S$ is quasi-smooth at every
point of $\Gamma$, and by \cite[Lemma~2.18(2)]{CO26} we have
\[
K_S\sim_{\Q}\cO_S(2),\qquad(\Gamma^2)_S=(K_S+\Gamma\cdot\Gamma)_S-(K_S\cdot\Gamma)_S=-2+\frac12+\frac45-\frac15=-\frac9{10}.
\]
Since $\Gamma$ is the only curve in $(x_0=x_1=0)_S$, the divisor $\cO_S(1)-\Gamma$ is nef by Lemma~\ref{lem:seshadri}(2). For
$0\le u\le1$ we have $(\cO_S(1)-u\Gamma)|_\Gamma\sim_{\R}\frac1{10}+\frac9{10}u$, so the Okounkov body
$\mathbf{O}$ of $\cO_S(1)$ associated to $p\lhd\Gamma$ satisfies
\[
\mathbf{O}\cap\{(x,y)\in\R^2\mid x\le1\}
=\Bigl\{(x,y)\in\R^2\ \Big|\ 0\le x\le1,\ 0\le y\le\frac1{10}+\frac9{10}x\Bigr\}
\]
and $\vol_{\R^2}(\mathbf{O})=\frac{21}{20}$. Hence Lemma~\ref{lem:convex} gives
\[
S(\cO_S(1);\Gamma)\le\frac{61}{63},\qquad S(\cO_S(1);\Gamma\triangleright p)\le\frac{401}{630},
\]
and by Proposition~\ref{prop:inductive} and Proposition~\ref{prop:flag},
\begin{align*}
\delta_p(\cO_S(1))&\ge\min\Bigl\{\frac1{S(\cO_S(1);\Gamma)},\ \frac1{2S(\cO_S(1);\Gamma\triangleright p)}\Bigr\}\ge\frac{315}{401},\\
\delta_p(\cO_X(1))&\ge\min\Bigl\{4,\ \frac43\,\delta_p(\cO_S(1))\Bigr\}\ge\frac{420}{401}.
\end{align*}
In addition, if $q\in\Gamma$ is a smooth point of $X$, then in the same way we obtain
$\delta_q(\cO_X(1))\ge\frac{84}{61}$.

\subsubsection{Smooth point}

Let $p\in X$ be a smooth point. If $p\notin(x_0=x_1x_2=0)_X$, take a general member
$S\in|\mathfrak{m}_p\cO_X(2)|$; then $S$ is quasi-smooth at $p$. Since
$\dim\Bs(|\mathfrak{m}_p\cO_S(2)|)=0$, Lemma~\ref{lem:seshadri} gives $\varepsilon_p(\cO_S(1))\ge\frac12$, and by
Proposition~\ref{prop:inductive} and Corollary~\ref{cor:AZ}
\[
\delta_p(\cO_X(1))\ge\min\Bigl\{4,\ \frac43\,\delta_p(\cO_S(1))\Bigr\}
\ge\min\Bigl\{4,\ \frac{4\varepsilon_p(\cO_S(1))}{(\cO_S(1)^2)}\Bigr\}\ge\frac{10}7 .
\]
Suppose $p\in(x_0=x_1=0,\ x_2\ne0)_X$. One easily sees that after a change of variables we may assume
$p=[0:0:1:0:1:0]$. Since $X$ is quasi-smooth, $\partial_4F_1(p),\partial_5F_2(p)\ne0$, so a general
member $S\in|\cO_X(1)|$ is quasi-smooth at $p$.
Since $X$ is quasi-smooth, $\dim(x_0=x_1=x_3=0)_X=0$, so by Lemma~\ref{lem:seshadri} $\varepsilon_p(\cO_S(1))\ge\frac12$, and
by Proposition~\ref{prop:inductive} and Corollary~\ref{cor:AZ}
\[
\delta_p(\cO_X(1))\ge\min\Bigl\{4,\ \frac43\,\delta_p(\cO_S(1))\Bigr\}
\ge\min\Bigl\{4,\ \frac{4\varepsilon_p(\cO_S(1))}{(\cO_S(1)^2)}\Bigr\}\ge\frac{20}7 .
\]
If $p\in(x_0=x_2=0)_X$, then by the argument for the singular point of type $\frac12(1,-1,1)$ it
remains to treat the case $p\in(x_1\ne0)_X$. After a change of variables we may assume $p=p_1$ and
that $\Gamma:=(x_0=x_2=x_3=x_4=0)_{\P}\subseteq X$. As for \No~6, let
$S:=(\alpha x_0x_1^2+\beta x_2x_1+\gamma x_3x_1+x_4=0)_X$ with $\alpha,\beta,\gamma\in\C$ general.
Then $S$ is quasi-smooth at every point of $\Gamma$, and by \cite[Lemma~2.18(2)]{CO26} we have
\[
K_S\sim_{\Q}\cO_S(2),\qquad(\Gamma^2)_S=(K_S+\Gamma\cdot\Gamma)_S-(K_S\cdot\Gamma)_S=-2+\frac45-\frac25=-\frac85 .
\]
Since $\Gamma$ is the only curve in $(x_0=x_2=x_3=0)_S$, the divisor $\cO_S(1)-\frac12\Gamma$ is nef by Lemma~\ref{lem:seshadri}(2). For
$0\le u\le\frac12$ we have $(\cO_S(1)-u\Gamma)|_\Gamma\sim_{\R}\frac15+\frac85u$, so the Okounkov body
$\mathbf{O}$ of $\cO_S(1)$ associated to $p\lhd\Gamma$ satisfies
\[
\mathbf{O}\cap\bigl\{(x,y)\in\R^2\bigm|x\le\tfrac12\bigr\}
=\Bigl\{(x,y)\in\R^2\ \Big|\ 0\le x\le\frac12,\ 0\le y\le\frac15+\frac85x\Bigr\}
\]
and $\vol_{\R^2}(\mathbf{O})=\frac{21}{20}$. Therefore Lemma~\ref{lem:convex} gives
\[
S(\cO_S(1);\Gamma)\le\frac{101}{126},\qquad S(\cO_S(1);\Gamma\triangleright p)\le\frac{361}{315},
\]
and by Proposition~\ref{prop:inductive} and Proposition~\ref{prop:flag},
\begin{align*}
\delta_p(\cO_S(1))&\ge\min\Bigl\{\frac1{S(\cO_S(1);\Gamma)},\ \frac1{S(\cO_S(1);\Gamma\triangleright p)}\Bigr\}\ge\frac{315}{361},\\
\delta_p(\cO_X(1))&\ge\min\Bigl\{4,\ \frac43\,\delta_p(\cO_S(1))\Bigr\}\ge\frac{420}{361}.
\end{align*}

\subsection{Family \No~16}

Let $X=X_{6,7}\subset\P(1,1,2,3,3,4)$ be a member of \No~16, and let $F_1,F_2$ be the defining
equations of $X$.

\subsubsection{Singular point of type $\frac13(1,-1,1)$}

Let $p\in X$ be a singular point of type $\frac13(1,-1,1)$. If $p$ is a distinguished singular point,
then applying Proposition~\ref{prop:distinguished} with $(a_0,a_1,a_2,a_3,a_4,a_5)=(3,4,2,1,1,3)$ gives
$\delta_p(\cO_X(1))\ge2$.

Suppose that $p$ is not a distinguished singular point. Then after a change of variables we may assume
$p=p_3$ and $\Gamma:=(x_0=x_1=x_2=x_4=0)_{\P}\subset X$. After a further change of variables we may
assume
\begin{align*}
F_1|_{(x_0=x_1=0)}&=\alpha x_2^3+x_2x_5+x_3x_4,\\
F_2|_{(x_0=x_1=0)}&=x_4x_5+x_2^2(\beta x_3+\gamma x_4),\qquad\alpha,\beta,\gamma\in\C,
\end{align*}
and along $\Gamma$
\[
J_X=\begin{pmatrix}0&0&x_5&0&x_3&0\\ \delta x_3^2&\epsilon x_3^2&0&0&x_5&0\end{pmatrix},\qquad\delta,\epsilon\in\C .
\]
Hence, if $S\in|\cO_X(1)|$ is a general member,
then $S$ is quasi-smooth at every point of $\Gamma$. By \cite[Lemma~2.18(2)]{CO26} we have
\[
K_S\sim_{\Q}\cO_S,\qquad(\Gamma^2)_S=(K_S+\Gamma\cdot\Gamma)_S=-2+\frac23+\frac34=-\frac7{12}.
\]
Since $\Gamma$ is the only curve in $(x_0=x_1=x_2=0)_X$, the divisor $\cO_S(1)-\frac12\Gamma$ is nef by Lemma~\ref{lem:seshadri}(2).
For $0\le u\le\frac12$ we have $(\cO_S(1)-u\Gamma)|_\Gamma\sim_{\R}\frac1{12}+\frac7{12}u$, so the
Okounkov body $\mathbf{O}$ of $\cO_S(1)$ associated to $p\lhd\Gamma$ satisfies
\[
\mathbf{O}\cap\bigl\{(x,y)\in\R^2\bigm|x\le\tfrac12\bigr\}
=\Bigl\{(x,y)\in\R^2\ \Big|\ 0\le x\le\frac12,\ 0\le y\le\frac1{12}+\frac7{12}x\Bigr\}
\]
and $\vol_{\R^2}(\mathbf{O})=\frac7{24}$. Thus Lemma~\ref{lem:convex} gives
\[
S(\cO_S(1);\Gamma)\le\frac{116}{189},\qquad S(\cO_S(1);\Gamma\triangleright p)\le\frac{713}{2268},
\]
and by Proposition~\ref{prop:inductive} and Proposition~\ref{prop:flag},
\begin{align*}
\delta_p(\cO_S(1))&\ge\min\Bigl\{\frac1{S(\cO_S(1);\Gamma)},\ \frac1{3S(\cO_S(1);\Gamma\triangleright p)}\Bigr\}\ge\frac{2268}{2139},\\
\delta_p(\cO_X(1))&\ge\min\Bigl\{4,\ \frac43\,\delta_p(\cO_S(1))\Bigr\}\ge\frac{3024}{2139}.
\end{align*}
Moreover, if $q\in\Gamma$ is a smooth point of $X$, then in the same way we obtain $\delta_q(\cO_X(1))\ge\frac{63}{29}$.

\subsubsection{Smooth point}

Let $p\in(x_0=x_1=0)_X$ be a smooth point; we show $\delta_p(\cO_X(1))>1$. Excluding the cases treated in the discussion above,
after a change of variables we may assume $p=[0:0:1:1:0:0]$.
Since $X$ is quasi-smooth, $\partial_5F_1(p)\ne0$, so a general member $S\in|\cO_X(1)|$ is quasi-smooth at $p$.
Moreover $\{p\}=(x_0=x_1=x_4=x_5=x_2^3-x_3^2=0)$, so $\varepsilon_p(\cO_S(1))\ge\frac16$. Hence by
Proposition~\ref{prop:inductive} and Corollary~\ref{cor:AZ}
\[
\delta_p(\cO_X(1))\ge\min\Bigl\{4,\ \frac43\,\delta_p(\cO_S(1))\Bigr\}
\ge\min\Bigl\{4,\ \frac{4\varepsilon_p(\cO_S(1))}{(\cO_S(1)^2)}\Bigr\}\ge\frac87 .
\]

\subsection{Family \No~18}

Let $X=X_{6,8}\subseteq\P(1,1,2,3,3,5)$ be a member of \No~18, and let $F_1,F_2$ be the defining
polynomials of $X$. After a change of variables they can be written as
\begin{align*}
F_1&=x_0x_5+G_1,\\
F_2&=x_3x_5+G_2,
\end{align*}
where $G_1,G_2\in\C[x_0,x_1,x_2,x_3,x_4]$ are quasi-homogeneous polynomials. The curve
$(x_0=x_3=0)_X$ is a union of flopping curves.

\subsubsection{Singular point of type $\frac15(1,-1,2)$}

If $\dim(x_0=x_1=x_3=0)_X=0$, then applying Proposition~\ref{prop:distinguished} with
$(a_0,a_1,a_2,a_3,a_4,a_5)=(1,3,1,2,3,5)$ gives $\delta_{p_5}(\cO_X(1))\ge\frac43$.

If the coefficient of $x_2^3$ in $F_1$ is nonzero, then $\dim(x_0=x_1=x_4=0)_X=0$, so by Bertini's theorem we may
assume, after a change of variables, that $\dim(x_0=x_3=x_4=0)_X=0$ and that $(x_0=x_4=0)_X$ is
irreducible. Applying Proposition~\ref{prop:distinguished} with $(a_0,a_1,a_2,a_3,a_4,a_5)=(1,3,3,1,2,5)$ gives
\begin{align*}
\delta_{p_5}(\cO_X(1))&\ge\min\Bigl\{4a_2,\ \frac{4a_0a_1(a_3+a_4)}{a_1d_1+a_0d_2},\ \frac{4a_0a_3a_4}{d_1},\
\frac{4a_1a_3a_4d_1}{a_4(d_1d_2+a_3a_4(a_1d_1-a_0d_2)n_{p_4})}\Bigr\}\\
&=\min\Bigl\{12,\ \frac{18}{13},\ \frac43,\ \frac32\Bigr\}=\frac43 .
\end{align*}
Here we used $n_{p_4}=0$, which holds by assumption.

Suppose $\dim(x_0=x_1=x_3=0)_X=1$ and the coefficient of $x_2^3$ in $F_1$ is zero. After a change of variables we may
assume $F_1|_{(x_0=x_1=0)}=x_3x_4$. Then
\begin{align*}
F_2|_{(x_0=x_1=x_3=0)}&=x_2^4+\alpha x_2x_4^2+\beta x_4x_5,\\
F_2|_{(x_0=x_1=x_4=0)}&=x_2^4+x_3x_5+\gamma x_2x_3^2,\qquad\alpha,\beta,\gamma\in\C .
\end{align*}
If $\beta\ne0$, then $(x_0=x_1=0)_X=\Gamma_1+\Gamma_2$ with
\begin{align*}
\Gamma_1&=(x_0=x_1=x_3=x_2^4+\alpha x_2x_4^2+\beta x_4x_5=0)_{\P},\\
\Gamma_2&=(x_0=x_1=x_4=x_2^4+x_3x_5+\gamma x_2x_3^2=0)_{\P},
\end{align*}
and $\Gamma_1,\Gamma_2$ are irreducible and reduced curves. Applying
Proposition~\ref{prop:quotient} with $(a,n)=(1,1)$ gives
\begin{align*}
\delta_p(\cO_X(1))&\ge\min\Bigl\{4,\ \frac32,\ \frac{15}2\frac{(\cO_X(1)\cdot\Gamma_1)_X}{\orbmult_{p_5}\Gamma_1},\
\frac{15}2\frac{(\cO_X(1)\cdot\Gamma_2)_X}{\orbmult_{p_5}\Gamma_2}\Bigr\}\\
&=\min\Bigl\{4,\ \frac32,\ 2\Bigr\}=\frac32 .
\end{align*}
If $\beta=0$, then $\alpha\ne0$, so we may assume $\alpha=1$. Put
\[
\Gamma:=(x_0=x_1=x_2=x_3=0)_{\P},\qquad\Delta:=(x_0=x_1=x_3=x_2^3+x_4^2=0)_{\P},
\]
so that $\Gamma\subset X$. Along $\Gamma$ we have
\[
J_X=\begin{pmatrix}x_5&0&0&x_4&0&0\\0&0&x_4^2&x_5&0&0\end{pmatrix},
\]
so $S:=(x_1=0)_X$ is quasi-smooth at every point of $\Gamma$. Any two of $\Gamma,\Delta,\Gamma_2$ meet only at
$p_5$, and computing the local intersection numbers at $p_5$ we obtain
\[
(\Gamma\cdot\Delta)_S=\frac25,\qquad(\Gamma\cdot\Gamma_2)_S=\frac15,\qquad(\Delta\cdot\Gamma_2)_S=\frac35 .
\]
Since $\cO_S(1)\sim\Gamma+\Delta+\Gamma_2$ and $(\cO_S(1)\cdot\Gamma)_S=\frac1{15}$,
$(\cO_S(1)\cdot\Delta)_S=\frac15$, $(\cO_S(1)\cdot\Gamma_2)_S=\frac4{15}$, we get
\[
(\Gamma^2)_S=-\frac8{15},\qquad(\Delta^2)_S=-\frac45,\qquad(\Gamma_2^2)_S=-\frac8{15}.
\]
For $0\le u\le1$, let $\cO_S(1)-u\Gamma=P(u)+N(u)$ be the Zariski decomposition, with $P(u)$ and $N(u)$ the
positive and negative parts. One easily checks that
\begin{align*}
P(u)&=\begin{cases}
\cO_S(1)-u\Gamma & (0\le u\le\frac12),\\[2pt]
\cO_S(1)-u\Gamma+\bigl(\frac14-\frac12u\bigr)\Delta & (\frac12\le u\le\frac56),\\[2pt]
\cO_S(1)-u\Gamma+(4-5u)\Delta+(5-6u)\Gamma_2 & (\frac56\le u\le1),
\end{cases}\\
N(u)&=\begin{cases}
0 & (0\le u\le\frac12),\\[2pt]
\bigl(\frac12u-\frac14\bigr)\Delta & (\frac12\le u\le\frac56),\\[2pt]
(5u-4)\Delta+(6u-5)\Gamma_2 & (\frac56\le u\le1).
\end{cases}
\end{align*}
Indeed, $P(u)$ is $\R$-linearly equivalent to a linear combination of $\Gamma,\Delta,\Gamma_2$ with nonnegative real
coefficients and $(P(u)\cdot\Gamma)_S,(P(u)\cdot\Delta)_S,(P(u)\cdot\Gamma_2)_S\ge0$, so it is nef; the other
conditions are easily verified. Moreover
\begin{align*}
P(u)|_\Gamma&\sim_{\R}\begin{cases}
\cO_{\P^1}\bigl(\frac1{15}+\frac8{15}u\bigr) & (0\le u\le\frac12),\\[2pt]
\cO_{\P^1}\bigl(\frac16+\frac13u\bigr) & (\frac12\le u\le\frac56),\\[2pt]
\cO_{\P^1}\bigl(\frac83-\frac83u\bigr) & (\frac56\le u\le1),
\end{cases}\\
N(u)|_\Gamma&\sim_{\R}\begin{cases}
0 & (0\le u\le\frac12),\\[2pt]
\bigl(\frac u5-\frac1{10}\bigr)p_5 & (\frac12\le u\le\frac56),\\[2pt]
\bigl(\frac{16}5u-\frac{13}5\bigr)p_5 & (\frac56\le u\le1).
\end{cases}
\end{align*}
Therefore the Okounkov body $\mathbf{O}$ of $\cO_S(1)$ associated to $p_5\lhd\Gamma$ is
\begin{align*}
\mathbf{O}={}&\Bigl\{(x,y)\in\R^2\Bigm|0\le x\le\tfrac12,\ 0\le y\le\tfrac1{15}+\tfrac8{15}x\Bigr\}\\
&\cup\Bigl\{(x,y)\in\R^2\Bigm|\tfrac12\le x\le\tfrac56,\ -\tfrac1{10}+\tfrac15x\le y\le\tfrac1{15}+\tfrac8{15}x\Bigr\}\\
&\cup\Bigl\{(x,y)\in\R^2\Bigm|\tfrac56\le x\le1,\ -\tfrac{13}5+\tfrac{16}5x\le y\le\tfrac1{15}+\tfrac8{15}x\Bigr\}.
\end{align*}
Computing its barycenter we obtain
\[
S(\cO_S(1);\Gamma)=\frac{163}{288},\qquad S(\cO_S(1);\Gamma\triangleright p_5)=\frac{151}{720},
\]
and by Proposition~\ref{prop:inductive} and Proposition~\ref{prop:flag},
\begin{align*}
\delta_p(\cO_S(1))&\ge\min\Bigl\{\frac1{S(\cO_S(1);\Gamma)},\ \frac1{5S(\cO_S(1);\Gamma\triangleright p_5)}\Bigr\}\ge\frac{720}{755},\\
\delta_p(\cO_X(1))&\ge\min\Bigl\{4,\ \frac43\,\delta_p(\cO_S(1))\Bigr\}\ge\frac{960}{755}.
\end{align*}

\subsubsection{Singular point of type $\frac13(1,-1,1)$}

Let $p\in X$ be a singular point of type $\frac13(1,-1,1)$. If $p$ is a distinguished singular point, then applying
Proposition~\ref{prop:distinguished} with $(a_0,a_1,a_2,a_3,a_4,a_5)=(3,5,1,1,2,3)$ gives $\delta_p(\cO_X(1))\ge2$.
Otherwise we may assume $p=p_3$ and that $\Gamma:=(x_0=x_1=x_2=x_4=0)_{\P}$ is contained in $X$. Then
$S:=(x_1=0)_X$ is quasi-smooth at every point of $\Gamma$. Let $\mathbf{O}$ be the Okounkov body of $\cO_S(1)$
associated to $p\lhd\Gamma$. Then
\[
\mathbf{O}\cap\bigl\{(x,y)\in\R^2\bigm|x\le\tfrac12\bigr\}
=\Bigl\{(x,y)\in\R^2\ \Big|\ 0\le x\le\frac12,\ 0\le y\le\frac1{15}+\frac8{15}x\Bigr\}
\]
and $\vol_{\R^2}(\mathbf{O})=\frac4{15}$. Hence Lemma~\ref{lem:convex} gives
\[
S(\cO_S(1);\Gamma)\le\frac{61}{96},\qquad S(\cO_S(1);\Gamma\triangleright p)\le\frac{211}{720},
\]
and by Proposition~\ref{prop:inductive} and Proposition~\ref{prop:flag},
\begin{align*}
\delta_p(\cO_S(1))&\ge\min\Bigl\{\frac1{S(\cO_S(1);\Gamma)},\ \frac1{3S(\cO_S(1);\Gamma\triangleright p)}\Bigr\}\ge\frac{720}{633},\\
\delta_p(\cO_X(1))&\ge\min\Bigl\{4,\ \frac43\,\delta_p(\cO_S(1))\Bigr\}\ge\frac{960}{633}.
\end{align*}
Also, if $q\in\Gamma$ is a smooth point of $X$, then in the same way we obtain $\delta_q(\cO_X(1))\ge\frac{128}{61}$.

\subsubsection{Smooth point}

Now let $p\in(x_0=x_1=0)_X$ be a smooth point of $X$. After a change of variables $p$ is either $[0:0:1:1:0:0]$ or
$[0:0:0:1:0:1]$. In the latter case $p\in\Gamma$ and $\delta_p(\cO_X(1))\ge\frac{128}{61}$ was shown above, so we may assume
$p=[0:0:1:1:0:0]$. There is $S\in|\mathfrak{m}_p\cO_X(1)|$ that is quasi-smooth at $p$, and
$\dim(x_0=x_1=x_4=x_5=0)_X=0$. Thus Proposition~\ref{prop:quotient} with $(a,n)=(1,5)$ and $r=1$ gives
\[
\delta_p(\cO_X(1))\ge\min\Bigl\{4,\ \frac{4\cdot90}{48\cdot5}\Bigr\}=\frac32 .
\]

\subsection{Family \No~21}

Let $X=X_{6,9}\subseteq\P(1,1,2,3,4,5)$ be a member of \No~21, and let $F_1,F_2$ be the defining polynomials
of $X$. After a change of variables they can be written as
\begin{align*}
F_1&=x_0x_5+G_1,\\
F_2&=x_4x_5+G_2,
\end{align*}
where $G_1,G_2\in\C[x_0,x_1,x_2,x_3,x_4]$ are quasi-homogeneous polynomials. The curve
$(x_0=x_4=0)_X$ is a union of flopping curves.

\subsubsection{Singular point of type $\frac15(1,-1,2)$}

If the coefficient of $x_3^2$ in $F_1$ is nonzero, then $\dim(x_0=x_1=x_2=0)_X=0$, so by Bertini's theorem we may
assume, after a change of variables, that $\dim(x_0=x_2=x_4=0)_X=0$ and that $(x_0=x_2=0)_X$ is irreducible.
Applying Proposition~\ref{prop:distinguished} with $(a_0,a_1,a_2,a_3,a_4,a_5)=(1,4,2,1,3,5)$ gives
\begin{align*}
\delta_{p_5}(\cO_X(1))&\ge\min\Bigl\{4a_2,\ \frac{4a_0a_1(a_3+a_4)}{a_1d_1+a_0d_2},\ \frac{4a_0a_3a_4}{d_1},\
\frac{4a_1a_3a_4d_1}{a_4(d_1d_2+a_3a_4(a_1d_1-a_0d_2)n_{p_4})}\Bigr\}\\
&=\min\Bigl\{8,\ \frac{64}{33},\ 2,\ \frac{16}9\Bigr\}=\frac{16}9 .
\end{align*}
Here we used $n_{p_4}=0$.

Suppose the coefficient of $x_3^2$ in $F_1$ is zero. Put $\Gamma:=(x_0=x_1=x_2=0)_X$; then
$\Gamma\cong(x_3^3+x_4x_5=0)\subset\P(3,4,5)_{x_3,x_4,x_5}$. After a change of variables, along $\Gamma$ we have
\[
J_X=\begin{pmatrix}x_5&0&x_4&0&0&0\\ H_1&H_2&H_3&3x_3^2&x_5&x_4\end{pmatrix},\qquad H_1,H_2,H_3\in\C[x_3,x_4,x_5].
\]
Hence $S:=(x_1=0)_X$ is quasi-smooth at every point of $\Gamma$. One easily checks that
\[
K_S\sim_{\Q}\cO_S,\qquad(\Gamma^2)_S=(K_S+\Gamma\cdot\Gamma)_S=-2+\frac34+\frac45=-\frac9{20}.
\]
The divisor $\cO_S(1)-\frac12\Gamma$ is nef. For $0\le u\le\frac12$ we have
$(\cO_S(1)-u\Gamma)|_\Gamma\sim_{\R}\frac3{20}+\frac9{20}u$, so the Okounkov body $\mathbf{O}$ of $\cO_S(1)$
associated to $p_5\lhd\Gamma$ satisfies
\[
\mathbf{O}\cap\bigl\{(x,y)\in\R^2\bigm|x\le\tfrac12\bigr\}
=\Bigl\{(x,y)\in\R^2\ \Big|\ 0\le x\le\frac12,\ 0\le y\le\frac3{20}+\frac9{20}x\Bigr\}
\]
and $\vol_{\R^2}(\mathbf{O})=\frac9{40}$. Therefore Lemma~\ref{lem:convex} gives
\[
S(\cO_S(1);\Gamma)\le\frac49,\qquad S(\cO_S(1);\Gamma\triangleright p_5)\le\frac{13}{60},
\]
and by Proposition~\ref{prop:inductive} and Proposition~\ref{prop:flag},
\begin{align*}
\delta_{p_5}(\cO_S(1))&\ge\min\Bigl\{\frac1{S(\cO_S(1);\Gamma)},\ \frac1{5S(\cO_S(1);\Gamma\triangleright p_5)}\Bigr\}\ge\frac{12}{13},\\
\delta_{p_5}(\cO_X(1))&\ge\min\Bigl\{4,\ \frac43\,\delta_{p_5}(\cO_S(1))\Bigr\}\ge\frac{16}{13}.
\end{align*}
Similarly, if $q\in\Gamma$ is a smooth point of $X$, then $\delta_q(\cO_X(1))\ge3$.

\subsubsection{Singular point of type $\frac12(1,-1,1)$}

After a change of variables we may assume $p=p_2$, and we take $S\in|\cO_X(1)|$ quasi-smooth at $p_2$.
If $\dim(x_0=x_1=x_3=0)_X=0$, then Proposition~\ref{prop:quotient} with $(a,n)=(1,3)$ gives
$\delta_p(\cO_X(1))\ge\frac{40}{27}$.

Suppose $\dim(x_0=x_1=x_3=0)_X=1$, and put $\Gamma:=(x_0=x_1=x_3=x_4=0)_{\P}\subseteq X$. After a change of
variables, along $\Gamma$ we have
\[
J_X=\begin{pmatrix}x_5&0&0&0&x_2&0\\ \alpha x_2^4&\beta x_2^4&0&\gamma x_2^3&x_5&0\end{pmatrix},\qquad\alpha,\beta,\gamma\in\C .
\]
Hence a general member $S\in|\mathfrak{m}_{p_2}\cO_X(3)|$ is quasi-smooth at every point of $\Gamma$. One easily
checks that
\[
K_S\sim_{\Q}\cO_S(2),\qquad(\Gamma^2)_S=(K_S+\Gamma\cdot\Gamma)_S-(K_S\cdot\Gamma)_S=-2+\frac12+\frac45-\frac15=-\frac9{10}.
\]
The divisor $\cO_S(1)-\Gamma$ is nef. For $0\le u\le1$ we have $(\cO_S(1)-u\Gamma)|_\Gamma\sim_{\R}\frac1{10}+\frac9{10}u$,
so the Okounkov body $\mathbf{O}$ of $\cO_S(1)$ associated to $p_2\lhd\Gamma$ satisfies
\[
\mathbf{O}\cap\{(x,y)\in\R^2\mid x\le1\}
=\Bigl\{(x,y)\in\R^2\ \Big|\ 0\le x\le1,\ 0\le y\le\frac1{10}+\frac9{10}x\Bigr\}
\]
and $\vol_{\R^2}(\mathbf{O})=\frac{27}{40}$. Thus Lemma~\ref{lem:convex} gives
\[
S(\cO_S(1);\Gamma)\le\frac{233}{324},\qquad S(\cO_S(1);\Gamma\triangleright p_2)\le\frac{1333}{3240},
\]
and by Proposition~\ref{prop:inductive} and Proposition~\ref{prop:flag},
\begin{align*}
\delta_p(\cO_S(1))&\ge\min\Bigl\{\frac1{S(\cO_S(1);\Gamma)},\ \frac1{2S(\cO_S(1);\Gamma\triangleright p)}\Bigr\}\ge\frac{1620}{1333},\\
\delta_p(\cO_X(1))&\ge\min\Bigl\{4,\ \frac43\,\delta_p(\cO_S(1))\Bigr\}\ge\frac{2160}{1333}.
\end{align*}
Similarly, if $q\in\Gamma$ is a smooth point of $X$, then $\delta_q(\cO_X(1))\ge\frac{432}{233}$.

\subsubsection{Smooth point}

By Lemma~\ref{lem:ishii} and Bertini's theorem there is a finite set $F\subset X$ such that for every $p\in X\setminus F$ there
exists $S\in|\mathfrak{m}_p\cO_X(1)|$ that is quasi-smooth at $p$.
If $p\notin(x_0=x_1=0)_X\cup F$, take such an $S$. By Lemma~\ref{lem:seshadri} $\varepsilon_p(\cO_S(1))\ge\frac15$, so by
Proposition~\ref{prop:inductive} and Corollary~\ref{cor:AZ}
\[
\delta_p(\cO_X(1))\ge\min\Bigl\{4,\ \frac43\,\delta_p(\cO_S(1))\Bigr\}
\ge\min\Bigl\{4,\ \frac{4\varepsilon_p(\cO_S(1))}{(\cO_S(1)^2)}\Bigr\}\ge\frac{16}9 .
\]
If $p\in(x_0=x_1=0)\cap X\setminus F$, then, excluding the cases treated in the subsections on singular points, we may
assume after a change of variables that $p=[0:0:1:1:0:0]$, and we take $S$ as above. Then
$\dim(x_0=x_1=x_4=x_5=0)_X=0$, so $\varepsilon_p(\cO_S(1))\ge\frac15$ and as above $\delta_p(\cO_X(1))\ge\frac{16}9$.
The rest follows by applying Lemma~\ref{lem:AZ22} and Lemma~\ref{lem:AX-SX}, which shows that $X$ is K-stable.

\subsection{Family \No~22}

Let $X=X_{7,8}\subset\P(1,1,2,3,4,5)$ be a member of \No~22.

\subsubsection{Singular point of type $\frac15(1,-1,1)$}

Applying Proposition~\ref{prop:distinguished} with $(a_0,a_1,a_2,a_3,a_4,a_5)=(2,3,1,1,4,5)$ gives
$\delta_{p_5}(\cO_X(1))\ge\frac87$.

\subsubsection{Smooth point}

By Lemma~\ref{lem:ishii} and Bertini's theorem there is a finite set $F\subset X$ such that for every $p\in X\setminus F$ there
exists $S\in|\mathfrak{m}_p\cO_X(1)|$ that is quasi-smooth at $p$.
If $p\notin(x_0=x_1=0)_X\cup F$, take such an $S$. By Lemma~\ref{lem:seshadri} $\varepsilon_p(\cO_S(1))\ge\frac15$, so by
Proposition~\ref{prop:inductive} and Corollary~\ref{cor:AZ}
\[
\delta_p(\cO_X(1))\ge\min\Bigl\{4,\ \frac43\,\delta_p(\cO_S(1))\Bigr\}
\ge\min\Bigl\{4,\ \frac{4\varepsilon_p(\cO_S(1))}{(\cO_S(1)^2)}\Bigr\}\ge\frac{12}7 .
\]
If $p\in(x_0=x_1=0)\cap X\setminus F$, then after a change of variables we may assume that $p=[0:0:1:1:0:0]$ or
$p=[0:0:0:1:1:1]$, and we take $S$ as above. If $p=[0:0:1:1:0:0]$, then
$\dim(x_0=x_1=x_4=x_5=x_2^3-x_3^2=0)_X=0$, so $\varepsilon_p(\cO_S(1))\ge\frac15$ and as above $\delta_p(\cO_X(1))\ge\frac{12}7$. If $p=[0:0:0:1:1:1]$, then
$(x_0=x_1=x_2=0)_X=(x_0=x_1=x_2=x_4^2-x_3x_5=0)_{\P}$, so $\varepsilon_p(\cO_S(1))\ge\frac2{15}$, and as above
$\delta_p(\cO_X(1))\ge\frac87$. The rest follows by applying Lemma~\ref{lem:AZ22} and Lemma~\ref{lem:AX-SX}, which
shows that $X$ is K-stable.

\subsection{Family \No~26}

Let $X=X_{8,9}\subset\P(1,1,3,4,4,5)$ be a member of \No~26, and let $F_1,F_2$ be the defining polynomials of $X$.
After a change of variables they can be written as
\begin{align*}
F_1&=x_2x_5+G_1,\\
F_2&=x_3x_5+G_2,
\end{align*}
where $G_1,G_2\in\C[x_0,x_1,x_2,x_3,x_4]$ are quasi-homogeneous polynomials.

\subsubsection{Singular point of type $\frac14(1,-1,1)$}

Let $p\in X$ be a singular point of type $\frac14(1,-1,1)$. If $p$ is a distinguished singular point, then
applying Proposition~\ref{prop:distinguished} with $(a_0,a_1,a_2,a_3,a_4,a_5)=(4,5,3,1,1,4)$ gives
$\delta_p(\cO_X(1))\ge2$. Otherwise, after a change of variables we may assume $p=p_4$ and that
$\Gamma:=(x_0=x_1=x_2=x_3=0)_{\P}\subset X$. Moreover we may assume that along $\Gamma$
\[
J_X=\begin{pmatrix}0&0&x_5&x_4&0&0\\ x_4^2&0&0&x_5&0&0\end{pmatrix}.
\]
Hence $S:=(x_1=0)_X$ is quasi-smooth at every point of $\Gamma$. One easily checks that
\[
K_S\sim_{\Q}\cO_S,\qquad(\Gamma^2)_S=(K_S+\Gamma\cdot\Gamma)_S=-2+\frac34+\frac45=-\frac9{20}.
\]
The divisor $\cO_S(1)-\frac13\Gamma$ is nef. For $0\le u\le\frac13$ we have
$(\cO_S(1)-u\Gamma)|_\Gamma\sim_{\R}\frac1{20}+\frac9{20}u$, so the Okounkov body $\mathbf{O}$ of $\cO_S(1)$
associated to $p\lhd\Gamma$ satisfies
\[
\mathbf{O}\cap\bigl\{(x,y)\in\R^2\bigm|x\le\tfrac13\bigr\}
=\Bigl\{(x,y)\in\R^2\ \Big|\ 0\le x\le\frac13,\ 0\le y\le\frac1{20}+\frac9{20}x\Bigr\}
\]
and $\vol_{\R^2}(\mathbf{O})=\frac9{60}$. Therefore Lemma~\ref{lem:convex} gives
\[
S(\cO_S(1);\Gamma)\le\frac{361}{648},\qquad S(\cO_S(1);\Gamma\triangleright p)\le\frac{1007}{4320},
\]
and by Proposition~\ref{prop:inductive} and Proposition~\ref{prop:flag},
\begin{align*}
\delta_p(\cO_S(1))&\ge\min\Bigl\{\frac1{S(\cO_S(1);\Gamma)},\ \frac1{4S(\cO_S(1);\Gamma\triangleright p)}\Bigr\}\ge\frac{1080}{1007},\\
\delta_p(\cO_X(1))&\ge\min\Bigl\{4,\ \frac43\,\delta_p(\cO_S(1))\Bigr\}\ge\frac{1440}{1007}.
\end{align*}
Similarly, if $q\in\Gamma$ is a smooth point of $X$, then $\delta_q(\cO_X(1))\ge\frac{864}{361}$.

\subsubsection{Smooth point}

Let $p\in X$ be a smooth point. It suffices to treat the case $p\in(x_0=x_1=0)_X$. By the argument for singular
points we may assume, after a change of variables, that $p=[0:0:1:1:0:1]$.
Then a general $S\in|\mathfrak{m}_p\cO_X(4)|$ is quasi-smooth at $p$. Since $\dim(x_0=x_1=0)_S=0$, Lemma~\ref{lem:seshadri}
gives $\varepsilon_p(\cO_S(1))\ge1$, and by Proposition~\ref{prop:inductive} and Corollary~\ref{cor:AZ}
\[
\delta_p(\cO_X(1))\ge\min\Bigl\{4,\ \frac43\,\delta_p(\cO_S(1))\Bigr\}
\ge\min\Bigl\{4,\ \frac{4\varepsilon_p(\cO_S(1))}{(\cO_S(1)^2)}\Bigr\}\ge\frac{10}3 .
\]

\subsection{Family \No~27}

Let $X=X_{8,9}\subset\P(1,2,3,3,4,5)$ be a member of \No~27, and let $F_1,F_2$ be the defining polynomials of $X$.
After a change of variables they can be written as
\begin{align*}
F_1&=x_2x_5+G_1,\\
F_2&=x_4x_5+G_2,
\end{align*}
where $G_1,G_2\in\C[x_0,x_1,x_2,x_3,x_4]$ are quasi-homogeneous polynomials.

\subsubsection{Singular point of type $\frac12(1,-1,1)$}

Let $p\in X$ be a singular point of type $\frac12(1,-1,1)$. After a change of variables we may assume $p=p_1$.
If $\dim(x_0=x_2=x_3=0)_X=0$, take a general $S\in|\mathfrak{m}_p\cO_X(3)|$; it is quasi-smooth at $p$, and
Proposition~\ref{prop:quotient} with $(a,n)=(3,3)$ gives $\delta_p(\cO_X(1))\ge\frac{10}9$.
If $(x_0=0)_X$ is quasi-smooth at $p_1$, then Proposition~\ref{prop:quotient} with $(a,n)=(1,5)$ gives
$\delta_p(\cO_X(1))\ge2$.

Suppose $\dim(x_0=x_2=x_3=0)_X=1$ and $(x_0=0)_X$ is not quasi-smooth at $p_1$. Put
$\Gamma:=(x_0=x_2=x_3=x_4=0)_{\P}$; then $\Gamma\subset X$, and after a change of variables, along $\Gamma$
\[
J_X=\begin{pmatrix}0&0&x_5&0&x_1^2&0\\ x_1^4&0&\gamma x_1^3&0&x_5&0\end{pmatrix},\qquad\gamma\in\C .
\]
Hence $S:=(x_3=0)_X$ is quasi-smooth at every point of $\Gamma$. One easily checks that
\[
K_S\sim_{\Q}\cO_S(2),\qquad(\Gamma^2)_S=(K_S+\Gamma\cdot\Gamma)_S-(K_S\cdot\Gamma)_S=-2+\frac12+\frac45-\frac15=-\frac9{10}.
\]
The divisor $\cO_S(1)-\frac13\Gamma$ is nef. For $0\le u\le\frac13$ we have
$(\cO_S(1)-u\Gamma)|_\Gamma\sim_{\R}\frac1{10}+\frac9{10}u$, so the Okounkov body $\mathbf{O}$ of $\cO_S(1)$
associated to $p\lhd\Gamma$ satisfies
\[
\mathbf{O}\cap\bigl\{(x,y)\in\R^2\bigm|x\le\tfrac13\bigr\}
=\Bigl\{(x,y)\in\R^2\ \Big|\ 0\le x\le\frac13,\ 0\le y\le\frac1{10}+\frac9{10}x\Bigr\}
\]
and $\vol_{\R^2}(\mathbf{O})=\frac3{10}$. Thus Lemma~\ref{lem:convex} gives
\[
S(\cO_S(1);\Gamma)\le\frac{361}{648},\qquad S(\cO_S(1);\Gamma\triangleright p)\le\frac{1007}{2160},
\]
and by Proposition~\ref{prop:inductive} and Proposition~\ref{prop:flag} (the coefficient of $p$ in the
different on $\Gamma$ is $\frac12$),
\begin{align*}
\delta_p(\cO_S(1))&\ge\min\Bigl\{\frac1{S(\cO_S(1);\Gamma)},\ \frac1{2S(\cO_S(1);\Gamma\triangleright p)}\Bigr\}\ge\frac{1080}{1007},\\
\delta_p(\cO_X(1))&\ge\min\Bigl\{4,\ \frac43\,\delta_p(\cO_S(1))\Bigr\}\ge\frac{1440}{1007}.
\end{align*}

\subsection{Family \No~28}

Let $X=X_{8,10}\subset\P(1,1,2,3,5,7)$ be a member of \No~28, and let $F_1,F_2$ be the defining polynomials of $X$.
After a change of variables they can be written as
\begin{align*}
F_1&=x_0x_5+G_1,\\
F_2&=x_3x_5+G_2,
\end{align*}
where $G_1,G_2\in\C[x_0,x_1,x_2,x_3,x_4]$ are quasi-homogeneous polynomials.

\subsubsection{Singular point of type $\frac17(1,-1,3)$}

Let $p=p_5\in X$ be the singular point of type $\frac17(1,-1,3)$. We may assume that
\begin{align*}
F_1|_{(x_0=x_1=0)}&=\alpha x_2^4+\beta x_2x_3^2+\gamma x_3x_4,\\
F_2|_{(x_0=x_1=0)}&=\delta x_2^5+\epsilon x_2^2x_3^2+\zeta x_2x_3x_4+x_4^2+x_3x_5,
\end{align*}
where $\alpha,\beta,\gamma,\delta,\epsilon,\zeta\in\C$.

\begin{enumerate}[label=(\roman*)]
\item Suppose $\alpha\ne0$. After a change of variables we may assume that $(x_0=x_4=0)_X$ is irreducible
and that $\dim(x_0=x_3=x_4=0)_X=0$. Applying Proposition~\ref{prop:distinguished} with
$(a_0,a_1,a_2,a_3,a_4,a_5)=(1,3,5,1,2,7)$, we obtain
\begin{align*}
\delta_{p_5}(\cO_X(1))&\ge\min\Bigl\{4a_2,\ \frac{4a_0a_1(a_3+a_4)}{a_1d_1+a_0d_2},\ \frac{4a_0a_3a_4}{d_1},\
\frac{4a_1a_3a_4d_1}{a_4\bigl(d_1d_2+a_3a_4(a_1d_1-a_0d_2)n_{p_4}\bigr)}\Bigr\}\\
&\ge\min\Bigl\{20,\ \frac{18}{17},\ 1,\ \frac65\Bigr\}\\
&=1 .
\end{align*}
Here we used $n_{p_4}=0$, which holds by assumption.

Assume that $\delta_{p_5}(\cO_X(1))=1$. By the proof of that proposition, for $S:=(x_4=0)_X$ we have
$\delta_{p_5}(\cO_X(1))=\frac43\delta_{p_5}(\cO_S(1))$. By \cite[Theorem~3.2]{AZ22}, if $v$ is a
minimizer of $\delta_{p_5}(\cO_X(1))$, then $\dim C_X(v)=1$. On the other hand, by the argument
in the subsection on smooth points below, $\delta_\Gamma(\cO_X(1))>1$ for every curve $\Gamma$ on $X$, so that
$1=\delta_{C_X(v)}(\cO_X(1))>1$, a contradiction. Hence $\delta_{p_5}(\cO_X(1))>1$.

\item Suppose $\alpha=0$. After a change of variables, for $S:=(x_1=0)_X$ we have
$(x_0=0)_S=\Gamma+m\Delta$, where
\[
m=\begin{cases}1&\text{if }\gamma\ne0,\\ 2&\text{if }\gamma=0,\end{cases}\qquad
\Gamma=\begin{cases}
(x_0=x_1=x_4=x_2^5+x_3x_5=0)_{\P}&\text{if }\gamma\ne0,\\
(x_0=x_1=x_2=x_4^2+x_3x_5=0)_{\P}&\text{if }\gamma=0,
\end{cases}
\]
and $\Delta=(x_0=x_1=x_3=x_2^5+x_4^2=0)_{\P}$. We may also assume that along $\Gamma$
\begin{align*}
J_X&=\begin{pmatrix}\partial_{x_0}F_1&\partial_{x_1}F_1&0&0&x_3&0\\ \partial_{x_0}F_2&\partial_{x_1}F_2&5x_2^4&x_5&0&x_3\end{pmatrix}
&&\text{if }\gamma\ne0,\\
J_X&=\begin{pmatrix}\partial_{x_0}F_1&\partial_{x_1}F_1&x_3^2&0&0&0\\ \partial_{x_0}F_2&\partial_{x_1}F_2&0&x_5&2x_4&x_3\end{pmatrix}
&&\text{if }\gamma=0.
\end{align*}
Therefore $S=(x_1=0)_X$ is quasi-smooth at every point of $\Gamma$.

Let $\pi\colon T\to S$ be the weighted blow-up at $p_5$ with weights $\mathrm{wt}(x_2,x_4)=\frac17(2,5)$,
let $E$ be the exceptional divisor, and put $\Gamma':=\pi^{-1}_*\Gamma$, $\Delta':=\pi^{-1}_*\Delta$.
One easily checks that
\begin{gather*}
\pi^*\Gamma=\begin{cases}\Gamma'+\frac57E&\text{if }\gamma\ne0,\\ \Gamma'+\frac27E&\text{if }\gamma=0,\end{cases}\qquad
\pi^*\Delta=\Delta'+\frac{10}7E,\qquad
\pi^*\cO_S(1)=\begin{cases}\Gamma'+\Delta'+\frac{15}7E&\text{if }\gamma\ne0,\\ \Gamma'+2\Delta'+\frac{22}7E&\text{if }\gamma=0,\end{cases}\\
(\Gamma'\cdot\Delta')_T=0,\qquad
(\Gamma'\cdot E)_T=\begin{cases}\frac12&\text{if }\gamma\ne0,\\ \frac15&\text{if }\gamma=0,\end{cases}\qquad
(\Delta'\cdot E)_T=1,\\
K_T=\pi^*K_S\sim_{\Q}0,\qquad
(\Gamma'^2)_T=(K_T+\Gamma'\cdot\Gamma')_T=\begin{cases}-\frac56&\text{if }\gamma\ne0,\\ -\frac8{15}&\text{if }\gamma=0,\end{cases}\\
(\Delta^2)_S=\begin{cases}-\frac47&\text{if }\gamma\ne0,\\ -\frac1{14}&\text{if }\gamma=0,\end{cases}\qquad
(\Delta'^2)_T=\begin{cases}-2&\text{if }\gamma\ne0,\\ -\frac32&\text{if }\gamma=0.\end{cases}
\end{gather*}
Let $\pi^*\cO_S(1)-uE=P(u)+N(u)$ be the Zariski decomposition, with $P(u)$ the positive part and $N(u)$
the negative part. If $\gamma\ne0$, then
\begin{align*}
P(u)&=\begin{cases}
\pi^*\cO_S(1)-uE & 0\le u\le\frac17,\\[2pt]
\pi^*\cO_S(1)-uE-\frac12\bigl(u-\frac17\bigr)\Delta' & \frac17\le u\le\frac{10}{21},\\[2pt]
\pi^*\cO_S(1)-uE-\frac12\bigl(u-\frac17\bigr)\Delta'-\bigl(\frac35u-\frac27\bigr)\Gamma' & \frac{10}{21}\le u\le\frac{15}7,
\end{cases}\\
N(u)&=\begin{cases}
0 & 0\le u\le\frac17,\\[2pt]
\frac12\bigl(u-\frac17\bigr)\Delta' & \frac17\le u\le\frac{10}{21},\\[2pt]
\frac12\bigl(u-\frac17\bigr)\Delta'+\bigl(\frac35u-\frac27\bigr)\Gamma' & \frac{10}{21}\le u\le\frac{15}7,
\end{cases}
\end{align*}
and if $\gamma=0$, then
\begin{align*}
P(u)&=\begin{cases}
\pi^*\cO_S(1)-uE & 0\le u\le\frac17,\\[2pt]
\pi^*\cO_S(1)-uE-\frac23\bigl(u-\frac17\bigr)\Delta' & \frac17\le u\le\frac{10}{21},\\[2pt]
\pi^*\cO_S(1)-uE-\frac23\bigl(u-\frac17\bigr)\Delta'-\bigl(\frac38u-\frac5{28}\bigr)\Gamma' & \frac{10}{21}\le u\le\frac{22}7,
\end{cases}\\
N(u)&=\begin{cases}
0 & 0\le u\le\frac17,\\[2pt]
\frac23\bigl(u-\frac17\bigr)\Delta' & \frac17\le u\le\frac{10}{21},\\[2pt]
\frac23\bigl(u-\frac17\bigr)\Delta'+\bigl(\frac38u-\frac5{28}\bigr)\Gamma' & \frac{10}{21}\le u\le\frac{22}7.
\end{cases}
\end{align*}
Let $q_1,q_2,q_3\in T$ be, respectively, the $\frac12(1,1)$ singular point of $T$, the $\frac15(1,4)$
singular point of $T$, and the point of $\Delta'\cap E$, and let $q\in E\setminus\{q_1,q_2,q_3\}$ be an
arbitrary point. For $i=1,2,3$ let $\mathbf{O}_i$ be the Okounkov body of $\pi^*\cO_S(1)$ associated to
$E\triangleright q_i$, and let $\mathbf{O}$ be the one associated to $E\triangleright q$.
If $\gamma\ne0$, then $\mathbf{O}=\mathbf{O}_2$ and
\begin{align*}
\mathbf{O}=\mathbf{O}_2&=\bigl\{(x,y)\in\R^2\bigm|0\le x\le\tfrac17,\ 0\le y\le\tfrac7{10}x\bigr\}\\
&\quad\cup\bigl\{(x,y)\in\R^2\bigm|\tfrac17\le x\le\tfrac{10}{21},\ 0\le y\le\tfrac1{14}+\tfrac15x\bigr\}\\
&\quad\cup\bigl\{(x,y)\in\R^2\bigm|\tfrac{10}{21}\le x\le\tfrac{15}7,\ 0\le y\le\tfrac3{14}-\tfrac1{10}x\bigr\},\\
\mathbf{O}_1&=\bigl\{(x,y)\in\R^2\bigm|0\le x\le\tfrac17,\ 0\le y\le\tfrac7{10}x\bigr\}\\
&\quad\cup\bigl\{(x,y)\in\R^2\bigm|\tfrac17\le x\le\tfrac{10}{21},\ 0\le y\le\tfrac1{14}+\tfrac15x\bigr\}\\
&\quad\cup\bigl\{(x,y)\in\R^2\bigm|\tfrac{10}{21}\le x\le\tfrac{15}7,\ -\tfrac17+\tfrac3{10}x\le y\le\tfrac1{14}+\tfrac15x\bigr\},\\
\mathbf{O}_3&=\bigl\{(x,y)\in\R^2\bigm|0\le x\le\tfrac17,\ 0\le y\le\tfrac7{10}x\bigr\}\\
&\quad\cup\bigl\{(x,y)\in\R^2\bigm|\tfrac17\le x\le\tfrac{10}{21},\ -\tfrac1{14}+\tfrac12x\le y\le\tfrac7{10}x\bigr\}\\
&\quad\cup\bigl\{(x,y)\in\R^2\bigm|\tfrac{10}{21}\le x\le\tfrac{15}7,\ -\tfrac1{14}+\tfrac12x\le y\le\tfrac17+\tfrac25x\bigr\},
\end{align*}
and if $\gamma=0$, then $\mathbf{O}=\mathbf{O}_1$ and
\begin{align*}
\mathbf{O}=\mathbf{O}_1&=\bigl\{(x,y)\in\R^2\bigm|0\le x\le\tfrac17,\ 0\le y\le\tfrac7{10}x\bigr\}\\
&\quad\cup\bigl\{(x,y)\in\R^2\bigm|\tfrac17\le x\le\tfrac{10}{21},\ 0\le y\le\tfrac2{21}+\tfrac1{30}x\bigr\}\\
&\quad\cup\bigl\{(x,y)\in\R^2\bigm|\tfrac{10}{21}\le x\le\tfrac{22}7,\ 0\le y\le\tfrac{11}{84}-\tfrac1{24}x\bigr\},\\
\mathbf{O}_2&=\bigl\{(x,y)\in\R^2\bigm|0\le x\le\tfrac17,\ 0\le y\le\tfrac7{10}x\bigr\}\\
&\quad\cup\bigl\{(x,y)\in\R^2\bigm|\tfrac17\le x\le\tfrac{10}{21},\ 0\le y\le\tfrac2{21}+\tfrac1{30}x\bigr\}\\
&\quad\cup\bigl\{(x,y)\in\R^2\bigm|\tfrac{10}{21}\le x\le\tfrac{22}7,\ -\tfrac1{28}+\tfrac3{40}x\le y\le\tfrac2{21}+\tfrac1{30}x\bigr\},\\
\mathbf{O}_3&=\bigl\{(x,y)\in\R^2\bigm|0\le x\le\tfrac17,\ 0\le y\le\tfrac7{10}x\bigr\}\\
&\quad\cup\bigl\{(x,y)\in\R^2\bigm|\tfrac17\le x\le\tfrac{10}{21},\ -\tfrac2{21}+\tfrac23x\le y\le\tfrac7{10}x\bigr\}\\
&\quad\cup\bigl\{(x,y)\in\R^2\bigm|\tfrac{10}{21}\le x\le\tfrac{22}7,\ -\tfrac2{21}+\tfrac23x\le y\le\tfrac1{28}+\tfrac58x\bigr\}.
\end{align*}
Computing the barycenters of these bodies, we obtain the following values. If $\gamma\ne0$, then
\begin{gather*}
S(\pi^*\cO_S(1);E)=\frac{419}{504},\qquad
S(\pi^*\cO_S(1);E\triangleright q)=S(\pi^*\cO_S(1);E\triangleright q_2)=\frac{83}{1440},\\
S(\pi^*\cO_S(1);E\triangleright q_1)=\frac{43}{240},\qquad
S(\pi^*\cO_S(1);E\triangleright q_3)=\frac{29}{72},
\end{gather*}
and if $\gamma=0$, then
\begin{gather*}
S(\pi^*\cO_S(1);E)=\frac{283}{252},\qquad
S(\pi^*\cO_S(1);E\triangleright q)=S(\pi^*\cO_S(1);E\triangleright q_1)=\frac{43}{1080},\\
S(\pi^*\cO_S(1);E\triangleright q_2)=\frac{11}{120},\qquad
S(\pi^*\cO_S(1);E\triangleright q_3)=\frac{25}{36}.
\end{gather*}
Therefore, by Proposition~\ref{prop:inductive} and Proposition~\ref{prop:flag},
\begin{align*}
\delta_{p_5}(\cO_S(1))&\ge\min\Bigl\{\frac1{S(\pi^*\cO_S(1);E)},\ \inf_{q\in E\setminus\{q_1,q_2\}}\frac1{S(\pi^*\cO_S(1);E\triangleright q)},\\
&\hspace{4em}\frac1{2S(\pi^*\cO_S(1);E\triangleright q_1)},\ \frac1{5S(\pi^*\cO_S(1);E\triangleright q_2)}\Bigr\}\\
&\ge\begin{cases}\frac{504}{419}&\text{if }\gamma\ne0,\\[2pt] \frac{252}{283}&\text{if }\gamma=0,\end{cases}
\end{align*}
and consequently
\[
\delta_{p_5}(\cO_X(1))\ge\min\Bigl\{4,\ \frac43\,\delta_{p_5}(\cO_S(1))\Bigr\}\ge\frac{336}{283}.
\]
\end{enumerate}

\subsubsection{Singular point of type $\frac13(1,-1,1)$}

Let $p\in X$ be a singular point of type $\frac13(1,-1,1)$. If $p$ is a distinguished singular point, then
applying Proposition~\ref{prop:distinguished} with $(a_0,a_1,a_2,a_3,a_4,a_5)=(5,7,1,1,2,3)$ gives
$\delta_p(\cO_X(1))\ge\frac52$.
Otherwise, after a change of variables we may assume $p=p_3$ and $\Gamma:=(x_0=x_1=x_2=x_3x_5+x_4^2=0)_{\P}\subset X$.
Along $\Gamma$ we have
\[
J_X=\begin{pmatrix}x_5&0&x_3^2&0&0&0\\ \partial_{x_0}F_2&\partial_{x_1}F_2&\partial_{x_2}F_2&x_5&2x_4&x_3\end{pmatrix},
\]
so $S:=(x_1=0)_X$ is quasi-smooth at every point of $\Gamma$. By \cite[Lemma~2.18(2)]{CO26} we have
\[
K_S\sim_{\Q}0,\qquad(\Gamma^2)_S=(K_S+\Gamma\cdot\Gamma)_S=-2+\frac23+\frac67=-\frac{10}{21}.
\]
The divisor $\cO_S(1)-\frac12\Gamma$ is nef, so the Okounkov body $\mathbf{O}$ of $\cO_S(1)$ associated to
$\Gamma\triangleright p_3$ satisfies
\[
\mathbf{O}\cap\bigl\{(x,y)\in\R^2\bigm|x\le\tfrac12\bigr\}
=\Bigl\{(x,y)\in\R^2\ \Big|\ 0\le x\le\frac12,\ 0\le y\le\frac2{21}+\frac{10}{21}x\Bigr\}
\]
and $\vol_{\R^2}(\mathbf{O})=\frac4{21}$. Hence Lemma~\ref{lem:convex} gives
\[
S(\cO_S(1);\Gamma)\le\frac{11}{24},\qquad S(\cO_S(1);\Gamma\triangleright p)\le\frac{25}{126},
\]
and by Proposition~\ref{prop:inductive} and Proposition~\ref{prop:flag},
\begin{align*}
\delta_p(\cO_S(1))&\ge\min\Bigl\{\frac1{S(\cO_S(1);\Gamma)},\ \frac1{3S(\cO_S(1);\Gamma\triangleright p)}\Bigr\}\ge\frac{42}{25},\\
\delta_p(\cO_X(1))&\ge\min\Bigl\{4,\ \frac43\,\delta_p(\cO_S(1))\Bigr\}\ge\frac{56}{25}.
\end{align*}
Similarly, if $q\in\Gamma$ is a smooth point of $X$, then $\delta_q(\cO_X(1))\ge\frac{32}{11}$.

\subsubsection{Smooth point}

By Lemma~\ref{lem:ishii} and Bertini's theorem there is a finite set $F\subset X$ such that for every $p\in X\setminus F$ there
exists $S\in|\mathfrak{m}_p\cO_X(1)|$ that is quasi-smooth at $p$.
If $p\notin(x_0=x_1=0)_X\cup F$, take such an $S$. By Lemma~\ref{lem:seshadri} $\varepsilon_p(\cO_S(1))\ge\frac17$, so by
Proposition~\ref{prop:inductive} and Corollary~\ref{cor:AZ}
\[
\delta_p(\cO_X(1))\ge\min\Bigl\{4,\ \frac43\,\delta_p(\cO_S(1))\Bigr\}
\ge\min\Bigl\{4,\ \frac{4\varepsilon_p(\cO_S(1))}{(\cO_S(1)^2)}\Bigr\}\ge\frac32 .
\]
If $p\in(x_0=x_1=0)\cap X\setminus F$, then, excluding the cases treated in the subsections on singular points,
after a change of variables we may assume $p=[0:0:1:\alpha:1:0]$ with $\alpha=0$ or $1$.
Take $S$ as above. One easily checks that $\dim(x_0=x_1=x_5=0)_X=0$, so by Lemma~\ref{lem:seshadri}
$\varepsilon_p(\cO_S(1))\ge\frac17$, and as above $\delta_p(\cO_X(1))\ge\frac32$.
The rest follows by applying Lemma~\ref{lem:AZ22} and Lemma~\ref{lem:AX-SX}, which shows that $X$ is K-stable.

\subsection{Family \No~34}

Let $X=X_{9,10}\subset\P(1,2,2,3,5,7)$ be a member of \No~34.

\subsubsection{Singular point of type $\frac12(1,-1,1)$}

Let $p\in X$ be a singular point of type $\frac12(1,-1,1)$. If $S:=(x_0=0)_X$ is quasi-smooth at $p$, then
Proposition~\ref{prop:quotient} with $(a,n)=(1,7)$ gives $\delta_p(\cO_X(1))\ge\frac43$.
If $S:=(x_0=0)_X$ is not quasi-smooth at $p$, then after a change of variables we may assume $p=p_1$.
\begin{enumerate}[label=(\roman*)]
\item Suppose $\dim(x_0=x_2=x_3=0)_X=0$. Then $S:=(x_3=0)_X$ is quasi-smooth at $p$, and since
$\dim(x_0=x_2=x_3=0)_X=0$, Proposition~\ref{prop:quotient} with $(a,n)=(3,2)$ gives
$\delta_p(\cO_X(1))\ge\frac{14}9$.

\item Suppose $\dim(x_0=x_2=x_3=0)_X=1$. Then $\Gamma:=(x_0=x_2=x_3=x_4=0)_{\P}\subset X$, and we may assume that along $\Gamma$
\[
J_X=\begin{pmatrix}x_1^4&0&x_5&0&0&0\\ \partial_{x_0}F_2&0&\partial_{x_2}F_2&x_5&0&0\end{pmatrix}.
\]
Thus $S:=(x_4=0)_X$ is quasi-smooth at every point of $\Gamma$. By \cite[Lemma~2.18(2)]{CO26} we have
\[
K_S\sim_{\Q}\cO_S(4),\qquad(\Gamma^2)_S=(K_S+\Gamma\cdot\Gamma)_S-(K_S\cdot\Gamma)_S=-2+\frac12+\frac67-\frac27=-\frac{13}{14}.
\]
Since $\Gamma$ is the only curve in $(x_0=x_2=x_4=0)_X$, the divisor $\cO_S(1)-\frac12\Gamma$ is nef.
Hence the Okounkov body $\mathbf{O}$ of $\cO_S(1)$ associated to $\Gamma\triangleright p$ satisfies
\[
\mathbf{O}\cap\bigl\{(x,y)\in\R^2\bigm|x\le\tfrac12\bigr\}
=\Bigl\{(x,y)\in\R^2\ \Big|\ 0\le x\le\frac12,\ 0\le y\le\frac1{14}+\frac{13}{14}x\Bigr\}
\]
and $\vol_{\R^2}(\mathbf{O})=\frac{15}{28}$. Therefore Lemma~\ref{lem:convex} gives
\[
S(\cO_S(1);\Gamma)\le\frac{533}{675},\qquad S(\cO_S(1);\Gamma\triangleright p)\le\frac{5909}{9450},
\]
and by Proposition~\ref{prop:inductive} and Proposition~\ref{prop:flag},
\begin{align*}
\delta_p(\cO_S(1))&\ge\min\Bigl\{\frac1{S(\cO_S(1);\Gamma)},\ \frac1{2S(\cO_S(1);\Gamma\triangleright p)}\Bigr\}\ge\frac{4725}{5909},\\
\delta_p(\cO_X(1))&\ge\min\Bigl\{4,\ \frac43\,\delta_p(\cO_S(1))\Bigr\}\ge\frac{6300}{5909}.
\end{align*}
\end{enumerate}

\subsection{Family \No~35}

Let $X=X_{9,10}\subset\P(1,2,3,4,5,5)$ be a member of \No~35.

\subsubsection{Singular point of type $\frac12(1,-1,1)$}

Let $p\in X$ be a singular point of type $\frac12(1,-1,1)$. If $S:=(x_0=0)_X$ is quasi-smooth at $p$, then
Proposition~\ref{prop:quotient} with $(a,n)=(1,5)$ gives $\delta_p(\cO_X(1))\ge\frac83$.
If $S:=(x_0=0)_X$ is not quasi-smooth at $p$, then after a change of variables we may assume $p=p_1$.
\begin{enumerate}[label=(\roman*)]
\item Suppose $\dim(x_0=x_2=x_3=0)_X=0$. Then $S:=(x_2=0)_X$ is quasi-smooth at $p$, and since
$\dim(x_0=x_2=x_3=0)_X=0$, Proposition~\ref{prop:quotient} with $(a,n)=(3,4)$ gives
$\delta_p(\cO_X(1))\ge\frac{10}9$.

\item Suppose $\dim(x_0=x_2=x_3=0)_X=1$. After a change of variables, $\Gamma:=(x_0=x_2=x_3=x_4=0)_{\P}\subset X$, and we may assume that along $\Gamma$
\[
J_X=\begin{pmatrix}x_1^4&0&0&x_5&0&0\\ \partial_{x_0}F_2&0&\partial_{x_2}F_2&x_1^3&x_5&0\end{pmatrix}.
\]
Hence $S:=(x_2=0)_X$ is quasi-smooth at every point of $\Gamma$. By \cite[Lemma~2.18(2)]{CO26} we have
\[
K_S\sim_{\Q}\cO_S(2),\qquad(\Gamma^2)_S=(K_S+\Gamma\cdot\Gamma)_S-(K_S\cdot\Gamma)_S=-2+\frac12+\frac45-\frac15=-\frac9{10}.
\]
The divisor $\cO_S(1)-\frac15\Gamma$ is nef. Thus the Okounkov body $\mathbf{O}$ of $\cO_S(1)$ associated to $\Gamma\triangleright p$ satisfies
\[
\mathbf{O}\cap\bigl\{(x,y)\in\R^2\bigm|x\le\tfrac15\bigr\}
=\Bigl\{(x,y)\in\R^2\ \Big|\ 0\le x\le\frac15,\ 0\le y\le\frac1{10}+\frac9{10}x\Bigr\}
\]
and $\vol_{\R^2}(\mathbf{O})=\frac9{40}$. Hence Lemma~\ref{lem:convex} gives
\[
S(\cO_S(1);\Gamma)\le\frac{2101}{3780},\qquad S(\cO_S(1);\Gamma\triangleright p)\le\frac{3821}{7560},
\]
and by Proposition~\ref{prop:inductive} and Proposition~\ref{prop:flag},
\begin{align*}
\delta_p(\cO_S(1))&\ge\min\Bigl\{\frac1{S(\cO_S(1);\Gamma)},\ \frac1{2S(\cO_S(1);\Gamma\triangleright p)}\Bigr\}\ge\frac{3780}{3821},\\
\delta_p(\cO_X(1))&\ge\min\Bigl\{4,\ \frac43\,\delta_p(\cO_S(1))\Bigr\}\ge\frac{5040}{3821}.
\end{align*}
\end{enumerate}

\subsection{Family \No~36}

Let $X=X_{8,12}\subset\P(1,1,3,4,5,7)$ be a member of \No~36, and let $F_1,F_2$ be the defining polynomials of $X$.
After a change of variables they can be written as
\begin{align*}
F_1&=x_0x_5+G_1,\\
F_2&=x_4x_5+G_2,
\end{align*}
where $G_1,G_2\in\C[x_0,x_1,x_2,x_3,x_4]$ are quasi-homogeneous polynomials.

\subsubsection{Singular point of type $\frac17(1,-1,2)$}

Let $p=p_5\in X$ be the singular point of type $\frac17(1,-1,2)$.

Suppose first that the coefficient of $x_3^2$ in $F_1$ is nonzero. After a change of variables we may assume that
$(x_0=x_2=0)_X$ is irreducible and $\dim(x_0=x_2=x_4=0)_X=0$. Applying
Proposition~\ref{prop:distinguished} with $(a_0,a_1,a_2,a_3,a_4,a_5)=(1,5,3,1,4,7)$, we obtain
\begin{align*}
\delta_{p_5}(\cO_X(1))&\ge\min\Bigl\{4a_2,\ \frac{4a_0a_1(a_3+a_4)}{a_1d_1+a_0d_2},\ \frac{4a_0a_3a_4}{d_1},\
\frac{4a_1a_3a_4d_1}{a_4\bigl(d_1d_2+a_3a_4(a_1d_1-a_0d_2)n_{p_4}\bigr)}\Bigr\}\\
&=\min\Bigl\{12,\ \frac{25}{13},\ 2,\ \frac53\Bigr\}\\
&=\frac53 .
\end{align*}
Here we used $n_{p_4}=0$, which holds by assumption.

Suppose now that the coefficient of $x_3^2$ in $F_1$ is zero. After a change of variables we may assume
\begin{align*}
F_1|_{(x_0=x_1=0)}&=x_2x_4,\\
F_2|_{(x_0=x_1=0)}&=x_2^4+x_3^3+x_4x_5 .
\end{align*}
Put $\Gamma:=(x_0=x_1=x_2=x_3^3+x_4x_5=0)_{\P}$ and $\Delta:=(x_0=x_1=x_4=x_2^4+x_3^3=0)_{\P}$. Then
$(x_0=x_1=0)_X=\Gamma+\Delta$. Along $\Gamma$ we have
\[
J_X=\begin{pmatrix}x_5&0&x_4&0&0&0\\ \partial_{x_0}F_2&\partial_{x_1}F_2&0&3x_3^2&x_5&x_4\end{pmatrix},
\]
so $S:=(x_1=0)_X$ is quasi-smooth at every point of $\Gamma$. By \cite[Lemma~2.18(2)]{CO26} we have
\[
K_S\sim_{\Q}0,\qquad(\Gamma^2)_S=(K_S+\Gamma\cdot\Gamma)_S=-2+\frac45+\frac67=-\frac{12}{35}.
\]
The divisor $\cO_S(1)-\frac13\Gamma$ is nef. Therefore the Okounkov body $\mathbf{O}$ of $\cO_S(1)$ associated to $\Gamma\triangleright p$ satisfies
\[
\mathbf{O}\cap\bigl\{(x,y)\in\R^2\bigm|x\le\tfrac13\bigr\}
=\Bigl\{(x,y)\in\R^2\ \Big|\ 0\le x\le\frac13,\ 0\le y\le\frac3{35}+\frac{12}{35}x\Bigr\}
\]
and $\vol_{\R^2}(\mathbf{O})=\frac4{35}$. Hence Lemma~\ref{lem:convex} gives
\[
S(\cO_S(1);\Gamma)\le\frac{29}{72},\qquad S(\cO_S(1);\Gamma\triangleright p)\le\frac{43}{280},
\]
and by Proposition~\ref{prop:inductive} and Proposition~\ref{prop:flag},
\begin{align*}
\delta_p(\cO_S(1))&\ge\min\Bigl\{\frac1{S(\cO_S(1);\Gamma)},\ \frac1{7S(\cO_S(1);\Gamma\triangleright p)}\Bigr\}\ge\frac{40}{43},\\
\delta_p(\cO_X(1))&\ge\min\Bigl\{4,\ \frac43\,\delta_p(\cO_S(1))\Bigr\}\ge\frac{160}{129}.
\end{align*}
Similarly, if $q\in\Gamma$ is a smooth point of $X$, then $\delta_q(\cO_X(1))\ge\frac{96}{29}$.

\subsubsection{Smooth point}

By Lemma~\ref{lem:ishii} and Bertini's theorem there is a finite set $F\subset X$ such that for every $p\in X\setminus F$ there
exists $S\in|\mathfrak{m}_p\cO_X(1)|$ that is quasi-smooth at $p$.
If $p\notin(x_0=x_1=0)_X\cup F$, take such an $S$. By Lemma~\ref{lem:seshadri} $\varepsilon_p(\cO_S(1))\ge\frac17$, so by
Proposition~\ref{prop:inductive} and Corollary~\ref{cor:AZ}
\[
\delta_p(\cO_X(1))\ge\min\Bigl\{4,\ \frac43\,\delta_p(\cO_S(1))\Bigr\}
\ge\min\Bigl\{4,\ \frac{4\varepsilon_p(\cO_S(1))}{(\cO_S(1)^2)}\Bigr\}\ge\frac52 .
\]
If $p\in(x_0=x_1=0)\cap X\setminus F$, then, excluding the cases treated in the subsections on singular points,
after a change of variables we may assume $p=[0:0:1:1:\alpha:0]$ with $\alpha=0$ or $1$.
Take $S$ as above. One easily checks that $\dim(x_0=x_1=x_5=0)_X=0$, so by Lemma~\ref{lem:seshadri}
$\varepsilon_p(\cO_S(1))\ge\frac17$, and as above $\delta_p(\cO_X(1))\ge\frac52$.
The rest follows by applying Lemma~\ref{lem:AZ22} and Lemma~\ref{lem:AX-SX}, which shows that $X$ is K-stable.

\subsection{Family \No~39}

Let $X=X_{10,11}\subset\P(1,2,3,4,5,7)$ be a member of \No~39.

\subsubsection{Singular point of type $\frac12(1,-1,1)$}

Let $p\in X$ be a singular point of type $\frac12(1,-1,1)$. If $S:=(x_0=0)_X$ is quasi-smooth at $p$, then
Proposition~\ref{prop:quotient} with $(a,n)=(1,7)$ gives $\delta_p(\cO_X(1))\ge\frac{24}{11}$.
If $S:=(x_0=0)_X$ is not quasi-smooth at $p$, then after a change of variables we may assume $p=p_1$.
\begin{enumerate}[label=(\roman*)]
\item Suppose $\dim(x_0=x_2=x_3=0)_X=0$. Then $S:=(x_2=0)_X$ is quasi-smooth at $p$, and since
$\dim(x_0=x_2=x_3=0)_X=0$, Proposition~\ref{prop:quotient} with $(a,n)=(3,4)$ gives
$\delta_p(\cO_X(1))\ge\frac{14}{11}$.

\item Suppose $\dim(x_0=x_2=x_3=0)_X=1$. After a change of variables we may assume
\begin{align*}
F_1|_{(x_0=x_2=0)}&=x_1x_3^2+x_1^3x_3+x_4^2,\\
F_2|_{(x_0=x_2=0)}&=x_3x_5 .
\end{align*}
Put $\Gamma:=(x_0=x_2=x_5=x_1x_3^2+x_1^3x_3+x_4^2=0)_{\P}$ and $\Delta:=(x_0=x_2=x_3=x_4=0)_{\P}$. Then
$(x_0=x_2=0)_X=\Gamma+2\Delta$. Along $\Gamma$ we have
\[
J_X=\begin{pmatrix}\partial_{x_0}F_1&3x_1^2x_3+x_3^2&\partial_{x_2}F_1&x_1^3+2x_1x_3&2x_4&0\\ \partial_{x_0}F_2&0&\partial_{x_2}F_2&0&0&x_3\end{pmatrix},
\]
so $S:=(x_2=0)_X$ is quasi-smooth at every point of $\Gamma$. By \cite[Lemma~2.18(2)]{CO26} we have
\[
K_S\sim_{\Q}\cO_S(2),\qquad(\Gamma^2)_S=(K_S+\Gamma\cdot\Gamma)_S-(K_S\cdot\Gamma)_S=-2+\frac12+\frac12+\frac34-\frac12=-\frac34.
\]
The divisor $\cO_S(1)-\frac17\Gamma$ is nef. Thus the Okounkov body $\mathbf{O}$ of $\cO_S(1)$ associated to $\Gamma\triangleright p$ satisfies
\[
\mathbf{O}\cap\bigl\{(x,y)\in\R^2\bigm|x\le\tfrac17\bigr\}
=\Bigl\{(x,y)\in\R^2\ \Big|\ 0\le x\le\frac17,\ 0\le y\le\frac14+\frac34x\Bigr\}
\]
and $\vol_{\R^2}(\mathbf{O})=\frac{11}{56}$. Hence Lemma~\ref{lem:convex} gives
\[
S(\cO_S(1);\Gamma)\le\frac{27}{77},\qquad S(\cO_S(1);\Gamma\triangleright p)\le\frac{17}{44},
\]
and by Proposition~\ref{prop:inductive} and Proposition~\ref{prop:flag},
\begin{align*}
\delta_p(\cO_S(1))&\ge\min\Bigl\{\frac1{S(\cO_S(1);\Gamma)},\ \frac1{2S(\cO_S(1);\Gamma\triangleright p)}\Bigr\}\ge\frac{22}{17},\\
\delta_p(\cO_X(1))&\ge\min\Bigl\{4,\ \frac43\,\delta_p(\cO_S(1))\Bigr\}\ge\frac{88}{51}.
\end{align*}
\end{enumerate}

\subsection{Family \No~44}

Let $X=X_{10,12}\subset\P(1,2,3,5,5,7)$ be a member of \No~44, and let $F_1,F_2$ be the defining polynomials of $X$.
After a change of variables they can be written as
\begin{align*}
F_1&=x_2x_5+G_1,\\
F_2&=x_3x_5+G_2,
\end{align*}
where $G_1,G_2\in\C[x_0,x_1,x_2,x_3,x_4]$ are quasi-homogeneous polynomials.

\subsubsection{Singular point of type $\frac17(1,-1,3)$}
Let $p=p_5$.
\begin{enumerate}[label=(\roman*)]
\item Suppose $\dim(x_0=x_2=x_3=0)_X=0$. Since $S:=(x_0=0)_X$ is quasi-smooth at $p$,
Proposition~\ref{prop:quotient} with $(a,n)=(1,3)$ gives $\delta_p(\cO_X(1))\ge\frac53$.

\item Suppose $\dim(x_0=x_2=x_3=0)_X=1$. Then $\Gamma:=(x_0=x_1=x_2=x_3=0)_{\P}\subset X$. Since
$\partial_{x_0}F_1=\partial_{x_0}F_2=0$ along $\Gamma$, the surface $S:=(x_0=0)_X$ is quasi-smooth at every
point of $\Gamma$. By \cite[Lemma~2.18(2)]{CO26} we have
\[
K_S\sim_{\Q}\cO_S,\qquad(\Gamma^2)_S=(K_S+\Gamma\cdot\Gamma)_S=-2+\frac45+\frac67=-\frac{12}{35}.
\]
The divisor $\cO_S(1)-\frac13\Gamma$ is nef. Therefore the Okounkov body $\mathbf{O}$ of $\cO_S(1)$ associated to
$p_5\lhd\Gamma$ satisfies
\[
\mathbf{O}\cap\bigl\{(x,y)\in\R^2\bigm|x\le\tfrac13\bigr\}
=\Bigl\{(x,y)\in\R^2\ \Big|\ 0\le x\le\frac13,\ 0\le y\le\frac1{35}+\frac{12}{35}x\Bigr\}
\]
and $\vol_{\R^2}(\mathbf{O})=\frac2{35}$. Hence Lemma~\ref{lem:convex} gives
\[
S(\cO_S(1);\Gamma)\le\frac{181}{540},\qquad S(\cO_S(1);\Gamma\triangleright p)\le\frac{599}{6300},
\]
and by Proposition~\ref{prop:inductive} and Proposition~\ref{prop:flag},
\begin{align*}
\delta_p(\cO_S(1))&\ge\min\Bigl\{\frac1{S(\cO_S(1);\Gamma)},\ \frac1{7S(\cO_S(1);\Gamma\triangleright p)}\Bigr\}\ge\frac{900}{599},\\
\delta_p(\cO_X(1))&\ge\min\Bigl\{4,\ \frac43\,\delta_p(\cO_S(1))\Bigr\}\ge\frac{1200}{599}.
\end{align*}
\end{enumerate}

\subsubsection{Singular point of type $\frac15(1,-1,2)$}

Let $p\in X$ be a singular point of type $\frac15(1,-1,2)$. If $p$ is a distinguished singular point, then
applying Proposition~\ref{prop:distinguished} with $(a_0,a_1,a_2,a_3,a_4,a_5)=(5,7,2,1,3,5)$ gives
$\delta_p(\cO_X(1))\ge2$. Otherwise, the argument of (ii) above, applied to the point of index $5$ on $\Gamma$
(so that the coefficient $7$ is replaced by $5$), gives
$\delta_p(\cO_X(1))\ge\frac{1680}{599}$.

\subsection{Family \No~46}

Let $X=X_{10,12}\subset\P(1,3,3,4,5,7)$ be a member of \No~46.

\subsubsection{Singular point of type $\frac13(1,-1,1)$}

Let $p\in X$ be a singular point of type $\frac13(1,-1,1)$. If $S:=(x_0=0)_X$ is quasi-smooth at $p$, then
Proposition~\ref{prop:quotient} with $(a,n)=(1,7)$ gives $\delta_p(\cO_X(1))\ge2$.
If $S:=(x_0=0)_X$ is not quasi-smooth at $p$, then after a change of variables we may assume $p=p_1$.
\begin{enumerate}[label=(\roman*)]
\item Suppose $\dim(x_0=x_2=x_3=0)_X=0$. Then $S:=(x_2=0)_X$ is quasi-smooth at $p$, and since
$\dim(x_0=x_2=x_3=0)_X=0$, Proposition~\ref{prop:quotient} with $(a,n)=(3,4)$ gives
$\delta_p(\cO_X(1))\ge\frac76$.

\item Suppose $\dim(x_0=x_2=x_3=0)_X=1$. After a change of variables, $p\in\Gamma:=(x_0=x_2=x_3=x_4=0)_{\P}\subset X$,
and we may assume that along $\Gamma$
\[
J_X=\begin{pmatrix}x_1^3&0&x_5&0&0&0\\ 0&0&\partial_{x_2}F_2&0&x_5&0\end{pmatrix}.
\]
Thus $S:=(x_3=0)_X$ is quasi-smooth at every point of $\Gamma$. By \cite[Lemma~2.18(2)]{CO26} we have
\[
K_S\sim_{\Q}\cO_S(3),\qquad(\Gamma^2)_S=(K_S+\Gamma\cdot\Gamma)_S-(K_S\cdot\Gamma)_S=-2+\frac23+\frac67-\frac17=-\frac{13}{21}.
\]
The divisor $\cO_S(1)-\frac13\Gamma$ is nef. Hence the Okounkov body $\mathbf{O}$ of $\cO_S(1)$ associated to $\Gamma\triangleright p$ satisfies
\[
\mathbf{O}\cap\bigl\{(x,y)\in\R^2\bigm|x\le\tfrac13\bigr\}
=\Bigl\{(x,y)\in\R^2\ \Big|\ 0\le x\le\frac13,\ 0\le y\le\frac1{21}+\frac{13}{21}x\Bigr\}
\]
and $\vol_{\R^2}(\mathbf{O})=\frac4{21}$. Therefore Lemma~\ref{lem:convex} gives
\[
S(\cO_S(1);\Gamma)\le\frac{73}{128},\qquad S(\cO_S(1);\Gamma\triangleright p)\le\frac{2543}{8064},
\]
and by Proposition~\ref{prop:inductive} and Proposition~\ref{prop:flag},
\begin{align*}
\delta_p(\cO_S(1))&\ge\min\Bigl\{\frac1{S(\cO_S(1);\Gamma)},\ \frac1{3S(\cO_S(1);\Gamma\triangleright p)}\Bigr\}\ge\frac{2688}{2543},\\
\delta_p(\cO_X(1))&\ge\min\Bigl\{4,\ \frac43\,\delta_p(\cO_S(1))\Bigr\}\ge\frac{3584}{2543}.
\end{align*}
\end{enumerate}

\subsection{Family \No~48}

Let $X=X_{11,12}\subset\P(1,1,4,5,6,7)$ be a member of \No~48.

\subsubsection{Singular point of type $\frac15(1,-1,1)$}

Let $p\in X$ be a singular point of type $\frac15(1,-1,1)$. If $p$ is a distinguished singular point, then
applying Proposition~\ref{prop:distinguished} with $(a_0,a_1,a_2,a_3,a_4,a_5)=(6,7,1,1,4,5)$ gives
$\delta_p(\cO_X(1))\ge\frac{24}{11}$. Otherwise, after a change of variables we may assume $p=p_3$ and
$\Gamma:=(x_0=x_1=x_2=x_3x_5+x_4^2=0)_{\P}\subset X$. We may moreover assume that along $\Gamma$
\[
J_X=\begin{pmatrix}\partial_{x_0}F_1&\partial_{x_1}F_1&x_5&0&0&0\\ \partial_{x_0}F_2&\partial_{x_1}F_2&\partial_{x_2}F_2&x_5&2x_4&x_3\end{pmatrix}.
\]
Hence a general member $S\in|\cO_X(1)|$ is quasi-smooth at every point of $\Gamma$. One easily checks that
\[
K_S\sim_{\Q}\cO_S,\qquad(\Gamma^2)_S=(K_S+\Gamma\cdot\Gamma)_S=-2+\frac45+\frac67=-\frac{12}{35}.
\]
The $\Q$-divisor $\cO_S(1)-\frac14\Gamma$ is nef. For $0\le u\le\frac14$ we have
$(\cO_S(1)-u\Gamma)|_\Gamma\sim_{\R}\frac2{35}+\frac{12}{35}u$, so the Okounkov body $\mathbf{O}$ of $\cO_S(1)$
associated to $p_3\lhd\Gamma$ satisfies
\[
\mathbf{O}\cap\bigl\{(x,y)\in\R^2\bigm|x\le\tfrac14\bigr\}
=\Bigl\{(x,y)\in\R^2\ \Big|\ 0\le x\le\frac14,\ 0\le y\le\frac2{35}+\frac{12}{35}x\Bigr\}
\]
and $\vol_{\R^2}(\mathbf{O})=\frac{11}{140}$. Thus Lemma~\ref{lem:convex} gives
\[
S(\cO_S(1);\Gamma)\le\frac{17}{44},\qquad S(\cO_S(1);\Gamma\triangleright p_3)\le\frac{54}{385},
\]
and by Proposition~\ref{prop:inductive} and Proposition~\ref{prop:flag},
\begin{align*}
\delta_p(\cO_S(1))&\ge\min\Bigl\{\frac1{S(\cO_S(1);\Gamma)},\ \frac1{5S(\cO_S(1);\Gamma\triangleright p)}\Bigr\}\ge\frac{77}{54},\\
\delta_p(\cO_X(1))&\ge\min\Bigl\{4,\ \frac43\,\delta_p(\cO_S(1))\Bigr\}\ge\frac{154}{81}.
\end{align*}
Next let $p\in\Gamma$ be a smooth point of $X$. Take the same $S$ and the flag $p\lhd\Gamma\subset S$. Then $(S,\Gamma)$ is plt at $p$ and the different
has coefficient $0$ at $p$, so $r=1$ in Proposition~\ref{prop:flag}, while the bounds for $S(\cO_S(1);\Gamma)$ and $S(\cO_S(1);\Gamma\triangleright p)$ do not depend on $p$. Hence
\begin{align*}
\delta_p(\cO_S(1))&\ge\min\Bigl\{\frac{44}{17},\ \frac{385}{54}\Bigr\}=\frac{44}{17},\\
\delta_p(\cO_X(1))&\ge\min\Bigl\{4,\ \frac43\,\delta_p(\cO_S(1))\Bigr\}\ge\frac{176}{51}.
\end{align*}

\subsubsection{Smooth point}

Let $p=[0:0:b_1:b_2:b_3:b_4]\in(x_0=x_1=0)_X$ be a smooth point of $X$. If $p$ lies on the curve $\Gamma$ of the previous subsubsection, then
$\delta_p(\cO_X(1))\ge\frac{176}{51}$ was shown there, so we assume that $p\notin\Gamma$. Put
\[
g_1:=b_3^4x_2^6-b_1^6x_4^4,\qquad g_2:=b_2^4x_2^5-b_1^5x_3^4 ,
\]
which vanish at $p$ and have degrees $24$ and $20$. One easily checks that
$(x_0=x_1=g_1=g_2=0)_X$ contains no curve through $p$. There is $S\in|\mathfrak{m}_p\cO_X(1)|$ that is quasi-smooth at $p$, so
Proposition~\ref{prop:quotient} with $(a,n)=(1,24)$ and $r=1$ gives
\[
\delta_p(\cO_X(1))\ge\min\Bigl\{4,\ \frac{4\cdot840}{132\cdot24}\Bigr\}=\frac{35}{33}.
\]
Thus $\delta_p(\cO_X(1))>1$ for every smooth point $p\in(x_0=x_1=0)_X$.

\subsection{Family \No~52}

Let $X=X_{10,15}\subset\P(1,2,3,5,7,8)$ be a member of \No~52.

\subsubsection{Singular point of type $\frac17(1,-1,3)$ or $\frac18(1,-1,3)$}

Let $p\in X$ be a singular point of type $\frac17(1,-1,3)$ or $\frac18(1,-1,3)$, and let $r$ be the index of
the singularity at $p$.
\begin{enumerate}[label=(\roman*)]
\item Suppose the coefficient of $x_3^2$ in $F_1$ is nonzero. Applying Proposition~\ref{prop:distinguished}
with
\[
(a_0,a_1,a_2,a_3,a_4,a_5)=\begin{cases}(3,8,2,1,5,7)&\text{if }r=7,\\ (2,7,3,1,5,8)&\text{if }r=8,\end{cases}
\]
we obtain
\begin{align*}
\delta_p(\cO_X(1))&\ge\min\Bigl\{4a_2,\ \frac{4a_0a_1(a_3+a_4)}{a_1d_1+a_0d_2},\ \frac{4a_0a_3a_4}{d_1},\
\frac{4a_1a_3a_4d_1}{a_4\bigl(d_1d_2+a_3a_4(a_1d_1-a_0d_2)n_{p_4}\bigr)}\Bigr\}\\
&\ge\begin{cases}\frac{32}{15}&\text{if }r=7,\\[2pt] \frac{28}{15}&\text{if }r=8.\end{cases}
\end{align*}
Here we used $n_{p_4}=0$, which holds by assumption.

\item Suppose the coefficient of $x_3^2$ in $F_1$ is zero. Then we may assume
$\Gamma:=(x_0=x_1=x_2=x_3^3+x_4x_5=0)_{\P}\subset X$, and, for some $\alpha,\beta,\gamma\in\C$, along $\Gamma$
\[
J_X=\begin{pmatrix}0&x_5&x_4&0&0&0\\ \alpha x_4^2&\beta x_3x_5&\gamma x_3x_4&3x_3^2&x_5&x_4\end{pmatrix}.
\]
Hence $S:=(x_0=0)_X$ is quasi-smooth at every point of $\Gamma$. One easily checks that
\[
K_S\sim_{\Q}\cO_S,\qquad(\Gamma^2)_S=(K_S+\Gamma\cdot\Gamma)_S=-2+\frac67+\frac78=-\frac{15}{56}.
\]
The divisor $\cO_S(1)-\frac13\Gamma$ is nef. Therefore the Okounkov body $\mathbf{O}$ of $\cO_S(1)$ associated to $p\lhd\Gamma$ satisfies
\[
\mathbf{O}\cap\bigl\{(x,y)\in\R^2\bigm|x\le\tfrac13\bigr\}
=\Bigl\{(x,y)\in\R^2\ \Big|\ 0\le x\le\frac13,\ 0\le y\le\frac3{56}+\frac{15}{56}x\Bigr\}
\]
and $\vol_{\R^2}(\mathbf{O})=\frac5{112}$. Hence Lemma~\ref{lem:convex} gives
\[
S(\cO_S(1);\Gamma)\le\frac{11}{45},\qquad S(\cO_S(1);\Gamma\triangleright p)\le\frac{19}{280},
\]
and by Proposition~\ref{prop:inductive} and Proposition~\ref{prop:flag},
\begin{align*}
\delta_p(\cO_S(1))&\ge\min\Bigl\{\frac1{S(\cO_S(1);\Gamma)},\ \frac1{r\,S(\cO_S(1);\Gamma\triangleright p)}\Bigr\}\ge\begin{cases}\frac{40}{19}&\text{if }r=7,\\[2pt] \frac{35}{19}&\text{if }r=8,\end{cases}\\
\delta_p(\cO_X(1))&\ge\min\Bigl\{4,\ \frac43\,\delta_p(\cO_S(1))\Bigr\}\ge\begin{cases}\frac{160}{57}&\text{if }r=7,\\[2pt] \frac{140}{57}&\text{if }r=8.\end{cases}
\end{align*}
\end{enumerate}

\subsection{Family \No~53}

Let $X=X_{12,13}\subset\P(1,3,4,5,6,7)$ be a member of \No~53.

\subsubsection{Singular point of type $\frac13(1,-1,1)$}

Let $p\in X$ be a singular point of type $\frac13(1,-1,1)$. If $S:=(x_0=0)_X$ is quasi-smooth at $p$, then
Proposition~\ref{prop:quotient} with $(a,n)=(1,7)$ gives $\delta_p(\cO_X(1))\ge\frac{40}{13}$.
If $S:=(x_0=0)_X$ is not quasi-smooth at $p$, then after a change of variables we may assume $p=p_1$.
\begin{enumerate}[label=(\roman*)]
\item Suppose $\dim(x_0=x_2=x_3=0)_X=0$. Then $S:=(x_2=0)_X$ is quasi-smooth at $p$, and since
$\dim(x_0=x_2=x_3=0)_X=0$, Proposition~\ref{prop:quotient} with $(a,n)=(4,5)$ gives
$\delta_p(\cO_X(1))\ge\frac{14}{13}$.

\item Suppose $\dim(x_0=x_2=x_3=0)_X=1$. After a change of variables, $p\in\Gamma:=(x_0=x_2=x_3=x_4=0)_{\P}\subset X$,
and we may assume that along $\Gamma$
\[
J_X=\begin{pmatrix}0&0&0&x_5&x_1^2&0\\ x_1^4&0&0&0&x_5&0\end{pmatrix}.
\]
Thus $S:=(x_2=0)_X$ is quasi-smooth at every point of $\Gamma$. By \cite[Lemma~2.18(2)]{CO26} we have
\[
K_S\sim_{\Q}\cO_S(3),\qquad(\Gamma^2)_S=(K_S+\Gamma\cdot\Gamma)_S-(K_S\cdot\Gamma)_S=-2+\frac23+\frac67-\frac17=-\frac{13}{21}.
\]
The divisor $\cO_S(1)-\frac15\Gamma$ is nef. Hence the Okounkov body $\mathbf{O}$ of $\cO_S(1)$ associated to $\Gamma\triangleright p$ satisfies
\[
\mathbf{O}\cap\bigl\{(x,y)\in\R^2\bigm|x\le\tfrac15\bigr\}
=\Bigl\{(x,y)\in\R^2\ \Big|\ 0\le x\le\frac15,\ 0\le y\le\frac1{21}+\frac{13}{21}x\Bigr\}
\]
and $\vol_{\R^2}(\mathbf{O})=\frac{13}{105}$. Therefore Lemma~\ref{lem:convex} gives
\[
S(\cO_S(1);\Gamma)\le\frac{3593}{7020},\qquad S(\cO_S(1);\Gamma\triangleright p)\le\frac{9043}{29484},
\]
and by Proposition~\ref{prop:inductive} and Proposition~\ref{prop:flag},
\begin{align*}
\delta_p(\cO_S(1))&\ge\min\Bigl\{\frac1{S(\cO_S(1);\Gamma)},\ \frac1{3S(\cO_S(1);\Gamma\triangleright p)}\Bigr\}\ge\frac{9828}{9043},\\
\delta_p(\cO_X(1))&\ge\min\Bigl\{4,\ \frac43\,\delta_p(\cO_S(1))\Bigr\}\ge\frac{13104}{9043}.
\end{align*}
\end{enumerate}

\subsection{Family \No~57}

Let $X=X_{12,14}\subset\P(1,2,3,5,7,9)$ be a member of \No~57.

\subsubsection{Singular point of type $\frac19(1,-1,4)$}

Let $p=p_5$.
\begin{enumerate}[label=(\roman*)]
\item Suppose the coefficient of $x_3x_4$ in $F_1$ is nonzero. Then $S:=(x_0=0)_X$ is quasi-smooth at $p$, and
since $\dim(x_0=x_1=x_2=0)_X=0$, Proposition~\ref{prop:quotient} with $(a,n)=(1,3)$ gives
$\delta_p(\cO_X(1))\ge\frac53$.

\item Suppose the coefficient of $x_3x_4$ in $F_1$ is zero. Then we may assume
$\Gamma:=(x_0=x_1=x_2=x_3x_5+x_4^2=0)_{\P}\subset X$. Since $\partial_{x_0}F_1=\partial_{x_0}F_2=0$ along
$\Gamma$, the surface $S:=(x_0=0)_X$ is quasi-smooth at every point of $\Gamma$. By \cite[Lemma~2.18(2)]{CO26} we have
\[
K_S\sim_{\Q}\cO_S,\qquad(\Gamma^2)_S=(K_S+\Gamma\cdot\Gamma)_S=-2+\frac45+\frac89=-\frac{14}{45}.
\]
The divisor $\cO_S(1)-\frac13\Gamma$ is nef. Hence the Okounkov body $\mathbf{O}$ of $\cO_S(1)$ associated to $p_5\lhd\Gamma$ satisfies
\[
\mathbf{O}\cap\bigl\{(x,y)\in\R^2\bigm|x\le\tfrac13\bigr\}
=\Bigl\{(x,y)\in\R^2\ \Big|\ 0\le x\le\frac13,\ 0\le y\le\frac2{45}+\frac{14}{45}x\Bigr\}
\]
and $\vol_{\R^2}(\mathbf{O})=\frac2{45}$. Thus Lemma~\ref{lem:convex} gives
\[
S(\cO_S(1);\Gamma)\le\frac14,\qquad S(\cO_S(1);\Gamma\triangleright p)\le\frac{19}{270},
\]
and by Proposition~\ref{prop:inductive} and Proposition~\ref{prop:flag} (the index of $p$ is $9$),
\begin{align*}
\delta_p(\cO_S(1))&\ge\min\Bigl\{\frac1{S(\cO_S(1);\Gamma)},\ \frac1{9S(\cO_S(1);\Gamma\triangleright p)}\Bigr\}\ge\frac{30}{19},\\
\delta_p(\cO_X(1))&\ge\min\Bigl\{4,\ \frac43\,\delta_p(\cO_S(1))\Bigr\}\ge\frac{40}{19}.
\end{align*}
\end{enumerate}

\subsection{Family \No~66}

Let $X=X_{14,15}\subset\P(1,2,5,6,7,9)$ be a member of \No~66.

\subsubsection{Singular point of type $\frac12(1,-1,1)$}

Let $p\in X$ be a singular point of type $\frac12(1,-1,1)$. If $S:=(x_0=0)_X$ is quasi-smooth at $p$, then
Proposition~\ref{prop:quotient} with $(a,n)=(1,9)$ gives $\delta_p(\cO_X(1))\ge4$.
If $S:=(x_0=0)_X$ is not quasi-smooth at $p$, then after a change of variables we may assume $p=p_1$.
\begin{enumerate}[label=(\roman*)]
\item Suppose $\dim(x_0=x_2=x_3=0)_X=0$. Then $S:=(x_2=0)_X$ is quasi-smooth at $p$, and since
$\dim(x_0=x_2=x_3=0)_X=0$, Proposition~\ref{prop:quotient} with $(a,n)=(5,6)$ gives
$\delta_p(\cO_X(1))\ge\frac65$.

\item Suppose $\dim(x_0=x_2=x_3=0)_X=1$. We use the curve $\Gamma:=(x_0=x_2=x_3=x_4=0)_{\P}\subset X$, which is always contained in $X$, and the hypersurface $S:=(x_4=0)_X$. Note that $p_1\in\Gamma$, and $\Gamma\cong\P(2,9)$. After scaling, the Jacobian matrix along $\Gamma$ is
\[
J_X=\begin{pmatrix}\lambda x_1^2x_5&0&x_5&x_1^4&0&0\\ x_1^7&0&0&x_5&0&0\end{pmatrix}.
\]
Since the column corresponding to $\partial_{x_4}$ vanishes identically, $S=(x_4=0)_X$ is quasi-smooth at every point of $\Gamma$. Since $X$ is quasi-smooth at $p_2$, the coefficient of $x_2^3$ in $F_2$ is nonzero, so $(x_0=x_3=x_4=0)_X=\Gamma$ as sets. Moreover, the above matrix shows that $x_0$ and $x_3$ vanish to order one along $\Gamma$. Hence $\cO_S(1)-\frac16\Gamma$ is nef.

We have $K_S\sim_{\Q}\cO_S(6)$ and $(\cO_S(1)\cdot\Gamma)_S=\frac1{18}$. The only singular points of $S$ on $\Gamma$ are $p_1$ (of index $2$) and $p_5$ (of index $9$), so
\[
(\Gamma^2)_S=(K_S+\Gamma\cdot\Gamma)_S-(K_S\cdot\Gamma)_S=-2+\frac12+\frac89-\frac13=-\frac{17}{18}.
\]
Therefore the Okounkov body $\mathbf{O}$ of $\cO_S(1)$ associated to $p\lhd\Gamma$ satisfies $\vol_{\R^2}(\mathbf{O})=\frac7{36}$ and
\[
\mathbf{O}\cap\bigl\{(x,y)\in\R^2\bigm|x\le\tfrac16\bigr\}
=\Bigl\{(x,y)\in\R^2\ \Big|\ 0\le x\le\frac16,\ 0\le y\le\frac1{18}+\frac{17}{18}x\Bigr\}.
\]
Therefore Lemma~\ref{lem:convex} gives
\[
S(\cO_S(1);\Gamma)\le\frac{307}{483},\qquad S(\cO_S(1);\Gamma\triangleright p)\le\frac{5081}{8694},
\]
and by Proposition~\ref{prop:inductive} and Proposition~\ref{prop:flag} (note that the coefficient of $p$ in the different on $\Gamma$ is $\frac12$),
\begin{align*}
\delta_p(\cO_S(1))&\ge\min\Bigl\{\frac1{S(\cO_S(1);\Gamma)},\ \frac1{2S(\cO_S(1);\Gamma\triangleright p)}\Bigr\}\ge\min\Bigl\{\frac{483}{307},\ \frac{8694}{2\cdot5081}\Bigr\}=\frac{4347}{5081},\\
\delta_p(\cO_X(1))&\ge\min\Bigl\{4,\ \frac43\,\delta_p(\cO_S(1))\Bigr\}\ge\frac{5796}{5081}.
\end{align*}
\end{enumerate}

\section{Table}
\label{sec:table}

The following table lists the families in $\mathcal{I}$ that are not treated by Proposition~\ref{prop:ST}, that is, those considered in Sections~\ref{sec:proof} and~\ref{sec:remaining}. For the complete list of the families, including those treated by Proposition~\ref{prop:ST}, see \cite{IF00,GO25}. For each family it gives the weights and degrees,
the types $\frac1r(1,-1,a)$ of the singular points, and, where used in Section~\ref{sec:remaining}, either the weights
$(a_0,\dots,a_5)$ (reordered) for which Proposition~\ref{prop:distinguished} is applied at the corresponding
distinguished singular point, or the pair $(a,n)$ for which Proposition~\ref{prop:quotient} is applied.
A blank entry in the last column means that the corresponding singular points are treated by the case analysis in Section~\ref{sec:remaining}, not by a direct application of Proposition~\ref{prop:distinguished} or~\ref{prop:quotient}.

\small
\begin{longtable}{@{}r l l l@{}}
\toprule
\No & $X_{d_1,d_2}\subset\P(a_0,\dots,a_5)$ & Types of singular points & $(a_0,\dots,a_5)\ /\ (a,n)$\\
\midrule
\endfirsthead
\toprule
\No & $X_{d_1,d_2}\subset\P(a_0,\dots,a_5)$ & Types of singular points & $(a_0,\dots,a_5)\ /\ (a,n)$\\
\midrule
\endhead
\endfoot
\bottomrule
\endlastfoot

2 & $X_{3,3}\subset\P(1,1,1,1,1,2)$ & $\frac1{2}(1,-1,1)$ & $(1,1,1,1,1,2)$\\
\addlinespace[2pt]
3 & $X_{3,4}\subset\P(1,1,1,1,2,2)$ & $\frac1{2}(1,-1,1)$ & $(1,2,1,1,1,2)$\\
\addlinespace[2pt]
4 & $X_{4,4}\subset\P(1,1,1,1,2,3)$ & $\frac1{3}(1,-1,1)$ & \\
\addlinespace[2pt]
6 & $X_{4,5}\subset\P(1,1,1,2,2,3)$ & $\frac1{3}(1,-1,1)$ & \\
 &  & $\frac1{2}(1,-1,1)$ & \\
\addlinespace[2pt]
9 & $X_{5,6}\subset\P(1,1,1,2,3,4)$ & $\frac1{4}(1,-1,1)$ & \\
 &  & $\frac1{2}(1,-1,1)$ & \\
\addlinespace[2pt]
10 & $X_{5,6}\subset\P(1,1,2,2,3,3)$ & $\frac1{3}(1,-1,1)$ & $(2,3,2,1,1,3)$\\
 &  & $\frac1{2}(1,-1,1)$ & \\
\addlinespace[2pt]
11 & $X_{6,6}\subset\P(1,1,1,2,3,5)$ & $\frac1{5}(1,-1,2)$ & \\
\addlinespace[2pt]
12 & $X_{6,6}\subset\P(1,1,2,2,3,4)$ & $\frac1{4}(1,-1,1)$ & $(2,2,1,1,3,4)$\\
 &  & $\frac1{2}(1,-1,1)$ & $(1,2)$\\
\addlinespace[2pt]
15 & $X_{6,7}\subset\P(1,1,2,2,3,5)$ & $\frac1{5}(1,-1,2)$ & \\
 &  & $\frac1{2}(1,-1,1)$ & \\
\addlinespace[2pt]
16 & $X_{6,7}\subset\P(1,1,2,3,3,4)$ & $\frac1{4}(1,-1,1)$ & $(2,3,3,1,1,4)$\\
 &  & $\frac1{3}(1,-1,1)$ & \\
 &  & $\frac1{2}(1,-1,1)$ & $(1,3)$\\
\addlinespace[2pt]
18 & $X_{6,8}\subset\P(1,1,2,3,3,5)$ & $\frac1{5}(1,-1,2)$ & \\
 &  & $\frac1{3}(1,-1,1)$ & \\
\addlinespace[2pt]
21 & $X_{6,9}\subset\P(1,1,2,3,4,5)$ & $\frac1{5}(1,-1,2)$ & \\
 &  & $\frac1{4}(1,-1,1)$ & $(2,5,3,1,1,4)$\\
 &  & $\frac1{2}(1,-1,1)$ & \\
\addlinespace[2pt]
22 & $X_{7,8}\subset\P(1,1,2,3,4,5)$ & $\frac1{5}(1,-1,1)$ & \\
 &  & $\frac1{3}(1,-1,1)$ & $(1,2)$\\
 &  & $\frac1{2}(1,-1,1)$ & $(1,3)$\\
\addlinespace[2pt]
25 & $X_{8,9}\subset\P(1,1,2,3,4,7)$ & $\frac1{7}(1,-1,2)$ & $(1,2,1,3,4,7)$\\
 &  & $\frac1{2}(1,-1,1)$ & $(1,3)$\\
\addlinespace[2pt]
26 & $X_{8,9}\subset\P(1,1,3,4,4,5)$ & $\frac1{5}(1,-1,1)$ & $(3,4,4,1,1,5)$\\
 &  & $\frac1{4}(1,-1,1)$ & \\
\addlinespace[2pt]
27 & $X_{8,9}\subset\P(1,2,3,3,4,5)$ & $\frac1{5}(1,-1,2)$ & $(1,3)$\\
 &  & $\frac1{3}(1,-1,1)$ & $(1,5)$\\
 &  & $\frac1{2}(1,-1,1)$ & \\
\addlinespace[2pt]
28 & $X_{8,10}\subset\P(1,1,2,3,5,7)$ & $\frac1{7}(1,-1,3)$ & \\
 &  & $\frac1{3}(1,-1,1)$ & \\
\addlinespace[2pt]
32 & $X_{9,10}\subset\P(1,1,2,3,5,8)$ & $\frac1{8}(1,-1,3)$ & $(1,2,1,3,5,8)$\\
 &  & $\frac1{2}(1,-1,1)$ & $(1,5)$\\
\addlinespace[2pt]
33 & $X_{9,10}\subset\P(1,1,3,4,5,6)$ & $\frac1{6}(1,-1,2)$ & $(3,4,1,1,5,6)$\\
 &  & $\frac1{4}(1,-1,1)$ & $(1,3)$\\
 &  & $\frac1{3}(1,-1,1)$ & $(1,4)$\\
\addlinespace[2pt]
34 & $X_{9,10}\subset\P(1,2,2,3,5,7)$ & $\frac1{7}(1,-1,3)$ & $(1,2)$\\
 &  & $\frac1{2}(1,-1,1)$ & \\
\addlinespace[2pt]
35 & $X_{9,10}\subset\P(1,2,3,4,5,5)$ & $\frac1{5}(1,-1,2)$ & $(4,5,2,1,3,5)$\\
 &  & $\frac1{4}(1,-1,1)$ & $(1,3)$ or $(3,2)$\\
 &  & $\frac1{2}(1,-1,1)$ & \\
\addlinespace[2pt]
36 & $X_{8,12}\subset\P(1,1,3,4,5,7)$ & $\frac1{7}(1,-1,2)$ & \\
 &  & $\frac1{5}(1,-1,1)$ & $(3,7,1,1,4,5)$\\
\addlinespace[2pt]
38 & $X_{9,12}\subset\P(1,2,3,4,5,7)$ & $\frac1{7}(1,-1,2)$ & $(1,3)$\\
 &  & $\frac1{5}(1,-1,2)$ & $(4,7,2,1,3,5)$\\
 &  & $\frac1{2}(1,-1,1)$ & $(3,5)$\\
\addlinespace[2pt]
39 & $X_{10,11}\subset\P(1,2,3,4,5,7)$ & $\frac1{7}(1,-1,3)$ & $(1,3)$\\
 &  & $\frac1{4}(1,-1,1)$ & $(1,3)$\\
 &  & $\frac1{3}(1,-1,1)$ & $(1,5)$\\
 &  & $\frac1{2}(1,-1,1)$ & \\
\addlinespace[2pt]
40 & $X_{10,12}\subset\P(1,1,3,4,5,9)$ & $\frac1{9}(1,-1,2)$ & $(1,3,1,4,5,9)$\\
 &  & $\frac1{3}(1,-1,1)$ & $(1,4)$\\
\addlinespace[2pt]
43 & $X_{10,12}\subset\P(1,2,3,4,5,8)$ & $\frac1{8}(1,-1,3)$ & $(2,4,1,3,5,8)$\\
 &  & $\frac1{4}(1,-1,1)$ & $(1,3)$\\
 &  & $\frac1{2}(1,-1,1)$ & $(1,5)$\\
\addlinespace[2pt]
44 & $X_{10,12}\subset\P(1,2,3,5,5,7)$ & $\frac1{7}(1,-1,3)$ & \\
 &  & $\frac1{5}(1,-1,2)$ & \\
\addlinespace[2pt]
46 & $X_{10,12}\subset\P(1,3,3,4,5,7)$ & $\frac1{7}(1,-1,2)$ & $(1,3)$\\
 &  & $\frac1{3}(1,-1,1)$ & \\
\addlinespace[2pt]
48 & $X_{11,12}\subset\P(1,1,4,5,6,7)$ & $\frac1{7}(1,-1,1)$ & $(4,5,1,1,6,7)$\\
 &  & $\frac1{5}(1,-1,1)$ & \\
 &  & $\frac1{2}(1,-1,1)$ & $(1,5)$\\
\addlinespace[2pt]
52 & $X_{10,15}\subset\P(1,2,3,5,7,8)$ & $\frac1{8}(1,-1,3)$ & \\
 &  & $\frac1{7}(1,-1,3)$ & \\
 &  & $\frac1{2}(1,-1,1)$ & $(3,7)$\\
\addlinespace[2pt]
53 & $X_{12,13}\subset\P(1,3,4,5,6,7)$ & $\frac1{7}(1,-1,2)$ & $(5,6,3,1,4,7)$\\
 &  & $\frac1{5}(1,-1,1)$ & $(1,4)$\\
 &  & $\frac1{3}(1,-1,1)$ & \\
 &  & $\frac1{2}(1,-1,1)$ & $(1,5)$ or $(3,5)$\\
\addlinespace[2pt]
54 & $X_{12,14}\subset\P(1,1,3,4,7,11)$ & $\frac1{11}(1,-1,3)$ & $(1,3,1,4,7,11)$\\
\addlinespace[2pt]
56 & $X_{12,14}\subset\P(1,2,3,4,7,10)$ & $\frac1{10}(1,-1,3)$ & $(2,4,1,3,7,10)$\\
 &  & $\frac1{2}(1,-1,1)$ & $(1,4)$\\
\addlinespace[2pt]
57 & $X_{12,14}\subset\P(1,2,3,5,7,9)$ & $\frac1{9}(1,-1,4)$ & \\
 &  & $\frac1{5}(1,-1,2)$ & $(1,7)$\\
 &  & $\frac1{3}(1,-1,1)$ & $(1,5)$\\
\addlinespace[2pt]
58 & $X_{12,14}\subset\P(1,3,4,5,7,7)$ & $\frac1{7}(1,-1,2)$ & $(5,7,3,1,4,7)$\\
 &  & $\frac1{5}(1,-1,2)$ & $(1,4)$\\
\addlinespace[2pt]
61 & $X_{12,15}\subset\P(1,1,4,5,6,11)$ & $\frac1{11}(1,-1,2)$ & $(1,4,1,5,6,11)$\\
 &  & $\frac1{2}(1,-1,1)$ & $(1,5)$\\
\addlinespace[2pt]
62 & $X_{12,15}\subset\P(1,3,4,5,6,9)$ & $\frac1{9}(1,-1,2)$ & $(3,6,1,4,5,9)$\\
 &  & $\frac1{3}(1,-1,1)$ & $(1,5)$\\
 &  & $\frac1{2}(1,-1,1)$ & $(1,5)$ or $(3,5)$\\
\addlinespace[2pt]
63 & $X_{12,15}\subset\P(1,3,4,5,7,8)$ & $\frac1{8}(1,-1,3)$ & $(4,7,3,1,5,8)$\\
 &  & $\frac1{7}(1,-1,2)$ & $(5,8,3,1,4,7)$\\
 &  & $\frac1{4}(1,-1,1)$ & $(1,7)$\\
\addlinespace[2pt]
65 & $X_{14,15}\subset\P(1,2,3,5,7,12)$ & $\frac1{12}(1,-1,5)$ & $(2,3,1,5,7,12)$\\
 &  & $\frac1{3}(1,-1,1)$ & $(1,5)$\\
 &  & $\frac1{2}(1,-1,1)$ & $(3,7)$\\
\addlinespace[2pt]
66 & $X_{14,15}\subset\P(1,2,5,6,7,9)$ & $\frac1{9}(1,-1,4)$ & $(5,6,2,1,7,9)$\\
 &  & $\frac1{6}(1,-1,1)$ & $(1,5)$\\
 &  & $\frac1{2}(1,-1,1)$ & \\
\addlinespace[2pt]
67 & $X_{14,15}\subset\P(1,3,4,5,7,10)$ & $\frac1{10}(1,-1,3)$ & $(4,5,1,3,7,10)$\\
 &  & $\frac1{5}(1,-1,2)$ & $(1,4)$\\
 &  & $\frac1{4}(1,-1,1)$ & $(1,7)$\\
\addlinespace[2pt]
68 & $X_{14,15}\subset\P(1,3,5,6,7,8)$ & $\frac1{8}(1,-1,3)$ & $(6,7,3,1,5,8)$\\
 &  & $\frac1{6}(1,-1,1)$ & $(1,5)$\\
 &  & $\frac1{3}(1,-1,1)$ & $(1,8)$\\
\addlinespace[2pt]
70 & $X_{14,16}\subset\P(1,3,4,5,7,11)$ & $\frac1{11}(1,-1,3)$ & $(3,5,1,4,7,11)$\\
 &  & $\frac1{5}(1,-1,2)$ & $(3,4)$\\
 &  & $\frac1{3}(1,-1,1)$ & $(4,5)$\\
\addlinespace[2pt]
72 & $X_{15,16}\subset\P(1,2,3,5,8,13)$ & $\frac1{13}(1,-1,5)$ & $(2,3,1,5,8,13)$\\
 &  & $\frac1{2}(1,-1,1)$ & $(3,5)$\\
\addlinespace[2pt]
73 & $X_{15,16}\subset\P(1,3,4,5,8,11)$ & $\frac1{11}(1,-1,4)$ & $(4,5,1,3,8,11)$\\
 &  & $\frac1{4}(1,-1,1)$ & $(1,5)$\\
\addlinespace[2pt]
79 & $X_{18,20}\subset\P(1,4,5,6,9,14)$ & $\frac1{14}(1,-1,3)$ & $(4,6,1,5,9,14)$\\
 &  & $\frac1{3}(1,-1,1)$ & $(1,5)$\\
 &  & $\frac1{2}(1,-1,1)$ & $(1,9)$\\
\addlinespace[2pt]
80 & $X_{18,20}\subset\P(1,4,5,7,9,13)$ & $\frac1{13}(1,-1,3)$ & $(5,7,1,4,9,13)$\\
 &  & $\frac1{7}(1,-1,3)$ & $(1,5)$\\
\addlinespace[2pt]
81 & $X_{18,20}\subset\P(1,5,6,7,9,11)$ & $\frac1{11}(1,-1,2)$ & $(7,9,1,5,6,11)$\\
 &  & $\frac1{7}(1,-1,3)$ & $(1,6)$\\
 &  & $\frac1{3}(1,-1,1)$ & $(1,7)$\\
\addlinespace[2pt]
83 & $X_{20,21}\subset\P(1,3,4,7,10,17)$ & $\frac1{17}(1,-1,5)$ & $(3,4,1,7,10,17)$\\
 &  & $\frac1{2}(1,-1,1)$ & $(1,7)$ or $(3,7)$\\
\end{longtable}

\end{document}